\documentclass[12pt,centertags,oneside]{amsart}
\usepackage{lgrind}
\usepackage{cmap}
\usepackage[T1]{fontenc}
\usepackage{amsmath}
\usepackage{amsthm}
\usepackage{amssymb}
\usepackage{graphicx}
\usepackage{tikz}
\usepackage{tikz-cd}
\usepackage{tocvsec2}
\usepackage{mathrsfs}
\usepackage{pifont}
\usepackage{etoolbox}      
\usepackage{enumitem}
\usepackage[all]{xy}
\usepackage{mathalfa}
\definecolor{labelkey}{rgb}{1,0,0}

\usetikzlibrary{arrows}
\theoremstyle{plain}
\newtheorem{definition}{Definition}[section]
\newtheorem{theorem}[definition]{Theorem}
\newtheorem{remark}[definition]{Remark}
\newtheorem{proposition}[definition]{Proposition}

\newtheorem{lemma}[definition]{Lemma}
\newtheorem{corollary}[definition]{Corollary}
\newtheorem{assumption}[definition]{Assumption}

\newcommand{\R}{\mathbb{R}}

\newcommand{\trace}{\mathrm{Tr}}
\newcommand{\Tr}{\mathrm{Tr}}
\newcommand{\ENDO}{\mathrm{End}}

\newcommand{\td}{\mathrm{Td}}

\newcommand{\ch}{\mathrm{ch}}

\newcommand{\bigtwo}{\uppercase\expandafter{\romannumeral2}}

\newcommand{\yok}{Y_0^{\mathfrak{k}}}
\newcommand{\exterior}{\Lambda^{\bullet}}

\usepackage{tikz-cd}

\def\all{all}
\ifx\files\all  \else 

\title[Equivariant eta-invariants and symmetric spaces]{Equivariant eta-invariants and symmetric spaces}

\author{Yuxiang Li}

\address{Universit\'e Paris Cit\'e, CNRS, IMJ-PRG, B\^atiment Sophie Germain, UFR de Math\'ematiques, Case 7012, 75205 Paris Cedex 13, France}

\email{yuxiang.li@imj-prg.fr}

\usepackage{tikz-cd}

\def\all{all}
\ifx\files\all  \else 

\usepackage[
  colorlinks=true,
  linkcolor=red,
  citecolor=green,
  urlcolor=magenta,
  linktoc=all,
  bookmarksnumbered=true
]{hyperref}

\begin{document}
\begin{abstract}
We introduce a dynamical zeta function associated with a smooth flow and a group action, whose coefficients are characteristic numbers of the fixed point sets of the twisted flow. For the geodesic flow on a compact locally symmetric space, we prove that the corresponding Dirichlet series converges absolutely for all sufficiently large $s\in\mathbb{R}$ and extends analytically to $\mathbb{R}$. Its value at zero is the equivariant $\eta$-invariant of the Dirac operator. The proof is based on a twisted trace formula and Bismut's geometric hypoelliptic Laplacian theory.
\end{abstract}
\maketitle
\numberwithin{equation}{section}
\date{\today}
\tableofcontents
\setcounter{section}{-1}
\settocdepth{section}

\section{Introduction}
The purpose of this article is to extend Moscovici-Stanton's result \cite{Moscovici-Stanton1989} on $\eta$-invariants and dynamic zeta functions to the equivariant case. More precisely, on a compact locally symmetric space with a compact Lie group action, we construct a Selberg-type zeta function associated to geodesic flow. We establish an identity between the equivariant $\eta$-invariant and the value at $0$ of the zeta function.

\subsection{Background}
The $\eta$-invariant of a self-adjoint elliptic operator of positive order is the spectral invariant introduced by Atiyah--Patodi--Singer \cite{APS}, which measures the spectral asymmetry. More precisely, let $A$ be such an operator on an odd-dimensional closed manifold, and let $E_{\lambda}$ be the eigenspace of $A$ associated with eigenvalue $\lambda$. For $\operatorname{Re}(s)\gg1$, the $\eta$-function is defined by
\begin{align}\label{qw}
\eta(s, A)=\sum_{\lambda\in\mathrm{Sp}(A)\setminus\{0\}}\frac{\mathrm{sgn}(\lambda)}{|\lambda|^s}\dim E_{\lambda},
\end{align}
where the sum runs over the non-zero spectrum of $A$.  Atiyah--Patodi--Singer \cite{APS3} proved that $\eta(s,A)$ admits a meromorphic continuation to $\mathbb C$ and is holomorphic at $s=0$. Its value $\eta(A)=\eta(0,A)$ is called the $\eta$-invariant. It appears naturally as the boundary contribution in the Atiyah--Patodi--Singer index theorem for manifolds with boundary.

When the manifold admits a compact Lie group action, Donnelly \cite{Donnelly78} extended the Atiyah--Patodi--Singer index theorem to the equivariant setting, where the equivariant $\eta$-invariant arises. More precisely, suppose that a compact Lie group $H$ acts on the manifold, and that $A$ is $H$-invariant. For $h\in H$ and $\operatorname{Re}(s)\gg1$, the equivariant $\eta$-function is defined by
\begin{align}\label{qx}
\eta_h(s, A)=\sum_{\lambda\in\mathrm{Sp}(A)\setminus\{0\}}\frac{\mathrm{sgn}(\lambda)}{|\lambda|^s}\Tr(h|_{E_\lambda}).
\end{align}
Donnelly proved that $\eta_h(s,A)$ admits a meromorphic continuation to $\mathbb C$ which is holomorphic at $s=0$. Its value $\eta_h(A)=\eta_h(0,A)$ is called the equivariant $\eta$-invariant.

Eta-invariants are difficult to compute, and their functorial properties have been extensively studied. Bismut--Cheeger \cite{BismutCheeger89} introduced the $\eta$-form as a family version of the $\eta$-invariant and study adiabatic limits of $\eta$-invariants and $\eta$-forms (see also the work of Dai \cite{Dai91}). In \cite{bismutzhang93}, Bismut--Zhang studied the functoriality of $\eta$-invariants under embeddings. We refer to Bunke--Ma \cite{BunkeMa04} and Liu \cite{bliu2017,Liu19} for extensions of these works. See also \cite{Goette2000,LiuMa2022} for related works on $\eta$-invariants. Beyond these developments, the $\eta$-invariants have found many applications in topology \cite{cheegersimons,Nicolaescu99,Zhang94}, differential $K$-theory \cite{Ber09,bunkeschick,freedlott,LiuMa20}, and noncommutative geometry \cite{Lott92,PiazzaSchick07,PiazzaSchick14}.

On the other hand, Selberg \cite{Selberg56} introduced a zeta function for closed surfaces with constant negative curvature. It is a holomorphic function on $\mathbb{C}$ and, for $\operatorname{Re}(s)>1$, is given by
\begin{align}\label{qy}
\zeta(s)=\prod_{\gamma}\prod_{n=0}^{\infty}\left(1-e^{-(s+n)\ell_{\gamma}}\right)
\end{align}
where the first product runs over primitive closed geodesics $\gamma$, and $\ell_{\gamma}$ denotes the length of $\gamma$. Then he related the zeros of $\zeta(s)$ to the spectrum of the Laplacian.

The $\eta$-invariant is related to the Selberg zeta function. For a compact $(4n-1)$-dimensional hyperbolic manifold, Millson \cite{JJMillson} introduced an analogue of $\zeta(s)$. He proved that this analogue extends meromorphically to the complex plane, and that its value at $0$ equals the exponential of the $\eta$-invariant. See also Bunke and Olbrich \cite{BunkeOlbrich95} for a systematic treatment of Selberg zeta functions on compact locally symmetric spaces of rank one.

Moscovici and Stanton \cite{Moscovici-Stanton1989} extended Millson's results to compact locally symmetric spaces of arbitrary rank. Their proof is based on the computation of orbital integrals using Harish-Chandra's harmonic analysis \cite{HarishChandra75,HarishChandra76a,HarishChandra76b} on real reductive Lie groups. 

In \cite{b19}, Bismut recovered their computations of the orbital integrals using the theory of the geometric hypoelliptic Laplacian. This theory is developed in different context \cite{Bismut05Hypo,Bismut08Dirac,bismutred,Bismut13BottChern,b19,BismutLebeau08}, which interpolates between the classical elliptic Laplacian and the generator of the geodesic flow, thereby relating spectral theory to geodesic dynamics. Using this theory, Bismut \cite{bismutred,b19}, Bismut-Shen \cite{BismutShen22}, and Liu \cite{liu23} evaluated the orbital integrals in terms of geometric data on the corresponding fixed-point sets of the geodesic flow. We refer the reader to Ma's Bourbaki seminar \cite{mabbk} for a general picture.

Similar connections are being studied for other geometric invariants. The Fried conjecture \cite{fried86,fried87} asserts that for an acyclic unitarily flat vector bundle, the Reidemeister torsion is related to the value at $0$ of the Ruelle dynamical zeta function \cite{ruelle76}. For closed locally symmetric manifolds, the Fried conjecture was studied by Moscovici and Stanton \cite{Moscovicistanton91} and proved by Shen \cite{shen18}. We refer to \cite{BenardFrahmSpilioti23,bismutshen25,dgrs,FrahmSpilioti23,shen21,shen23,sp25} for recent developments of the Fried conjecture and to \cite{HochsPirie25,HochsSaratchandran25,Liu21torsion} for equivariant torsion on locally symmetric manifolds.

In this article, inspired by the work of Moscovici and Stanton \cite{Moscovici-Stanton1989}, Bismut \cite{b19}, and Liu \cite{liu23}, we introduce an equivariant extension of dynamical zeta function, which is an analogue of the logarithm of $\zeta(s)$. 
When specialized to the geodesic flow on locally symmetric spaces with a trivial group action, our zeta function coincides with the logarithm of the Moscovici-Stanton zeta function. In the same setting with non-trivial group action, we prove that our zeta function is analytic on $\mathbb{R}$, and that its value at $0$ coincides with the equivariant $\eta$-invariant. Our proof relies on a twisted trace formula \cite{Langlands80} and Bismut's hypoelliptic Laplacian theory developed in \cite{bismutred, b19}.

\subsection{Our dynamical zeta function}\label{rr}
Let us describe the definition of our dynamical zeta function. Let $\mathcal{M}$ be a compact manifold. Let $\mathcal{H}$ be a compact  Lie group, which acts on $\mathcal{M}$. Let $(\varphi_t)_{t\in \mathbb{R}}$ be an $\mathcal{H}$-invariant smooth flow on $\mathcal{M}$, with associated generator $V$. Then $\mathcal{H}\times \mathbb{R}$ acts on $\mathcal{M}$.

Fix an element $h\in \mathcal{H}$. For $\ell>0$, put
\begin{align}\label{mlh}
M_\ell=\{x\in\mathcal M:\varphi_\ell^{-1}hx=x\}.
\end{align}
The set of $h$-periods of $\varphi$ is
\begin{align}\label{phl}
\mathcal P_h=\{\ell>0:M_\ell\neq  \emptyset\}.
\end{align}

 The differential of $\varphi_\ell^{-1}h$ acts on $T\mathcal M|_{M_\ell}$. We denote by $T\mathcal M|_{M_\ell,\ne 1}$ the characteristic space associated with the eigenvalues different from $1$.

We assume that the flow $(\varphi_t)_{t\in\mathbb R}$ is nice enough, with the precise conditions stated in Assumption \ref{g4}. In particular, $\mathcal P_h$ is discrete, and for every $\ell\in\mathcal P_h$, $M_\ell$ is a closed submanifold of $\mathcal M$.

Let $F$ be an $\mathcal H$-equivariant complex vector bundle over $\mathcal M$, and assume that the flow $(\varphi_t)_{t\in\mathbb R}$ lifts to an $\mathcal H$-invariant flow on $F$. To define our zeta function, we need additional geometric data on $F$. More precisely, for every odd-dimensional connected component $M_{\ell,0}$ of $M_\ell$, the restriction $F|_{M_{\ell,0}}$ is equipped with an invariant Clifford action of $TM_{\ell,0}$ and an invariant Clifford connection. Assume that there is a smooth one-form $\alpha$ with $\alpha(V)=1$, which restricts to closed forms on $M_{{\ell},0}$. These data along with the theory of characteristic class allow us to define an index (Definition \ref{g2}) associated with each $h$-period $\ell\in \mathcal{P}_h$,
\begin{align}\label{rkp}
\mathcal I_{\varphi_\ell^{-1}h,\alpha}
\left(TM_\ell\oplus T\mathcal M|_{M_\ell,\ne 1},F|_{M_\ell}\right)\in \mathbb{C}.
\end{align}
 Here, only the odd-dimensional connected components of $M_\ell$ contribute to \eqref{rkp}.

The dynamical zeta function is then defined by the formal Dirichlet series
\begin{align}\label{xiw}
\Xi_{\varphi,h}(s)=\frac{i}{\pi}\sum_{\ell\in\mathcal{P}_h}\mathcal{I}_{\varphi_\ell^{-1}h,\alpha}\left(TM_\ell\oplus T\mathcal M|_{M_\ell,\ne 1},F|_{M_\ell}\right)\frac{e^{-s\ell}}{\ell}.
\end{align}

 When the flow is non-degenerate, the fixed point sets $M_\ell$ are unions of one-dimensional closed orbits, and the index in \eqref{rkp} is computed in terms of the linearized Poincare map. If moreover $\mathcal{H}$ is trivial and if the flow is contact and Anosov, $\exp(i\pi\Xi_{\varphi,1}(s))$ coincides with the function studied by Faure and Tsujii \cite{fauretsuji}, who proved that it is meromorphic on $\mathbb C$.

\subsection{The geometric setting}
We will study the analytic properties of $\Xi_{\varphi, h}(s)$ for geodesic flows of locally symmetric manifolds.

Let $G$ be a connected linear real reductive group with Cartan involution $\theta$ \cite{knapp}. Let $K$ be the maximal compact subgroup of $G$, which is fixed by $\theta$. Let $\mathfrak g$ and $\mathfrak k$ be the Lie algebras of $G$ and $K$, and let $\mathfrak g=\mathfrak p\oplus \mathfrak k$ be the Cartan decomposition.
Let $B$ be a non-degenerate symmetric bilinear form on $\mathfrak g$, which is invariant under the adjoint action of $G$ and under $\theta$. We assume that $B$ is positive on $\mathfrak p$ and negative on $\mathfrak k$. Let $X=G/K$ be the Riemannian symmetric space associated to $(G,K, \theta, B)$.

Let $\mathrm{Aut}_{\theta, B}(G)$ be the automorphism group of $(G,K,\theta, B)$ (see \eqref{f}).
Let $\Sigma$ be a compact subgroup of $\mathrm{Aut}_{\theta,B}(G)$. 
Put 
\begin{align}\label{rq}
&\overline G=G\rtimes \Sigma, &&\overline K=K\rtimes \Sigma.
\end{align}
Then $\theta$ extends naturally to $\overline G$, and we have the identification $X=\overline G/\overline K$. In particular, $\overline{G}$ acts isometrically on $X$.

Let $F$ be a Hermitian vector space, and let $\rho^F:\overline K\to\mathrm U(F)$ be a unitary representation. The associated bundle $E=\overline G\times_{\overline K}F$ is a $\overline{G}$-equivariant Hermitian vector bundle over $X$, equipped with a $G$-invariant connection.

Let $\Gamma\subset G$ be a discrete cocompact torsion-free subgroup. Set
\begin{align}\label{hpd}
Z=\Gamma\backslash X=\Gamma\backslash G/K .
\end{align}
Then $Z$ is a compact locally symmetric space, and $E$ descends to a Hermitian vector bundle on $Z$, still denoted by $E$.

Put
\begin{align}\label{nwy}
\overline N(\Gamma)=\{h\in \overline G\mid h\Gamma h^{-1}=\Gamma\}.
\end{align}
The group $\overline N(\Gamma)$ acts on $Z$, and lifts naturally to $E$.

\subsection{Our main result}
We now state the main result of this article. We assume that $\mathfrak p$ is odd dimensional. We also assume that the adjoint action of $\overline K$ on $\mathfrak p$ takes value in $\mathrm{SO}(\mathfrak{p})$ and lifts to the spin group $\mathrm{Spin}(\mathfrak p)$.

We fix an orientation of $\mathfrak{p}$ and such a lift $\overline\rho^{\mathfrak p}:\overline K\to\mathrm{Spin}(\mathfrak p)$. These choices determine an orientation and spin structure on $Z$. Let
\begin{align}\label{fmb}
D^Z:C^\infty(Z,S^{TZ}\otimes E)\to C^\infty(Z,S^{TZ}\otimes E)
\end{align}
be the Dirac operator on $Z$. The action of $\overline{N}(\Gamma)$ commutes with $D^Z$, and hence if $h\in \overline{N}(\Gamma)$, the equivariant $\eta$-invariant $\eta_h(D^Z)$ is well-defined.

For $s\in\mathbb R$, put
\begin{equation}\label{zz4}
\Lambda_h(s)=\frac{2}{\pi}\int_{0}^{\infty}\trace\left[hD^Ze^{-t(D^{Z,2}+s^2)}\right]dt.
\end{equation}
The properties of $\Lambda_h(s)$ will be studied in Section \ref{dj}. In particular,
\begin{align}\label{lah}
\int_0^{+\infty}\Lambda_h(s)ds=\eta_h(D^Z).
\end{align}

Let $S\mathcal{Z}$ be the total space of the unit tangent bundle of $Z$. Let $\pi^{Z}: S\mathcal{Z}\to Z$ be the canonical projection. We denote by $(\varphi_t)_{t\in\mathbb R}$ the geodesic flow on $S\mathcal{Z}$.  
Let $\alpha$ be the contact form on $S\mathcal Z$. We apply the construction in Section \ref{rr} to $(\mathcal{M}, F, \mathcal{H})=(S\mathcal Z,\pi^{Z*}(S^{TZ}\otimes E), \overline{N}(\Gamma)/\Gamma)$. The assumptions of that section are automatically satisfied, so we obtain the dynamical zeta function $\Xi_{\varphi,h}(s)$ for each $h\in\overline{N}(\Gamma)$.

The main result of this article is the following.

\begin{theorem}\label{qt}
For $h\in \overline N(\Gamma)$, the series $\Xi_{\varphi,h}(s)$ converges absolutely for $s\gg 1$ and extends to an analytic function on $\mathbb R$. For $s\in\mathbb R$, we have
\begin{align}\label{vta}
\Xi_{\varphi,h}(s)=\int_s^{+\infty}\Lambda_h(r)dr.
\end{align}
In particular,
\begin{align}\label{yvx}
\Xi_{\varphi,h}(0)=\eta_h(D^Z).
\end{align}
\end{theorem}

\subsection{Idea of the proof}

We now briefly explain the proof of Theorem \ref{qt}. Put $\Gamma_h=h\cdot\Gamma$. Then $\Gamma$ acts on $\Gamma_h$ by conjugation. Let $[\Gamma_h]_+$ be the set of corresponding non-elliptic conjugacy classes in $\Gamma_h$. For $\gamma\in\Gamma_h$, let $Z(\gamma)$ be its centralizer in $G$, and let $X(\gamma)$ be its minimizing set in $X$ (see. \eqref{nr}). Then $(\Gamma\cap Z(\gamma))\backslash X(\gamma)$ is a compact locally symmetric subspace of $Z$ (see \eqref{h5} and Proposition \ref{21}). 

For $[\gamma]\in [\Gamma_h]_+$, let $\Tr^{[\gamma]}[D^X\exp(-tD^{X,2})]$ denote the twisted orbital integral (see Definition \ref{nc}). We have the twisted trace formula,
\begin{align}\label{ngt}
\Tr\left[hD^Z\exp(-tD^{Z,2})\right]=\sum_{[\gamma]\in [\Gamma_h]_+}\mathrm{Vol}\left(\Gamma\cap Z(\gamma)\backslash X(\gamma)\right)\Tr^{[\gamma]}\left[D^X\exp(-tD^{X,2})\right].
\end{align}
Here, $\mathrm{Vol}\left(\Gamma\cap Z(\gamma)\backslash X(\gamma)\right)$ is the Riemannian volume of the locally symmetric space $\Gamma\cap Z(\gamma)\backslash X(\gamma)$.

On the other hand, the dynamic zeta function $\Xi_{\varphi,h}(s)$ can be expressed as such a sum over $[\Gamma_h]_+$. Indeed, using the notation of Section 0.2, for $\ell>0$, $M_\ell\subset S\mathcal Z$ is the fixed point set of $\varphi_\ell^{-1}h$. We show in Proposition \ref{hp} the following identification of disjoint unions,
\begin{align}\label{mhp}
\bigsqcup_{\ell\in\mathcal P_h}M_\ell\simeq\bigsqcup_{[\gamma]\in[\Gamma_h]_+}(\Gamma\cap Z(\gamma))\backslash X(\gamma).
\end{align}

To prove Theorem \ref{qt}, we need to compare the contribution of each $[\gamma]\in[\Gamma_h]_+$ to $\Xi_{\varphi,h}(s)$ with the corresponding twisted orbital integral $\Tr^{[\gamma]}[D^X\exp(-tD^{X,2})]$. For this, in Section \ref{qv}, we extend Bismut's hypoelliptic Laplacian method in \cite{b19} to the twisted setting. 

\subsection{Organization of the article}
The paper is organized as follows. In Section \ref{7t}, we recall some basic notions on Clifford algebras and equivariant eta-invariants. We construct the analytic function $\Lambda_h(s)$ and establish \eqref{lah}.

In Section \ref{qu}, we construct the dynamical zeta function described in Section \ref{rr}. The objects introduced in this section are only formally defined.

In Section \ref{ia}, we recall basic notions on symmetric spaces and locally symmetric spaces. We introduce a group action on locally symmetric spaces and study the period set of geodesic flows.

In Section \ref{p7}, we introduce twisted orbital integrals appeared in \eqref{ngt}, and express them in terms of characteristic forms on $X(\gamma)$. The detailed proof will be given in Section \ref{qv}.

In Section \ref{xpt}, we state and prove our main result by using the twisted trace formula.

In Section \ref{qv}, using Bismut's hypoelliptic Laplacian, we prove the results stated in Section \ref{p7}.

\section{Clifford algebras and equivariant $\eta$-invariants}\label{7t}

In this section, we first recall some results on Clifford algebras, which will be useful in the construction of Bismut's hypoelliptic Laplacians \cite[\S 2]{bismutred}. Then we will explain the notions to define equivariant $\eta$-invariants of Dirac operators. Inspired by Millson \cite{JJMillson} and Moscovici-Stanton \cite[\S 2]{Moscovici-Stanton1989},  we introduce an analytic function, whose integral computes the equivariant $\eta$-invariant.

\subsection{The Clifford algebra}
Let $V$ be a finite dimensional real vector space, equipped with a symmetric bilinear form $B$. Let $c(V)$ be the Clifford algebra  of $V$ associated to $B$, that is, the $\mathbb{R}$-algebras generated by $1$ and elements in $V$ with relations for $e,f \in V$,
\begin{align}
    \begin{split}
        ef + fe = -2B(e,f).
    \end{split}
\end{align}
We denote by $\widehat{c}(V)$ the Clifford algebra associated to $-B$.
For $a \in V$, we denote by $c(a)$ and $\widehat{c}(a)$ the corresponding elements in $c(V)$ and $\widehat{c}(V)$ respectively.

Let $\exterior(V^{*})$ be the exterior algebra of $V^{*}$. For $a \in V$, let $a' \in V^{*}$ be the dual of $a$ with respect to $B$. Put
\begin{align}\label{bm}
&c(a) = a' \wedge - i_{a}, &&\widehat{c}(a) = a'\wedge + i_{a}.
\end{align}
 The operators $c(a)$ and $\widehat{c}(a)$ exchange the $\mathbb{Z}_2$-grading of $\exterior(V^{*})$. Let $[\cdot,\cdot]$ denote the supercommutator. For $a,b \in V$, we have
\begin{align}
&[c(a),c(b)] = -2B(a,b), 
&&[\widehat{c}(a),\widehat{c}(b)] = 2B(a,b), 
&&[c(a),\widehat{c}(b)] = 0.
\end{align}
So  equations in \eqref{bm} define actions of $c(V)$, $\widehat{c}(V)$ on $\exterior(V^{*})$. 

We assume that $B$ is non-degenerate.
Let $\left\{ e_i \right\}$ be a basis of $V$, with dual basis $\left\{ e_i^* \right\}$ with respect to $B$. For $A \in \operatorname{End}(V)$ being skew-symmetric with respect to $B$, we use the notations
\begin{align}\label{ru}
&c(A) = \frac{1}{4}\sum_{i,j=1}^{\dim\, V} B(A e_{i}^{*}, e_{j}^{*})   c(e_{i})c(e_{j}), 
&&\widehat{c}(A) = -\frac{1}{4}\sum_{i,j=1}^{\dim\, V} B( A e_{i}^{*}, e_{j}^{*}) \widehat{c}(e_{i})\widehat{c}(e_{j}).
\end{align}

Now suppose $B$ is positive, then $B$ is a scalar product $\left\langle \cdot,\cdot \right\rangle$ on $V$. Let $S^V$ be the  spinor  associated to $(V, \left\langle \,,\, \right\rangle)$. Then $S^V$ is a $c(V)$-module. Let $g^{S^{V}}$ be the natural metric on $S^{V}$ induced by the metric on $V$. For $a\in V$, $c(a)$ acts skew-symmetrically on $S^V$.

The spinor $S^V$ is also a $\widehat{c}(V)$-module. We use the convention that for $e\in V$, 
\begin{align}\label{rw}
\widehat{c}(e)=ic(e)\in \ENDO(S^V).
\end{align}In particular, $\widehat{c}(e)$ is self-adjoint.

\subsection{Equivariant $\eta$-invariants}\label{dj}
Let $M$ be an odd dimensional compact  orientable  spin manifold. We fix an orientation and spin structure on $M$.  Let $H$ be a Lie group, which acts on $M$, and preserves the orientation and spin structure.

Let $g^{TM}$ be an $H$-invariant metric on the tangent bundle $TM$.
 We apply the constructions in the previous section to $(TM,g^{TM})$. In particular, $(S^{TM},g^{S^{TM}})$ is a Hermitian vector bundle of $c(TM)$-module.
 
We denote by $\nabla^{TM}$  the Levi-Civita connection on $(TM,g^{TM})$, and by  $\nabla^{S^{TM}}$ the induced Hermitian connection on $S^{TM}$. The action of $H$ lifts naturally to $S^{TM}$, which commutes with the Clifford action, and preserves the metric and connection on $S^{TM}$.

Let $(E,g^{E}, \nabla^{E})$ be an $H$-equivariant Hermitian vector bundle, with an $H$-invariant Hermitian connection.

The group $H$ acts on  $C^\infty(M,S^{TM}\otimes E)$ such that for $h\in H$, $x\in M$, $s\in C^\infty(M,S^{TM}\otimes E)$,
\begin{equation}
    (h\cdot s)(x)=h\cdot s(h^{-1}x).
\end{equation}
  We denote by $\nabla^{S^{TM}\otimes E}$ the $H$-invariant Hermitian connection on $S^{TM}\otimes E$, which is induced by $\nabla^{S^{TM}}$ and $\nabla^{E}$. 

 Let $D^M:C^\infty(M,S^{TM}\otimes E)\to C^\infty(M,S^{TM}\otimes E)$ be the Dirac operator on $M$. It is a first order  elliptic differential operator on $M$.
If $\left\{ e_i \right\}$ is an orthonormal frame of $TM$, then
\begin{equation}
    D^M=\sum_i c(e_i)\nabla_{e_i}^{S^{TM}\otimes E}.
\end{equation}
Moreover, $D^M$ is $H$-invariant.

We equip $C^{\infty}(M,S^{TM}\otimes E)$ with an $H$-invariant $L^2$-metric induced by $g^{S^{TM}}$, $g^E$ and the Riemmanian volume on $M$. Then $D^M$ is essentially self-adjoint. 
We denote by $(e^{-tD^{M,2}})_{t\geqslant 0}$ the heat operator associated to $D^{M,2}$. It is well known that for $t>0$, $h\in H$, $hD^Me^{-tD^{M,2}}$ is of trace class.

\begin{proposition}\label{2}
    For $h\in H$, there exist $c,C>0$ such that,
\begin{align}\label{3}
    \begin{split}
    &\left|\Tr\left[ hD^Me^{-tD^{M,2}} \right]\right|\leqslant C t^{1/2}, \qquad \text{for any } t\in\, (0,1]\\
   & \left|\Tr\left[ hD^Me^{-tD^{M,2}} \right]\right|\leqslant Ce^{-ct},\qquad \text{for any } t\in \left[ 1,+\infty\right).
    \end{split}
\end{align}
In particular, there exist $c,C>0$ such that for any $t>0$,
\begin{align}\label{au}
\left|\Tr\left[ hD^Me^{-tD^{M,2}} \right]\right|\leqslant Ct^{1/2}e^{-ct}.
\end{align}
\end{proposition}
   
\begin{proof}
 The first result in \eqref{3} is obtained in  \cite{bismutfreed86}, \cite[(2.2)]{zwp90}, as a consequence of local index theory. We denote by $\|\cdot\|$ and $\|\cdot\|_1$ the operator norm and the trace norm respectively.  Let $\mathrm{Sp}(D^M)$ denote the spectrum of $D^M$. Put $ \lambda_0=\inf_{\lambda\in\rm{Sp}(D^M)\backslash\{0\}}(|\lambda|)$. Let $P$ be the orthogonal projection from  $C^{\infty}(M,S^{TM}\otimes E)$ to the orthogonal complement of  $\mathrm{Ker}(D^M)$. For $t\geqslant 1$, we have
\begin{equation}\label{heat operator t large}
    \|hD^Me^{-tD^{M,2}}\|_1\leqslant\|P e^{-(t-1)D^{M,2}}\|\cdot \|hD^M e^{- D^{M,2}}\|_1\leqslant e^{-(t-1)\lambda_0^2} \|hD^M e^{- D^{M,2}}\|_1.
\end{equation}
Therefore we get the second result in \eqref{3}.
\end{proof}

 \begin{definition}\label{7x}
 For $h\in H$, put 
 \begin{align}\label{1}
\eta_{h}(D^M)=\frac{1}{\sqrt{\pi}}\int_{0}^{\infty} t^{-1/2}\Tr\left[ hD^Me^{-tD^{M,2}} \right]dt.
\end{align} 
 \end{definition}

 From Proposition \ref{2}, the integral in \eqref{1} converges absolutely. When $h=1$, $\eta_h(D^M)$ is the $\eta$-invariant of Atiyah-Patodi-Singer \cite{APS}. For general $h\in H$, it coincides with the equivariant $\eta$-invariant introduced by Donnelly \cite{Donnelly78}.

\begin{definition}\label{np}
    For $s\in \R$, set
\begin{equation}\label{4}
    \Lambda_h(s)=\frac{2}{\pi}\int_{0}^{\infty}\trace\left[hD^Me^{-t(D^{M,2}+s^2)}\right]dt.
\end{equation}
\end{definition}

\begin{proposition}\label{ap}
    For $h\in H$,
the function $\Lambda_h$ is even and analytic on $\mathbb{R}$. Moreover, there exists $ C>0$, such that for all $s\in \mathbb{R}$, 
\begin{align}\label{aq}
\left|\Lambda_h(s)\right|\leqslant \frac{C}{1+|s|^3}.
\end{align}
We have the identity,
    \begin{equation}\label{eta and z}
        \eta_h(D^M)=\int_0^{+\infty}\Lambda_h(s)ds.
    \end{equation}
\end{proposition}

\begin{proof}
For $s\in \mathbb{R}$, we have the identity, 
\begin{align}\label{at}
\int_{0}^{\infty}t^{1/2}e^{-ct-s^2t}dt= \frac{\sqrt{\pi}}{2(c+s^{2})^{3/2}}.
\end{align}
From \eqref{au}, \eqref{at}, the integral in \eqref{4} converges absolutely to an even analytic function on $\mathbb{R}$, and satisfies the estimate in \eqref{aq}. Moreover we can apply the Fubini's theorem to obtain
\begin{equation}\label{6}
    \begin{split}
    \int_{0}^{+\infty}\Lambda_h(s)ds&=\frac{2}{\pi}\int_{0}^{+\infty}\int_{0}^{+\infty}e^{-s^2t}\trace[hD^Me^{-tD^{M,2}}]ds dt\\ 
    &=\frac{1}{\sqrt{\pi}}\int_{0}^{+\infty}t^{-1/2}\trace\left[hD^Me^{-tD^{M,2}}\right]dt.
    \end{split}
\end{equation}
By using \eqref{1}, \eqref{6}, we obtain \eqref{eta and z}.
\end{proof}

\section{A dynamical zeta function}\label{qu}
In this section, we  construct a formal dynamical zeta function associated to a flow twisted by a compact group action. When the group is trivial, our zeta function is an analogue of the logarithm of Selberg zeta function \cite{Selberg56} and its extensions by Millson \cite{JJMillson} and Moscovici-Stanton \cite{Moscovici-Stanton1989}. 

This section is organized as follows. In Section \ref{fp}, we recall the definitions of equivariant characteristic classes. In Section \ref{f8}, given a flow and a group action,  we construct the zeta function as a Dirichlet series over the set of periods of a dynamic flow.

\subsection{Equivariant characteristic classes}\label{fp}

Let $M$ be a compact manifold of dimension $2n+1$. Let $H$ be a Lie group. In this section, we assume that $H$ acts trivially on $M$. Let $E$ be a real $H$-equivariant vector bundle on $M$. We assume that there exists an $H$-invariant connection $\nabla^E$ on $E$.

Take $h\in H$. Using the spectral decomposition of $h$, we split $E$ into the characteristic subbundle $E_1$ associated with eigenvalue $1$ and its invariant complement $E_{\ne1}$,
\begin{align}\label{f4}
E=E_1\oplus E_{\ne1}.
\end{align}
Since $h$ commutes with $\nabla^E$, both $E_1$ and $E_{\ne1}$ are smooth subbundles of $E$. We denote by $\nabla^{E_1}$ and $\nabla^{E_{\ne1}}$ the induced connections, and by $R^{E_1}$ and $R^{E_{\ne1}}$ their curvatures. We assume that $E_{\ne1}$ has even rank. Put
\begin{align}\label{g0}
\begin{split}
\widehat A_h(E,\nabla^E)={}&\left|\det[1-h]|_{E_{\ne1}}\right|^{-1/2}
\det{}^{1/2}\left[\frac{\frac{1}{4i\pi}R^{E_1}}{\sinh\left(\frac{1}{4i\pi}R^{E_1}\right)}\right]\\
&\quad\cdot i^{-\frac{1}{2}\operatorname{rk}E_{\ne1}}\left(\frac{\det[1-h]|_{E_{\ne1}}}{\det\left[1-h\exp\left(-\frac{1}{2i\pi}R^{E_{\ne1}}\right)\right]|_{E_{\ne1}}}\right)^{1/2}
\in\Omega^{\mathrm{even}}(M,\mathbf C).
\end{split}
\end{align}
Here, if $\alpha$ is a differential form of positive degree, $(1+\alpha)^{1/2}$ is given by its finite Taylor series expansion. By definition, the $0$-degree part of \eqref{g0} is
\begin{align}\label{gf}
\left[\widehat A_h(E,\nabla^E)\right]^{(0)}=i^{-\frac{1}{2}\operatorname{rk}E_{\ne1}}\left|\det[1-h]|_{E_{\ne1}}\right|^{-1/2}.
\end{align}

We equip the tangent bundle $TM$ with an auxiliary metric $g^{TM}$ and a Euclidean connection $\nabla^{TM}$. Let $c(TM)$ be the Clifford algebra of $(TM,g^{TM})$. We denote by $\mathrm{o}(TM)$ the real orientation line bundle of $TM$.

Let $F$ be a complex $H$-equivariant vector bundle over $M$.

\begin{assumption}\label{g1}
We assume that:
\begin{enumerate}
  \item $F$ is a $c(TM)$-module, and the $c(TM)$-actions commute with $H$;
  \item there exists  an $H$-invariant Clifford connection $\nabla^F$ on $F$.
\end{enumerate}
\end{assumption}
\begin{remark}
  The existence of a $c(TM)$-module structure and a Clifford connection is independent of $g^{TM}$, $\nabla^{TM}$.
\end{remark}

 Let $R^{F/S^{TM}}$ be the twisting curvature of the Clifford module $F$ in \cite[Proposition 3.43]{BGV}. If $R^F$ and $R^{TM}$ be the curvatures of $\nabla^F$ and $\nabla^{TM}$, and if  $e_1,\dots, e_{2n+1}$ is an orthonormal basis of $TM$, we have
\begin{align}\label{hw}
R^{F/S^{TM}}= R^F-\frac{1}{4}\left\langle R^{TM}e_i, e_j \right\rangle_{g^{TM}} c(e_i)c(e_j)\in \Omega^2(M, \ENDO_{c(TM)}(F)).
\end{align}
By Assumption \ref{g1}, $R^{F/S^{TM}}$ is $H$-invariant. Analogue to \cite[\S 4.1]{BGV}, we define the relative Chern character form,
\begin{align}\label{gi}
  \begin{split}
&\ch_h(F/S^{TM},\nabla^F)\\ &\quad =2^{-n}i^{n-1}\Tr^F\left[ c(e_1)\dots c(e_{2n+1}) h \exp\left(-\frac{R^{F/S^{TM}}}{2i\pi}\right) \right]\in \Omega^{\mathrm{even}}(M, \mathrm{o}(TM)).
  \end{split}
\end{align}

  By similar arguments as the proof of \cite[Proposition 1.41]{BGV}, the cohomology class of $\ch_h(F/S^{TM},\nabla^F)$ depends only on the $c(TM)$-module structure on $F$, and  is independent of $g^{TM}$, $\nabla^{TM}$, $\nabla^F$.

  \begin{definition}\label{g2}
Let $\alpha\in \Omega^1(M,\mathbb{C})$ be a closed one form. Put 
\begin{align}\label{g3}
\mathcal{I}_{h, \alpha}(E,F)=i^{\frac{1}{2}\operatorname{rk}E_{\ne1}}\int_M \widehat{A}_h(E,\nabla^E)\ch_h(F/S^{TM},\nabla^F)\alpha\in \mathbb{C}.
\end{align}
  \end{definition}

  \begin{remark}\label{m3}
If $M$ is even dimensional, we use the convention $\mathcal{I}_{h, \alpha}(E,F)=0$.
  \end{remark}

\subsection{A formal zeta function}\label{f8}
Let $\mathcal{M}$ be a compact manifold. Let $\mathcal{H}$ be a compact  Lie group, which acts on $\mathcal{M}$. Let $(\varphi_t)_{t\in \mathbb{R}}$ be an $\mathcal{H}$-invariant smooth flow on $\mathcal{M}$, with associated generator $V$. Then $\mathcal{H}\times \mathbb{R}$ acts on $\mathcal{M}$.

Fix an element $h\in \mathcal{H}$. We say that $\ell>0$ is an $h$-period if there exists $x\in \mathcal{M}$ such that 
\begin{align}\label{hy}
\varphi_\ell^{-1}h x  = x.
\end{align}
We denote by $\mathcal{P}_h$ the set of $h$-periods.

\begin{definition}\label{i6}
For $\ell \in \mathcal{P}_h$, put
\begin{align}\label{fj}
{M}_\ell=\{ x \in \mathcal{M} : \varphi_\ell^{-1}h x  = x \}.
\end{align}
\end{definition}

Then $M_\ell$ is preserved by the flow $(\varphi_t)_{t\in \mathbb{R}}$ and $h$. Let $H_\ell$ be the cyclic subgroup of $\mathcal{H}\times \mathbb{R}$ generated by $\varphi_\ell^{-1}h$. It acts trivially on $M_\ell$.

Note that $\varphi_\ell^{-1}h$ acts as differential on $T\mathcal{M}|_{M_\ell}$. 
We apply the decomposition \eqref{f4} with $(E,h)=(T\mathcal{M}|_{M_\ell},\varphi_\ell^{-1}h)$, then we have 
\begin{align}\label{fd}
T\mathcal{M}|_{{M}_\ell}=T\mathcal{M}|_{{M}_\ell, 1}\oplus T\mathcal{M}|_{{M}_\ell, \neq 1}.
\end{align}

Let $F$ be an $\mathcal{H}$-equivariant complex vector bundle over $\mathcal{M}$. We lift $(\varphi_t)_{t\in \mathbb{R}}$ to an $\mathcal{H}$-invariant flow on $F$.

\begin{assumption}\label{g4} 
  We assume that:
  \begin{enumerate}
    \item the set of periods $\mathcal{P}_h$ is discrete in $[0,+\infty)$;
    \item for each $\ell\in \mathcal{P}_h$, the fixed-point set $M_\ell$ is a closed submanifold of $\mathcal{M}$;
    \item there exists a smooth 1-form $\alpha\in \Omega^1(\mathcal{M},\mathbb{R})$ with $\alpha(V)=1$ such that for any $\ell\in \mathcal{P}_h$, $d\alpha|_{M_\ell} = 0$.
  \end{enumerate}
Moreover, for $\ell\in \mathcal{P}_h$, for any odd dimensional component $M_{\ell,0}$ of $M_\ell$,
  \begin{enumerate}[resume]
    \item there exists an $H_\ell$-invariant connection on $T\mathcal{M}|_{M_{\ell,0}}$, and $T\mathcal{M}|_{M_{\ell,0},\ne1}$ has even rank;
    \item the restricted bundle $F|_{M_{\ell,0}}$ satisfies Assumption \ref{g1} with respect to $H_{\ell}$.
  \end{enumerate}
\end{assumption}

 We choose a $1$-form $\alpha$ in Assumption \ref{g4} (3). Under Assumption \ref{g4}, the index $\mathcal{I}_{\varphi_\ell^{-1}h, \alpha}(TM_{\ell}\oplus T\mathcal{M}|_{M_\ell, \neq 1}, F|_{M_\ell})$ introduced in Definition \ref{g2} and in Remark \ref{m3} is well-defined.

 \begin{remark}
  We note that $T\mathcal{M}|_{{M}_\ell, 1}/TM_\ell$ does not contribute to our index $\mathcal{I}_{\varphi_\ell^{-1}h, \alpha}(TM_{\ell}\oplus T\mathcal{M}|_{M_\ell, \neq 1}, F|_{M_\ell})$.
 \end{remark}

\begin{definition}\label{f9}
For $h\in \mathcal{H}$, the formal zeta function $\Xi_{\varphi, h}(s)$ for $s\in \mathbb{R}$ is defined by the series
\begin{align}\label{fa}
\Xi_{\varphi, h}(s)=\frac{i}{\pi}\sum_{\ell\in \mathcal{P}_h}\mathcal{I}_{\varphi_\ell^{-1}h, \alpha}(TM_{\ell}\oplus T\mathcal{M}|_{M_\ell, \neq 1}, F|_{M_\ell}) {e^{-s\ell}}/{\ell}.
\end{align}
\end{definition}

\subsection{Non-degenerate flow}
In this section, $\mathcal{M}$ will be a compact manifold with dimension $2m+1$. We assume that $(\varphi_t)_{t\in \mathbb{R}}$ has non-vanishing generator $V$, and that for each $\ell\in \mathcal{P}_h$, the linearized Poincar\'e map $\varphi_\ell^{-1}h: T\mathcal{M}|_{M_\ell}\to T\mathcal{M}|_{M_\ell}$ has no eigenvalue $1$ other than the flow direction. Then $M_\ell$ consists of 1-dimensional closed orbits. In this case, conditions (2)--(5) in Assumption \ref{g4} are automatically satisfied. 

For $\ell\in \mathcal{P}_h$, let $M_{\ell, i}$, $i\in I_\ell$ be connected components of $M_\ell$. From (1) in Assumption \ref{g1}, $F$ is naturally $\mathbb{Z}_2$-graded, with grading operator $-ic(V)/|V|_{g^{TM_\ell}}$. Let $m_{\ell, i}\in \mathbb{R}$ be the multiplicity of $M_{\ell,i}$ with respect to $h$, then 
\begin{align}\label{m4}
\ell=m_{\ell,i}  \int_{M_{\ell,i}}\alpha \in \mathbb{R}.
\end{align}

From \eqref{gf}, \eqref{gi}, \eqref{g3}, we see that 
\begin{align}\label{i8}
\mathcal{I}_{\varphi_\ell^{-1}h, \alpha}(TM_{\ell}\oplus T\mathcal{M}|_{M_\ell, \neq 1}, F|_{M_\ell})=\sum_{i\in I_\ell} \frac{\Tr_\text{s}^{F|_{M_{\ell,i}}}[\varphi_\ell^{-1}h]\cdot \ell/ m_{\ell,i}}{\big|\det[1-\varphi_\ell^{-1}h]|_{T\mathcal{M}|_{M_{\ell,i}, \neq  1}}\big|^{1/2}}
\end{align}

And the formal zeta function is given by 
\begin{align}\label{i9}
\Xi_{\varphi, h}(s)=\frac{i}{\pi}\sum_{\ell\in \mathcal{P}_h}\sum_{i\in I_\ell} \frac{\Tr_\text{s}^{F|_{M_{\ell,i}}}[\varphi_\ell^{-1}h]}{\big|\det[1-\varphi_\ell^{-1}h]|_{T\mathcal{M}|_{M_{\ell,i}, \neq  1}}\big|^{1/2}}e^{-s\ell}/m_{\ell,i}.
\end{align}

\section{Symmetric space and locally symmetric space}\label{ia}
The purpose of this section is to introduce a group action on locally symmetric spaces, and to study the period set of geodesic flows.

This section is organized as follows. In Section \ref{gk}, we introduce a reductive pair $(G, K)$ and review some basic geometric concepts on the associated symmetric space $X$. In Section \ref{hz}, we introduce an extension of the pair $(G,K)$ by a compact group, and construct a group action on $X$. In Section \ref{6j}, we follow Bismut \cite[\S 3]{bismutred} and Liu \cite[\S 2]{liu23} to study the geometry of the minimizing sets of semisimple isometries. In Section \ref{my}, we study the geodesic flow on $TX$.  In Section \ref{i0}, we consider locally symmetric spaces.


\subsection{The symmetric space of the pair $(G,K)$}\label{gk}

Let $G$ be a connected real reductive Lie group with Cartan involution $\theta$ (see \cite[\S 1.1]{knapp}). Let $K$ be the fixed point set of $\theta$, then $K$ is connected and is a maximal compact subgroup of $G$. Let $\mathfrak{g}$, $\mathfrak{k}$ be the Lie algebras of $G$ and $K$ respectively. The Cartan involution $\theta$ induces a Lie algebra automorphism of $\mathfrak{g}$, which is still denoted by $\theta$. Then $\mathfrak{k}$ is the eigenspace of $\theta$ associated to the eigenvalue $1$. Let $\mathfrak{p}$ be the eigenspace of $\theta$ associated to the eigenvalue $-1$. We have the global Cartan decomposition $\mathfrak{p}\times K\simeq G$, which is given by $(a, k)\to \exp(a) k\in G$. We also have the Cartan decomposition of $\mathfrak{g}$,
\begin{align}\label{7}
\mathfrak{g}=\mathfrak{p}\oplus \mathfrak{k}.
\end{align} 
Moreover,
\begin{align}\label{8}
&[\mathfrak{k},\mathfrak{k}]\subset \mathfrak{k}, &[\mathfrak{k},\mathfrak{p}]\subset \mathfrak{p}, &&[\mathfrak{p},\mathfrak{p}]\subset \mathfrak{k}.
\end{align}
Set 
\begin{align}\label{pb}
&m=\dim \mathfrak{p}, &&n=\dim \mathfrak{k}.
\end{align}

Let $B$ be a non-degenerate bilinear symmetric form on $\mathfrak{g}$, which is invariant under the adjoint action of $G$ and the Cartan involution $\theta$. We assume also that $B$ is positive on $\mathfrak{p}$ and negative on $\mathfrak{k}$. Let $\left\langle \cdot, \cdot \right\rangle = -B(\cdot,\theta\cdot)$ be the scalar product induced by $B$, which is invariant under $\theta$ and the adjoint action of $K$. Let $|\cdot|$ be the corresponding norm on $\mathfrak{g}$. The decomposition in \eqref{7} is orthogonal with respect to $B$ and $\left\langle \cdot, \cdot \right\rangle$. 

Let $U(\mathfrak g)$ be the universal enveloping algebra of $\mathfrak g$. Let $C^\mathfrak g\in U(\mathfrak g)$ be the Casimir operator. If $e_1,\dots,e_{m+n}$ is an orthonormal basis of $\mathfrak g$, with dual basis $e_1^*,\dots,e_{m+n}^*$ with respect to $B$, then 
\begin{align}\label{pd}
C^\mathfrak{g}=-\sum_{i=1}^{m+n}e_i^* e_i.
\end{align}

 Let $\omega^{\mathfrak{g}}\in \Omega^1(G, \mathfrak{g})$ be the canonical left invariant one form on $G$. With respect to the splitting \eqref{7}, we write 
\begin{align}\label{9}
\omega^{\mathfrak{g}}=\omega^{\mathfrak{p}}+\omega^{\mathfrak{k}}.
\end{align} 

Let $X=G/K$ be the symmetric space associated to $(G,K)$, equipped with the natural left $G$-action. 
Let 
\begin{align}\label{m5}
p: G\to X
\end{align}
be the canonical projection. It endows $G$ with the structure of a $K$-principal bundle over $X$. Then $\omega^{\mathfrak{k}}$ is a connection form on the principal bundle $G$. From \cite[\S 2.1]{bismutred}, its curvature is given by
\begin{align}\label{a}
\Omega^{\mathfrak{g}}=-\frac{1}{2} [\omega^{\mathfrak{p}},\omega^{\mathfrak{p}}].
\end{align} 
Note that the adjoint action of $K$ preserves $\mathfrak{p}$, we have the identification
\begin{align}\label{b}
TX=G\times_{K}\mathfrak{p}.
\end{align}
The restriction of $\left\langle \cdot, \cdot \right\rangle$ on $\mathfrak{p}$ induces a Riemannian metric $g^{TX}$ on $TX$. And the corresponding Levi-Civita connection coincides with the connection induced by $\omega^{\mathfrak{k}}$.

Let $F$ be a Hermitian space, and let $\rho^{F}: K\to \mathrm{U}(F)$ be a unitary representation of $K$. The associated vector bundle
\begin{align}\label{gp}
E=G\times_K F
\end{align}
equips with induced metric $g^E$ and Hermitian connection $\nabla^E$. The group $G$ acts on the left on $E$, preserving $g^E$ and $\nabla^E$.

\subsection{A group action on $X$}\label{hz}
In this section, we follow the constructions in Liu \cite[\S 2.3]{liu23}.
 Let $\mathrm{Aut}(G)$ be the automorphism group of $G$. By \cite[\S 10.2]{Bourbaki}, $\mathrm{Aut}(G)$ is a Lie group\footnote{If $G$ is semisimple, $\mathrm{Aut}(G)$ has finitely many connected components.}.  Put 
    \begin{align}\label{f}
     \mathrm{Aut}_{\theta, B}(G)=\left\{\phi\in \mathrm{Aut}(G) \mid \phi\theta=\theta\phi, \phi \text{ preserves } B \right\}.
    \end{align}
    Then $\mathrm{Aut}_{\theta, B}(G)$ is a compact Lie subgroup of $\mathrm{Aut}(G)$, and preserves the subgroup $K$. Let $\Sigma$ be a compact subgroup of $\mathrm{Aut}_{\theta, B}(G)$. Set 
    \begin{align}\label{g}
    &\overline{G}=G\rtimes \Sigma, &\overline{K}=K\rtimes \Sigma.
    \end{align}
We have the obvious morphism of short exact sequences,

\begin{equation}\label{k}
\xymatrix{
    0 \ar[r] & K \ar[r] \ar[d] & \overline{K} \ar[r] \ar[d] & \Sigma \ar[r] \ar@{=}[d] & 0 \\
    0 \ar[r] & G \ar[r] & \overline{G} \ar[r] & \Sigma \ar[r] & 0.
}
\end{equation}

\begin{remark}
    Note that the group $\overline{G}$ is not necessarily reductive. For instance, if $G=\mathbb{R}^n$, $n\geqslant 2$, and if $\Sigma=\mathrm{O}(n)$, then $\overline{G}=\mathbb{R}^n\rtimes \mathrm{O}(n)$ is not reductive.
\end{remark}

The Cartan involution $\theta$ extends as an automorphism to to $\overline{G}$, such that if  $g\in G$, $\sigma\in \Sigma$, 
\begin{align}\label{qk}
\theta(g, \sigma)=(\theta g, \sigma).
\end{align}

Let $\overline{\mathfrak{g}}$, $\overline{\mathfrak{k}}$ be the Lie algebras of $\overline{G}$, $\overline{K}$. We have the decomposition, 
\begin{align}\label{oy}
\overline{\mathfrak{g}}=\mathfrak{p}\oplus \overline{\mathfrak{k}},
\end{align}
and a decomposition $\mathfrak{p}\times \overline{K}\simeq \overline{G}$, $(a,k)\to \exp(a)k\in \overline{G}$. 

 The adjoint action of $\overline{G}$ on $\overline{\mathfrak{g}}$ preserves $\mathfrak{g}$ and the bilinear form $B$. The adjoint action of $\overline{K}$ preserves the decomposition $\mathfrak{g}=\mathfrak{p}\oplus \mathfrak{k}$ and the scalar product $\left\langle \cdot, \cdot \right\rangle$ on $\mathfrak{g}$.

The nature embedding $G\to \overline{G}$ induces the identification
\begin{align}\label{gm}
X = \overline{G}/\overline{K}.
\end{align}
We still denote the nature projection by $p: \overline{G}\to X$. The $G$-action on $X$ extends to an isometric action of $\overline{G}$. In particular, if $\sigma\in \Sigma$, $g\in G$, we have 
\begin{align}\label{m6}
(1,\sigma)\cdot pg=p(\sigma g).
\end{align}
 Similar to \eqref{gm}, we have the identification
\begin{align}\label{gn}
TX=\overline{G}\times_{\overline{K}}\mathfrak{p}.
\end{align}

 If the unitary representation $\rho^F$ extends to $\overline{\rho}^{F}: \overline{K}\to \mathrm{U}(F)$, then we have the identification 
\begin{align}\label{gq}
E=\overline{G}\times_{\overline{K}}F.
\end{align}
The action of $\overline{G}$ on $X$ lifts to $E$, preserving the metric $g^{E}$ and the Hermitian connection $\nabla^{E}$.

\subsection{Semisimple isometries and minimizing sets}\label{6j}

For $g, g'\in \overline{G}$, put
\begin{align}\label{ak}
C(g)g'= g g' g^{-1}.
\end{align}
For $\gamma\in \overline{G}$, put
\begin{align}\label{gw}
Z(\gamma)=\left\{ g\in G \mid g\gamma=\gamma g \right\}.
\end{align}
For $a\in \overline{\mathfrak{g}}$, put 
\begin{align}\label{h7}
Z(a)=\left\{ g\in G \mid \mathrm{Ad}(g)a=a \right\}.
\end{align}
Then $Z(\gamma)$ and $Z(a)$ are closed subgroups of $G$. Let $\mathfrak{z}(\gamma)$, $\mathfrak{z}(a)$ denote their Lie algebras.

Recall that $\overline{G}$ acts on $X$ isometrically. Let $d: X\times X\to \mathbb{R}_+$ be the Riemannian distance on $X$. For $\gamma\in \overline{G}$ and $x\in X$, set 
\begin{align}\label{mz}
d_\gamma(x)=d(x, \gamma x).
\end{align}
Let
\begin{align}\label{nr}
&m_{\gamma}=\inf_{x\in X}d_{\gamma}(x), &&X(\gamma)=d_{\gamma}^{-1}(m_{\gamma}).
\end{align}

\begin{definition}\label{s}\cite[\S 6.1]{BaGS}
An element $\gamma\in \overline{G}$ is called semisimple if $X(\gamma)\neq \emptyset$.
A semisimple element $\gamma\in \overline{G}$ is called elliptic if $m_\gamma=0$.
\end{definition}

We assume that $\gamma\in \overline{G}$ is semisimple. For $g\in \overline{G}$, 
 $\gamma'=C(g)\gamma$ is still semisimple, and 
\begin{align}\label{hf}
&X(\gamma')=g X(\gamma), &&m_{\gamma}=m_{\gamma'}.
\end{align}

In particular, the action of $Z(\gamma)$ preserves $X(\gamma)$.
The following fundamental result is established in Bismut \cite[Theorem 3.1.2]{bismutred} and Liu \cite[Theorem 2.7]{liu23}.

\begin{theorem}\label{t}
If $g\in G$ and $x=pg\in X$, then $x\in X(\gamma)$ if and only if there exist $a\in \mathfrak{p}$ and $k\in \overline{K}$ such that 
    \begin{align}\label{gs}
    &\gamma=C(g)(e^{a}k^{-1}), &&\mathrm{Ad}(k)a=a.
    \end{align}
    Moreover, for $x\in X(\gamma)$, the path $t\in [0,1]\mapsto x_{t}=pge^{ta}$ is the unique geodesic connecting $x$ and $\gamma x$, and we have $m_{\gamma}=|a|$. Finally, $k\in \overline{K}$ is the parallel transport along this geodesic.
\end{theorem}

 By Theorem \ref{t}, up to conjugation by an element in $G$, we can and we will assume that there exist $a\in \mathfrak{p}$ and $k\in \overline{K}$ such that 
\begin{align}\label{10}
&\gamma=e^{a}k^{-1}, &&\mathrm{Ad}(k)a=a.
\end{align}

From \cite[(2.52)]{liu23}, we have 
\begin{align}\label{gz}
&Z(\gamma)=Z(a)\cap Z(k^{-1}),  &&\mathfrak{z}(\gamma)= \mathfrak{z}(a)\cap \mathfrak{z}(k^{-1}).
\end{align}

 Put 
\begin{align}\label{gy}
&\mathfrak{p}(\gamma)=\mathfrak{z}(\gamma)\cap \mathfrak{p}, &&\mathfrak{k}(\gamma)=\mathfrak{z}(\gamma)\cap  \mathfrak{k}.
\end{align} 
By \eqref{gz}, we see that $\theta$ acts on $\mathfrak{z}(\gamma)$, so that 
\begin{align}\label{h0}
\mathfrak{z}(\gamma)=\mathfrak{p}(\gamma)\oplus \mathfrak{k}(\gamma).
\end{align}
Also, $a$ lies in the center of $\mathfrak z(\gamma)$. Let $\mathfrak z^{a,\perp}(\gamma)$ and $\mathfrak p^{a,\perp}(\gamma)$ be the orthogonal complements of $a$ in $\mathfrak z(\gamma)$ and $\mathfrak p(\gamma)$. Then
\begin{align}\label{qxj}
\mathfrak z^{a,\perp}(\gamma)=\mathfrak p^{a,\perp}(\gamma)\oplus\mathfrak k(\gamma).
\end{align}
Let $Z^{a,\perp,0}(\gamma)$ be the connected subgroup of $Z^0(\gamma)$ with Lie algebra $\mathfrak z^{a,\perp}(\gamma)$.
Put 
\begin{align}\label{q9}
&r=\dim \mathfrak{z}(\gamma), &&p=\dim \mathfrak{p}(\gamma), && q=\dim \mathfrak{k}(\gamma).
\end{align}

Set 
\begin{align}\label{gt}
K(\gamma)=Z(\gamma)\cap  K.
\end{align}
Then $\mathfrak{k}(\gamma)$ is the Lie algebra of $K(\gamma)$. Let $Z^0(\gamma)$ (resp. $K^0(\gamma))
$ be the identity component of $Z(\gamma)$ (resp. $K(\gamma))$. Now we recall a result of \cite[Theorem 3.3.1]{bismutred}, \cite[Theorem 2.11]{liu23}. 
\begin{theorem}\label{h2}
The set $X(\gamma)$ is preserved by $\theta$. Moreover,
\begin{align}\label{h3}
X(\gamma)=X(e^{a})\cap  X(k^{-1}).
\end{align}
In addition, $X(\gamma)$ is a totally geodesic submanifold of $X$. In the geodesic coordinate system centered at $x_0=p1$, we have
\begin{align}\label{h4}
X(\gamma)=\mathfrak{p}(\gamma).
\end{align}

The action of $Z(\gamma)$ (resp. $Z^0(\gamma))$ on $X(\gamma)$ is transitive. We have the following identification of  $Z(\gamma)$- (resp. $Z^0(\gamma)$-)manifolds,
\begin{align}\label{h5}
X(\gamma)\simeq Z(\gamma)/K(\gamma)\left( \text{resp. } Z^0(\gamma)/K^0(\gamma)  \right).
\end{align}
The map $g\in Z^{a,\perp,0}(\gamma)\mapsto pg\in X$ surjects onto a convex submanifold $X^{a,\perp}(\gamma)$ of $X(\gamma)$, and
\begin{align}\label{lzx}
X^{a,\perp}(\gamma)=Z^{a,\perp,0}(\gamma)/K^0(\gamma).
\end{align}
If $a\neq0$, we have the identification of Riemannian $Z^0(\gamma)$-manifolds,
\begin{align}\label{pxq}
X(\gamma)\simeq X^{a,\perp}(\gamma)\times\mathbb R,
\end{align}
so that the action of $e^{ta}$ on $X(\gamma)$ is the translation by $t|a|$ on $\mathbb R$. In particular, $\gamma$ acts on $X(\gamma)$ by translation by $|a|$.
\end{theorem}

\begin{remark}
Let $\overline Z(\gamma)$ be the centralizer of $\gamma$ in $\overline G$, and put $\overline K(\gamma)=\overline Z(\gamma)\cap\overline K$. By \eqref{h5}, we have the identification of $\overline Z(\gamma)$-manifolds,
\begin{align}\label{nzb}
X(\gamma)\simeq\overline Z(\gamma)/\overline K(\gamma).
\end{align}
\end{remark}

Note that $Z^0(\gamma)$ is a connected reductive Lie subgroup of $G$ in the sense of \cite[\S 7.2]{knappbeyond}, equipped with Cartan involution $\theta|_{Z^0(\gamma)}$, and invariant bilinear form $B|_{Z^0(\gamma)}$. By \eqref{h5},  $X(\gamma)$ is the corresponding symmetric subspace of $X$. As in \eqref{b}, we have 
\begin{align}\label{h1}
TX(\gamma)=Z^0(\gamma)\times_{K^0(\gamma)}\mathfrak{p}(\gamma).
\end{align}

Let $\mathfrak{p}^{\perp}(\gamma)$ be the orthogonal complement of $\mathfrak{p}(\gamma)$ in $\mathfrak{p}$. The adjoint action of $K^{0}(\gamma)$ preserves $\mathfrak{p}^{\perp}(\gamma)$. Let $N_{X(\gamma)/X}$ be the normal bundle of $X(\gamma)\subset X$. Then 
\begin{align}\label{1j}
{N}_{X(\gamma)/X}=Z^{0}(\gamma)\times_{K^{0}(\gamma)}\mathfrak{p}^{\perp}(\gamma).
\end{align}

From \cite[Theorem 3.4.1]{bismutred}, \cite[Theorem 2.13]{liu23}, we have the diffeomorphism of $Z^{0}(\gamma)$-manifolds,
\begin{align}\label{1l}
(g,f)\in Z^{0}(\gamma)\times_{K^{0}(\gamma)}\mathfrak{p}^{\perp}(\gamma)\to p(g\exp(f))\in X.
\end{align}

\subsection{Geodesic flow and the minimizing sets}\label{my} By \eqref{a}, $(X, g^{TX})$ has non-positive sectional curvature.
Let $\pi: \mathcal{X}\to X$ be the total space of the tangent bundle $TX$.  Using the Levi-Civita connection $\nabla^{TX}$, we have the horizontal and vertical splitting
\begin{align}\label{hc}
T\mathcal{X}=T^H\mathcal{X}\oplus T^V\mathcal{X}\simeq \pi^*(TX\oplus TX).
\end{align}

Let $(\varphi_t)_{t\in \mathbb{R}}$ denote the geodesic flow on $\mathcal{X}$.
Recall that $\gamma\in \overline{G}$ is given by \eqref{10}.  Put 
\begin{align}\label{h8}
\mathcal{F}_{\gamma}=\left\{ z\in \mathcal{X} \mid \varphi_1^{-1}\gamma(z)=z \right\}.
\end{align}

Let $a^{TX}\in C^{\infty}(X,TX)$ be vector filed induced by $a\in \mathfrak{p}$.

\begin{proposition}\label{h9}
The following identity holds:
\begin{align}\label{ha}
\mathcal{F}_{\gamma}=\left\{ (x,a_x^{TX})\in \mathcal{X} \mid x\in X(\gamma) \right\}.
\end{align}
\end{proposition}

\begin{proof}
By using Theorem \ref{t}, the argument follows precisely from the proof of \cite[Proposition 3.5.1]{bismutred}.
\end{proof}

 As in  \cite[\S 3.5]{bismutred}, we  use the notations
\begin{align}\label{n0}
&\mathfrak{z}_0=\mathfrak{z}(a), &&\mathfrak{p}_0=\mathfrak{z}_0 \cap  \mathfrak{p}, && \mathfrak{k}_0=\mathfrak{k}_0\cap  \mathfrak{k}.
\end{align}
Let $\mathfrak{z}_0^{\perp}$ (resp. $\mathfrak{p}_0^{\perp}$, $\mathfrak{k}_0^{\perp}$) be the orthogonal complement to $\mathfrak{z}_0$ (resp. $\mathfrak{p}_0$, $\mathfrak{k}_0$) in $\mathfrak{g}$ (resp. $\mathfrak{p}$, $\mathfrak{k}$) with respect to $\left\langle \cdot, \cdot \right\rangle$. Then we have
\begin{align}\label{oz}
  &\mathfrak{z}_0=\mathfrak{p}_0\oplus \mathfrak{k}_0,  &&\mathfrak{z}_0^\perp= \mathfrak{p}_0^{\perp}\oplus \mathfrak{k}_0^\perp.
\end{align}
 Note that $\mathrm{ad}(a)$ is an isomorphism on $\mathfrak{z}_0^{\perp}$ which exchanges $\mathfrak{p}_0^{\perp}$ and $\mathfrak{k}_0^{\perp}$. Put 
\begin{align}\label{hb}
\rho:(e,f)\in \mathfrak{p}_0^{\perp}\oplus \mathfrak{k}_0^{\perp}\to (e,-\mathrm{ad}(a)f)\in  \mathfrak{p}_0^{\perp}\oplus \mathfrak{p}_0^{\perp}.
\end{align}
Then $\rho$ is an isomorphism.

Now we describe the differential $d(\varphi_1^{-1}\gamma)$ at  $(x_0, a_{x_0}^{TX})\in \mathcal{F}_{\gamma}$. By \eqref{hc}, we identify  $T_{(x_0, a_{x_0}^{TX})}\mathcal{X}$ with $\mathfrak{p}\oplus \mathfrak{p}$.
The following result is an analogue of \cite[Theorem 3.2.5]{bismutred} and \cite[(5.31), (5.32)]{DKV}.

\begin{proposition}\label{hd}
The differential $d(\varphi_1^{-1}\gamma)$ at $(x_0, a_{x_0}^{TX})$ is given by
\begin{align}\label{he}
\begin{split}
    &d(\varphi_1^{-1}\gamma)|_{\mathfrak{p}_0\oplus \mathfrak{p}_0}=\begin{pmatrix}
        \mathrm{Ad}(k^{-1})|_{\mathfrak{p}_0} &-\mathrm{Ad}(k^{-1})|_{\mathfrak{p}_0}  \\ 
        0 &\mathrm{Ad}(k^{-1})|_{\mathfrak{p}_0}
    \end{pmatrix},\\ 
    &d(\varphi_1^{-1}\gamma)|_{\mathfrak{p}_0^{\perp}\oplus \mathfrak{p}_0^{\perp}}=\rho \mathrm{Ad}(\gamma)\rho^{-1}.
\end{split}
\end{align}
\end{proposition}

\begin{proof}
    For $k=1$, or more generally for $k\in K$, \eqref{he} are obtained in \cite[Theorem 3.2.5]{bismutred}. For general $k\in \overline{K}$, our proposition follows by using the identity $d(\varphi_1^{-1}\gamma)=d(\varphi_1^{-1}e^a)\circ\mathrm{Ad}(k^{-1})$.
\end{proof}

 Put
\begin{align}\label{nrx}
\mathcal N_\gamma=Z(\gamma)\times_{K(\gamma)}
\bigl(\mathfrak p^\perp(\gamma)\oplus\mathfrak p^\perp(\gamma)\bigr).
\end{align}
If we identify $X(\gamma)$ with $\mathcal{F}_\gamma$ via \eqref{ha}, using \eqref{he}, $\mathcal N_\gamma$ can be viewed as the characteristic subbundle of $T\mathcal X|_{\mathcal F_\gamma}$ associated with the eigenvalues of $d(\varphi_1^{-1}\gamma)$ different from $1$.

\subsection{Locally symmetric space and group actions}\label{i0}
Let $\Gamma\subset G$ be a cocompact torsion-free discrete subgroup of $G$. The group $\Gamma$ acts isometrically on the left on $X$. Set 
\begin{align}\label{1z}
Z=\Gamma\backslash X=\Gamma\backslash G/K.
\end{align}
 The Hermitian vector bundle $E$ descends to a Hermitian vector bundle on $Z$, which we still denote by $E$. 

Put 
\begin{align}\label{na}
\overline{N}(\Gamma)=\left\{ h\in \overline{G} \mid h\Gamma h^{-1}=\Gamma \right\}. 
\end{align}
Then $\overline{N}(\Gamma)$ is a closed subgroup of $\overline{G}$. Its left action descends to $Z$ and $E$.

Fix $h\in \overline{N}(\Gamma)$, we use the notation 
\begin{align}\label{hg}
\Gamma_h=h\cdot \Gamma\subset \overline{G}.
\end{align}
The adjoint action of $\Gamma$ preserves $\Gamma_h$. Let $[\Gamma_h]$ denote the set of adjoint orbits in $\Gamma_h$.

The following result is an extension of \cite[Lemma 2.16]{liu23}.

\begin{proposition}\label{21}
If $\gamma\in \Gamma_h$, then $\gamma$ is a semisimple element in $\overline{G}$. And $\Gamma\cap Z(\gamma)$ is a cocompact subgroup of $Z(\gamma)$.
\end{proposition}

\begin{proof}
    Recall that $\overline{Z}(\gamma)$ is the centralizer of $\gamma$ in $\overline{G}$. Since $\Gamma$ is also a cocompact discrete subgroup of $\overline{G}$, applying \cite[Lemmas 1, 2]{sel60} to $\overline{G}$ shows that $\gamma$ is semisimple and that $(\Gamma\cap \overline{Z}(\gamma))\backslash \overline{Z}(\gamma)$ is compact. Furthermore, since $Z(\gamma)$ is a closed subgroup of $\overline{Z}(\gamma)$, and using  $\Gamma\cap \overline{Z}(\gamma)=\Gamma\cap {Z}(\gamma)$, we see that $(\Gamma\cap Z(\gamma))\backslash Z(\gamma)$ is also compact, which completes the proof.
\end{proof}

\begin{proposition}\label{hs}
Given $h\in \overline{N}(\Gamma)$, there exists $C>0$ such that for any $x\in X$, $R\geqslant 0$, 
\begin{align}\label{p0}
\left|\left\{\gamma\in \Gamma_h \mid d_{\gamma}(x)\leqslant R  \right\}\right|\leqslant  Ce^{CR}, 
\end{align}
and 
\begin{align}\label{p2}
\left|\left\{[\gamma]\in [\Gamma_h] \mid m_{\gamma}\leqslant R  \right\}\right|\leqslant  Ce^{CR}.
\end{align}
\end{proposition}
\begin{proof}
Let $F\subset X$ be a fundamental domain of $\Gamma$ in $X$. Then $m=\sup_{x\in X}d(x, hx)=\sup_{x\in F}d(x, hx)<+\infty$. For any $x\in X$ and $R\geqslant 0$, we have 
\begin{align}\label{qj}
\left\{\gamma\in \Gamma_h \mid d_{\gamma}(x)\leqslant R  \right\}\subset h\cdot\left\{\gamma\in \Gamma \mid d_{\gamma}(hx)\leqslant R+m  \right\}.
\end{align}
It follows from \cite[Remark p.1, Lemma 2]{milnor68} or \cite[(3.19)]{mama15} that there exists $C'>0$ such that for any $x\in X$ and $R\geqslant 0$, we have
\begin{align}\label{nj}
\left|\left\{\gamma\in \Gamma \mid d_{\gamma}(x)\leqslant R  \right\}\right|\leqslant C'e^{C'R}.
\end{align}
By using \eqref{qj} and \eqref{nj}, we obtain \eqref{p0}. 

To show \eqref{p2}, we observe that if $[\gamma]\in [\Gamma_h]$ with $m_\gamma\leqslant R$, then there exists a representative $\gamma_0\in [\gamma]$ and a point $x\in F$ such that $d_{\gamma_0}(x)\leqslant R+1$. Fix $x_0\in F$ and let $m'=\sup_{x\in F}d(x, x_0)$. Then we have
\begin{align}\label{p3}
\left|\left\{[\gamma]\in [\Gamma_h] \mid m_{\gamma}\leqslant R  \right\}\right|\leqslant \left|\left\{\gamma\in \Gamma_h \mid d_{\gamma}(x_0)\leqslant R+2m'+1  \right\}\right|.
\end{align} 
Combining \eqref{p0} and \eqref{p3}, we obtain \eqref{p2}.
\end{proof}

Recall that $\mathcal{F}_{\gamma}\subset\mathcal{X}$ is the fixed point set of $\varphi_1^{-1}\gamma$. We denote by $\mathcal{Z}$ the total space of $TZ$. Let $\mu_\Gamma: \mathcal{X}\to \mathcal{Z}$ denote the nature projection.

\begin{proposition}\label{hl}
For $\gamma\in \Gamma_h$,  the nature projection $\pi^Z: \mathcal{Z}\to Z$ induce an identification
\begin{align}\label{hm}
\mu_\Gamma \left( \mathcal{F}_\gamma \right)\simeq (\Gamma\cap Z(\gamma))\backslash X(\gamma).
\end{align}
\end{proposition}
\begin{proof}
If we have $z\in \mathcal{F}_{\gamma}$, $u\in \Gamma$ with $uz\in \mathcal{F}_{\gamma}$, then  
\begin{align}\label{p5}
\gamma uz=\varphi_1 uz= u\varphi_1 z=u\gamma z.
\end{align}
This implies that $u^{-1}\gamma^{-1}u \gamma\in \Gamma$ has fixed points in $X$. Since $\Gamma$ is torsion free, the only elliptic element in $\Gamma$ is the identity, we have $u^{-1}\gamma^{-1}u\gamma=1$. Thus we have $u\in Z(\gamma)\cap  \Gamma$, and therefore
\begin{align}\label{hn}
\mu_\Gamma \left( \mathcal{F}_\gamma \right)=(\Gamma\cap Z(\gamma))\backslash \mathcal{F}_\gamma.
\end{align}
Then \eqref{hm} follows from Proposition \ref{h9} and \eqref{hn}.
\end{proof}

\begin{proposition}\label{hh}
If $\gamma$, $\gamma'\in \Gamma_h$ belong to the same class in $[\Gamma_h]$, then 
\begin{align}\label{hi}
\mu_\Gamma \left( \mathcal{F}_\gamma \right)=\mu_\Gamma \left( \mathcal{F}_{\gamma'} \right)
\end{align}
If they belong to distinct classes in $[\Gamma_h]$, then 
\begin{align}\label{hj}
\mu_\Gamma \left( \mathcal{F}_\gamma \right)\cap \mu_\Gamma \left( \mathcal{F}_{\gamma'}\right)=\emptyset.
\end{align}
\end{proposition}
\begin{proof}
If $\gamma$, $\gamma'\in \Gamma_h$ belong to the same class in $[\Gamma_h]$, then $\gamma'=C(u)\gamma$ for some $u\in \Gamma$. Therefore $\mathcal{F}_{\gamma'}=u \mathcal{F}_{\gamma}$, and we get \eqref{hi}.

For the second part, if $\mu_\Gamma \left( \mathcal{F}_\gamma \right)\cap \mu_\Gamma \left( \mathcal{F}_{\gamma'}\right)\neq \emptyset$, then there exist $z\in \mathcal{F}_{\gamma}$, $u\in \Gamma$ such that $uz\in \mathcal{F}_{\gamma'}$. By using the same arguments following \eqref{p5}, we see that  $u^{-1}\gamma^{\prime -1}u\gamma=1$, hence $\gamma$ and $\gamma'$ belongs to the same class. This completes the proof of our proposition.
\end{proof}

We denote by $S\mathcal{Z}$ the total space of the unit tangent bundle over $Z$. The geodesic flow restricts to $S\mathcal{Z}$, which we still denote by $(\varphi_t)_{t\in \mathbb{R}}$. 

We apply the construction in \eqref{f8} to $(S\mathcal{Z}, (\varphi_t)_{t\in \mathbb{R}}, h)$. In particular, for $\ell>0$, $M_\ell\subset S\mathcal{Z}$ is the fixed point set of $\varphi_\ell^{-1}h$. 
We have the following extension of \cite[Proposition 5.15]{DKV}.

\begin{proposition}\label{hp}
The fixed point set $M_{\ell}$ is a finite disjoint union of locally symmetric spaces 
\begin{align}\label{hq}
M_{\ell}\simeq \bigsqcup_{\substack{[\gamma]\in [\Gamma_{h}]\\ m_{\gamma}=\ell}}(\Gamma\cap Z(\gamma))\backslash X(\gamma).
\end{align}
\end{proposition}
\begin{proof}
From Propositions \ref{hs}-\ref{hh}, we get \eqref{hq}.
\end{proof}

\section{Twisted orbital integral and its geometric interpretation}\label{p7}
In this section, we study twisted orbital integrals and their geometric interpretation. We use the notations in Sections \ref{7t} and  \ref{ia}.

In Section \ref{ik}, we recall the definition of twisted orbital integrals. In Section \ref{qm}, we study their behaviour under the Cartan involution. In Section \ref{wqx}, we express the twisted orbital integrals in terms of characteristic forms on $X(\gamma)$.

\subsection{Twisted orbital integrals}\label{ik}
We assume that $\mathfrak{p}$ is odd dimensional and equipped with an orientation. We assume also that the adjoint action of $\overline{K}$ on $\mathfrak{p}$ preserves the orientation and lifts to the spin group $\mathrm{Spin}(\mathfrak{p})$. We fix from now on such a lift $\overline{\rho}^{\mathfrak{p}}: \overline{K}\to \mathrm{Spin}(\mathfrak{p})$.

Then $X$ is oriented and equips with a spin structure, both preserved by the left $\overline G$-action. Let $S^{TX}$ be the spinor of $TX$, and let $D^X: C^{\infty}(X, S^{TX}\otimes E)\to C^{\infty}(X, S^{TX}\otimes E)$ be the Dirac operator. The Dirac operator commutes with the action of $\overline{G}$.

Let $dv_G$ and $dv_K$ be the volume elements on $G$ and $K$ induced by $-B(\cdot,\theta\cdot)$, and let $dv_X$ be the Riemannian volume on $X$.

Let $p_t^X(x,x')\in \mathrm{Hom}((S^{TX}\otimes E)_{x'},(S^{TX}\otimes E)_x), x,x'\in X$ be the smooth kernel of $D^X \exp(-tD^{X,2})$ with respect to $dv_X$. For $t>0$, there exist $ C, C'>0$ such that for $x, x'\in X$, 
\begin{align}\label{n2}
|p_t^X(x,x')|\leqslant C\exp(-C' d^2(x,x')).
\end{align} 
For $g\in \overline{G}$, put 
\begin{align}\label{nb}
p_t^X(g)=p_t^X(p1, pg)g \in \mathrm{End}((S^{TX}\otimes E)_{p1}).
\end{align}

Let $\gamma\in\overline G$ be semisimple, and let $dv_{X(\gamma)}$ be the Riemannian volume on $X(\gamma)$.  We denote by $dv_{Z^0(\gamma)\backslash G}$ (resp. $dv_{K^0(\gamma)\backslash K}$) the volume elements on $Z^0(\gamma)\backslash G$ (resp. $K^0(\gamma)\backslash K$) induced by $-B(\cdot, \theta\cdot)$. Let $\mathrm{Vol}(K^0(\gamma)\backslash K)$ be the volume of $K^0(\gamma)\backslash K$ with respect to  $dv_{K^0(\gamma)\backslash K}$.

\begin{definition}\label{nc}\cite[\S 6]{Langlands80}, \cite[Definition 3.4]{liu23}
For $t>0$,  the twisted semisimple orbital integral associated to $\gamma$ is defined by 
\begin{align}\label{nd}
\Tr^{[\gamma]}[D^X \exp(-tD^{X,2})]=\frac{1}{\mathrm{Vol}(K^0(\gamma)\backslash K)}\int_{Z^0(\gamma)\backslash G}\Tr^{S^{TX}\otimes E}[p_t^X(g^{-1}\gamma g)]dv_{Z^0(\gamma)\backslash G}.
\end{align}
\end{definition}

\begin{remark}\label{rl}
Let $df$ denote the volume element on $\mathfrak{p}^\perp(\gamma)$ induced by $B|_{\mathfrak{p}^\perp(\gamma)}$. By \eqref{1l}, there exists a smooth positive function $r(f)$ on $\mathfrak{p}^\perp(\gamma)$, which is $K^0(\gamma)$-invariant, such that 
\begin{align}\label{pg}
dv_X=r(f)dv_{X(\gamma)}df.
\end{align}
Moreover  $r(0)=1$, and there exists $C>0$ such that for $f\in \mathfrak{p}^\perp(\gamma)$, 
\begin{align}\label{ph}
r(f)\leqslant C\exp(C|f|).
\end{align}

From $\eqref{1l}$ and \eqref{n2}-\eqref{ph}, we get 
\begin{align}\label{pi}
\Tr^{[\gamma]}[D^X \exp(-tD^{X,2})]=\int_{\mathfrak{p}^{\perp}(\gamma)}\Tr^{S^{TX}\otimes E}[ \gamma p_t^X(e^{f}p1, \gamma e^{f}p1) ]r(f)df.
\end{align}

From \eqref{n2}, \eqref{ph}, \eqref{pi}, we see that the  integral in \eqref{nd} converges.
\end{remark}

\begin{remark}\label{rm}
 As explained in \cite[\S 3.2]{liu23}, the twisted orbital integral depends only on the conjugacy class of $\gamma$ in $\overline{G}$.
\end{remark}

\subsection{Twisted orbital integral and Cartan involution}\label{qm}
Recall that the Cartan involution $\theta$ extends to an automorphism of $\overline{G}$. If $\gamma\in\overline G$ is semisimple, then $\theta\gamma$ is also semisimple.  The following result extends \cite[Corollary 3.3]{Moscovici-Stanton1989} for $\gamma=1$ and \cite[Proposition 5.1]{b19} for $\gamma\in G$.
\begin{proposition}\label{n8}
If $\gamma\in \overline{G}$ is semisimple, then for $t>0$,
\begin{align}\label{n9}
\Tr^{[\gamma]}[D^X \exp(-tD^{X,2})]=-\Tr^{[\theta\gamma]}[D^X \exp(-tD^{X,2})].
\end{align}
In particular, if $\gamma$ is elliptic, then 
\begin{align}\label{ql}
\Tr^{[\gamma]}[D^X \exp(-tD^{X,2})]= 0.
\end{align}
\end{proposition}
\begin{proof}
The proof is the same as that of \cite[Proposition 5.1]{b19}.
By \cite[(3.4), (3.25)]{b19}, the action of $\theta$ on $X$ lifts to $S^{TX}\otimes E$ such that $\theta D^X\theta^{-1}=-D^X$. By \eqref{nb}, we have
\begin{align}\label{rj}
p_t^X(\theta g)=-p_t^X(g).
\end{align}
Hence, by \eqref{nd} and \eqref{rj}, we get \eqref{n9}.
\end{proof}

\subsection{Geometric evaluations of $\Tr^{[\gamma]}\left[D^X\exp\left(-tD^{X,2}\right)\right]$}\label{wqx}\label{rd}
We use the notations of Section \ref{my}. Fix $\gamma=e^ak^{-1}$ as in \eqref{10}, with $a\neq0$.

\begin{theorem}\label{6l}
If $X(\gamma)$ is even dimensional, then for all $t>0$,
\begin{align}\label{6m}
\Tr^{[\gamma]}\left[D^X\exp\left(-tD^{X,2}\right)\right]=0.
\end{align}
\end{theorem}
\begin{proof}
We delay the proof to Section \ref{sg} following the method of Bismut \cite[\S 8]{b19}.
\end{proof}

Assume now that $X(\gamma)$ is odd dimensional.

By Proposition \ref{h9}, we identify $X(\gamma)$ with $\mathcal{F}_\gamma$ via $x\mapsto(x,a_x^{TX})$.  Recall that $X(\gamma)\simeq X^{a,\perp}(\gamma)\times \mathbb{R}$. The geodesic flow acts as translation on the $\mathbb R$-factor,
\begin{align}\label{zal}
\varphi_t(x',s)=(x',s+t|a|),\qquad x'\in X^{a,\perp}(\gamma),\quad s,t\in\mathbb R.
\end{align}
Let $a^*$ be the one-form on $X(\gamma)$ dual to $a^{TX}$.

We lift $\varphi_t$ to $(S^{TX}\otimes E)|_{X(\gamma)}$ by parallel transport along $t\mapsto\pi\varphi_t(x)$, $x\in X(\gamma)$, with respect to $\nabla^{S^{TX}\otimes E}$.

Recall that $\mathcal N_\gamma$ is defined in \eqref{nrx}, let $\widehat A_{\varphi_1^{-1}\gamma}(TX(\gamma)\oplus\mathcal N_\gamma)$ be the equivariant $\widehat A$-form of $TX(\gamma)\oplus\mathcal N_\gamma$. Let $\operatorname{ch}_{\varphi_1^{-1}\gamma}((S^{TX}\otimes E)|_{X(\gamma)}/S^{TX(\gamma)})$ be the relative Chern character form. The form $\widehat A_{\varphi_1^{-1}\gamma}(TX(\gamma)\oplus\mathcal N_\gamma)\operatorname{ch}_{\varphi_1^{-1}\gamma}((S^{TX}\otimes E)|_{X(\gamma)}/S^{TX(\gamma)})a^*$ takes values in $\Omega^\bullet(X(\gamma),\mathrm{o}(TX(\gamma))\otimes_\mathbb{R}\mathbb C)$. We write its top-degree component as
\begin{align}\label{vxm}
\begin{split}
&\left(\widehat A_{\varphi_1^{-1}\gamma}\bigl(TX(\gamma)\oplus\mathcal N_\gamma\bigr)
\operatorname{ch}_{\varphi_1^{-1}\gamma}
\left((S^{TX}\otimes E)|_{X(\gamma)}/S^{TX(\gamma)}\right)a^*\right)^{[\dim X(\gamma)]}\\
&\qquad=\left[\widehat A_{\varphi_1^{-1}\gamma}\bigl(TX(\gamma)\oplus\mathcal N_\gamma\bigr)
\operatorname{ch}_{\varphi_1^{-1}\gamma}
\left((S^{TX}\otimes E)|_{X(\gamma)}/S^{TX(\gamma)}\right)a^*\right]^{\mathrm{max}}dv_{X(\gamma)}.
\end{split}
\end{align}
The coefficient on the right-hand side of \eqref{vxm} is a $Z(\gamma)$-invariant function on $X(\gamma)$, hence is constant.

\begin{theorem}\label{6h}
If $X(\gamma)$ is odd dimensional, then for all $t>0$, we have
\begin{align}\label{6i}
\begin{split}
&\Tr^{[\gamma]}\left[D^X\exp\left(-tD^{X,2}\right)\right]
=\frac{i^{1+\dim\mathfrak p^\perp(\gamma)}}{4\sqrt{\pi}\,t^{3/2}}
\exp\left(-\frac{|a|^2}{4t}\right)\\
&\quad\cdot\left[\widehat A_{\varphi_1^{-1}\gamma}
\bigl(TX(\gamma)\oplus\mathcal N_\gamma\bigr)
\operatorname{ch}_{\varphi_1^{-1}\gamma}
\left((S^{TX}\otimes E)|_{X(\gamma)}/S^{TX(\gamma)}\right)a^*\right]^{\mathrm{max}}.
\end{split}
\end{align}
\end{theorem}
\begin{proof}
We delay its proof to Section \ref{sg} following Bismut \cite[\S 8]{b19}.
\end{proof}

\section{Main result}\label{xpt}
In this section, we state and prove our main result. In Section \ref{7n}, we establish the twisted trace formula for $\Tr[hD^Ze^{-tD^{Z,2}}]$. In Section \ref{dqs}, we identify the characteristic number appearing in the zeta function with the corresponding twisted orbital integral. In Section \ref{jpv}, we prove Theorem \ref{vuk}. 

\subsection{Statement of the main result}
We use the notations in Sections \ref{i0} and \ref{p7}. In particular, $Z=\Gamma\backslash X$. 
The orientation and spin structure on $X$ induce corresponding structures on $Z$, which are preserved by $\overline{N}(\Gamma)$.

Let $S^{TZ}$ be the spinor of $TZ$. By definition,
\begin{align}\label{23}
C^\infty(Z,S^{TZ}\otimes E)=C^\infty(X,S^{TX}\otimes E)^{\Gamma}.
\end{align}
The Dirac operator $D^X$ descends to the Dirac operator $D^Z$ on $Z$. The group $\overline{N}(\Gamma)$ acts naturally on $C^\infty(Z,S^{TZ}\otimes E)$, and commutes with $D^Z$.

Let $\pi^Z:S\mathcal Z\to Z$ be the canonical projection, and let $\alpha$ be the contact form on $S\mathcal Z$. We apply the construction in Section \ref{f8} to $(S\mathcal Z,(\varphi_t)_{t\in\mathbb R},\pi^{Z*}(S^{TZ}\otimes E),\alpha)$.

Using the characteristic number $\mathcal I_{\varphi_\ell^{-1}h,\alpha}$ defined in \eqref{g3}, the dynamical zeta function $\Xi_{\varphi,h}(s)$ is given by the Dirichlet series \eqref{fa}.
Our main result can be stated as follows.

\begin{theorem}\label{vuk}
For $h\in \overline N(\Gamma)$, the following assertions hold.
\begin{enumerate}
\item There exists $c>0$ such that
\begin{align}\label{qbm}
&\sum_{\ell\in\mathcal P_h}
\left|\mathcal I_{\varphi_\ell^{-1}h,\alpha}
\left(TM_\ell\oplus TS\mathcal Z|_{M_\ell,\neq1},
\pi^{Z*}(S^{TZ}\otimes E)|_{M_\ell}\right)\right|e^{-c\ell}
<+\infty,
\end{align}
so the series $\Xi_{\varphi,h}(s)$ converges absolutely and uniformly to an analytic function on $\left\{ s\in \mathbb{R}: s\geqslant c \right\}$.
\item The function $\Xi_{\varphi,h}(s)$ defined on $\left\{ s\in \mathbb{R}: s\geqslant c \right\}$ extends analytically to the whole real line.
\item For $s\in\mathbb R$, we have
\begin{align}\label{zfn}
\Xi_{\varphi,h}(s)=\int_s^{+\infty}\Lambda_h(r)dr.
\end{align}
In particular,
\begin{align}\label{rn}
 \Xi_{\varphi,h}(0)=\eta_h(D^Z).
\end{align}
\end{enumerate}
\end{theorem}
\begin{proof}
The proof will be given in the rest part of this section.
\end{proof}

\subsection{The twisted trace formula}\label{7n}
Let $\mathrm{Vol}(Z(\gamma) \cap \Gamma\backslash X(\gamma))$ be the volume of $Z(\gamma) \cap \Gamma\backslash X(\gamma)$ with respect to the Riemannian volume form on $X(\gamma)$.
For $h\in\overline N(\Gamma)$, let $[\Gamma_h]_+$ be the set of non-elliptic conjugacy classes in $[\Gamma_h]$.
The following result is an analogue of \cite[Theorem 4.10]{shen18}.
\begin{theorem}\label{nf}
For $h\in \overline{N}(\Gamma)$, there exist $c, C>0$ such that for  $t>0$, we have 
\begin{align}\label{nh}
\sum_{[\gamma]\in [\Gamma_h]_+}\mathrm{Vol}\left( Z(\gamma) \cap \Gamma\backslash X(\gamma)\right)\left|\Tr^{[\gamma]}[D^X \exp(-tD^{X,2})]\right|\leqslant C\exp\left(-\frac{c}{t}+C t\right).
\end{align}
Moreover, the following identity holds, 
\begin{align}\label{ng}
\Tr[hD^{Z}\exp(-tD^{Z,2})]=\sum_{[\gamma]\in [\Gamma_h]_+}\mathrm{Vol}\left( Z(\gamma) \cap \Gamma\backslash X(\gamma)\right)\Tr^{[\gamma]}[D^X \exp(-tD^{X,2})].
\end{align}
\end{theorem}
\begin{proof}
 From \eqref{p2}, we see that there exists $c_0>0$ such that for any non-elliptic element  $\gamma\in \Gamma_h$, $m_{\gamma}\geqslant c_0$. As a consequence, for any  $x\in X$ and any non-elliptic element  $\gamma\in \Gamma_h$,
\begin{align}\label{nl}
d_{\gamma}(x)\geqslant c_0.
\end{align}

Using the same arguments in the proof of \cite[Theorem 4]{mama15}, we see that there exist $c, C>0$, and $N\in \mathbb{N}$ such that for any $x,x'\in X$, $t>0$, we have 
\begin{align}\label{nk}
|p_t^X(x,x')|\leqslant \frac{C}{t^N}\exp\left(-c\frac{d^2(x,x')}{t}+Ct\right).
\end{align}

By \eqref{nl} and \eqref{nk},  for any $x\in X$, $t>0$, we have
\begin{align}\label{nm}
    \begin{split}
\sum_{\gamma\in \Gamma_h,\,m_{\gamma}\neq  0}|p_t^X(\gamma^{-1}x,x)|\leqslant \frac{C}{t^N}\sum_{\gamma\in \Gamma_h} \exp\left(-c\frac{c_0^2+d_{\gamma}^2(x)}{2t}+Ct\right)\qquad\qquad\\ 
        = \frac{Cc}{2t^N}\int_{0}^{\infty}\left|\left\{\gamma\in \Gamma_h \mid d_{\gamma}(x)\leqslant \sqrt{Rt}  \right\}\right|\exp\left(-c\frac{c_0^2+Rt}{2t}+Ct\right) dR.
    \end{split}
\end{align}
By \eqref{p0}, \eqref{nm}, there exist $c', C'>0$ such that for any $x\in X$, $t>0$, 
\begin{align}\label{p6}
\sum_{\gamma\in \Gamma_h,\,m_{\gamma}\neq  0}|p_t^X(\gamma^{-1}x,x)|\leqslant C'\exp\left(-\frac{c'}{t}+C't\right).
\end{align}
 
Let $\mathcal{F}$ be a fundamental domain for the action of $\Gamma$ on $X$.
We have the classical formula (see for example, \cite[(4.8.16)]{bismutred} and \cite[(3.43)--(3.45)]{liu23})
\begin{align}\label{nn}
\mathrm{Vol}\left(Z(\gamma)\cap\Gamma\backslash X(\gamma)\right)\Tr^{[\gamma]}[D^X e^{-tD^{X,2}}]
=\sum_{\gamma\in[\gamma]}\int_{\mathcal F}\Tr^{S^{TX}\otimes E}[\gamma p_t^X(\gamma^{-1}x,x)]dv_X.
\end{align}
From \eqref{p6} and \eqref{nn}, we obtain \eqref{nh}.

By \eqref{p2}, \eqref{nh}, the right hand side of \eqref{ng} converges absolutely.
Let $p_t^Z(z,z'), z,z'\in Z$ be the smooth kernel of $D^Z\exp(-tD^{Z,2})$ with respect to the Riemannian volume form $dv_Z$ on $Z$. Let $x, x'\in X$ be lifts of $z,z'$ respectively. 

We claim that
\begin{align}\label{no}
p_t^Z(z,z')=\sum_{\gamma\in \Gamma} \gamma p_t^X(\gamma^{-1}x, x').
\end{align} 
Indeed it is well known that such an identity holds for the heat kernels (see for example \cite[(4.8.6)]{bismutred}). The estimates \eqref{p0} and the $C^1$-estimates of the heat kernel allow us to apply $D^Z$ in the first variable term by term and obtain \eqref{no}.

By Proposition \ref{n8}, \eqref{nn} and \eqref{no}, we get \eqref{ng}.
\end{proof}

\fi
\fi

\subsection{Twisted orbital integral and $\mathcal I_{\varphi_\ell^{-1}h,\alpha}$}\label{dqs}
Recall that for $\ell>0$, $M_\ell\subset S\mathcal Z$ is the fixed-point set of $\varphi_\ell^{-1}h$. For $[\gamma]\in[\Gamma_h]_+$ and $\ell=m_\gamma$, by Proposition \ref{hp}, we identify $\Gamma\cap Z(\gamma)\backslash X(\gamma)$ with the corresponding connected component $M_\gamma\subset M_\ell$.

\begin{proposition}\label{fjn}
For $t>0$, we have
\begin{align}\label{kxr}
\begin{split}
&\operatorname{Vol}(M_\gamma)\Tr^{[\gamma]}\left[D^X\exp(-tD^{X,2})\right]\\
&\quad=\frac{i\ell}{4\sqrt\pi\,t^{3/2}}\exp\left(-\frac{\ell^2}{4t}\right)
\mathcal I_{\varphi_\ell^{-1}h,\alpha}\left(TM_\gamma\oplus TS\mathcal Z|_{M_\gamma,\neq1},\pi^{Z*}(S^{TZ}\otimes E)|_{M_\gamma}\right).
\end{split}
\end{align}
\end{proposition}
\begin{proof}
We assume that $\gamma=e^ak^{-1}\in \Gamma_h$ is of the form \eqref{10}, with $a\neq0$. By Theorem \ref{t}, $\ell=m_\gamma=|a|$.

If $X(\gamma)$ is even-dimensional, by Theorem \ref{6l}, the left-hand side of \eqref{kxr} vanishes. Since $M_\gamma$ has the same dimension as $X(\gamma)$, its right-hand side vanishes by Remark \ref{m3}. Thus, \eqref{kxr} holds in this case.

Assume that $X(\gamma)$ is odd-dimensional.  Let $S\mathcal X$ be the total space of the unit tangent bundle of $X$. The map $x\mapsto(x,a_x^{TX}/|a|)$ identifies $X(\gamma)$ with the fixed point set of $\varphi_{|a|}^{-1}\gamma$ in $S\mathcal X$. Under this identification, $\varphi_1^{-1}\gamma$ in \eqref{6i} becomes $\varphi_{|a|}^{-1}\gamma$, and the contact form on $S\mathcal X$ restricts to $a^*/|a|$ on $X(\gamma)$.

Under the quotient map $X(\gamma)\to M_\gamma=\Gamma\cap Z(\gamma)\backslash X(\gamma)$, the bundles $TX(\gamma)$ and $\mathcal N_\gamma$ descend to the bundles $TM_\gamma$ and $TS\mathcal Z|_{M_\gamma,\neq1}$ over $M_\gamma$, while the action of $\varphi_{|a|}^{-1}\gamma$ descends to the action of $\varphi_\ell^{-1}h$. 
Under the above identifications, \eqref{kxr} is just a reformulation of \eqref{6i}.
\end{proof}

\subsection{Proof of Theorem \ref{vuk}}\label{jpv}
 By Propositions \ref{hp}, \ref{fjn} and \eqref{nh}, for $t>0$, we have
\begin{align}\label{wq}
\begin{split}
&\sum_{\ell\in\mathcal P_h}\frac{\ell}{4\sqrt\pi\,t^{3/2}}\exp\left(-\frac{\ell^2}{4t}\right)
\left|\mathcal I_{\varphi_\ell^{-1}h,\alpha}\left(TM_\ell\oplus TS\mathcal Z|_{M_\ell,\neq1},\pi^{Z*}(S^{TZ}\otimes E)|_{M_\ell}\right)\right|\\
&\hspace{8cm}\leqslant C\exp\left(-\frac{c}{t}+Ct\right).
\end{split}
\end{align}

For $s,\ell>0$, we have
\begin{align}\label{zrk}
\int_0^\infty t^{-3/2}\exp\left(-\frac{\ell^2}{4t}-s^2t\right)dt
=\frac{2\sqrt\pi}{\ell}e^{-s\ell}.
\end{align}

For $s>\sqrt C$,  by using \eqref{wq}, \eqref{zrk} and Fubini's theorem, we obtain \eqref{qbm}. 

By Theorem \ref{nf} and Propositions \ref{hp}, \ref{fjn}, we obtain
\begin{align}\label{vjt}
\begin{split}
&\Tr\left[hD^Z\exp(-tD^{Z,2})\right]
=\frac{i}{4\sqrt\pi\,t^{3/2}}\sum_{\ell\in\mathcal P_h}\ell\exp\left(-\frac{\ell^2}{4t}\right)\\
&\qquad\qquad\cdot\mathcal I_{\varphi_\ell^{-1}h,\alpha}\left(TM_\ell\oplus TS\mathcal Z|_{M_\ell,\neq1},\pi^{Z*}(S^{TZ}\otimes E)|_{M_\ell}\right).
\end{split}
\end{align}
By  \eqref{4} and \eqref{qbm}, we may integrate \eqref{vjt} term by term. Using \eqref{zrk}, for $s>\sqrt{C}$, we have 
\begin{align}\label{lqs}
\Lambda_h(s)=\frac{i}{\pi}\sum_{\ell\in\mathcal P_h}e^{-s\ell}
\mathcal I_{\varphi_\ell^{-1}h,\alpha}\left(TM_\ell\oplus TS\mathcal Z|_{M_\ell,\neq1},\pi^{Z*}(S^{TZ}\otimes E)|_{M_\ell}\right).
\end{align}

By using \eqref{fa} and \eqref{qbm}, we integrate \eqref{lqs} term by term, therefore for $s>\sqrt C$,
\begin{align}\label{kxz}
\int_s^{+\infty}\Lambda_h(r)dr=\Xi_{\varphi,h}(s).
\end{align}
By Proposition \ref{ap}, $\Lambda_h$ and the left-hand side of \eqref{kxz} is analytic on $\mathbb R$. This gives the rest part of the proof.

\section{Evaluation of $\Tr^{[\gamma]}[D^X \exp\left(-tD^{X,2}\right)]$}\label{qv}
In this section, we evaluate $\Tr^{[\gamma]}[D^X\exp(-tD^{X,2})]$ following \cite[\S 4--7]{b19} and \cite[\S 5--6]{liu23}. We fix $\gamma=e^ak^{-1}\in\overline G$ of the form \eqref{10}, with $a \neq  0$.

This section is organized as follows. In Section \ref{qp}, we recall the harmonic oscillator. In Section \ref{dwl}, we recall the Dirac operator on $X$. In Section \ref{nzd}, we introduce the deformation space, the Dirac operator of Kostant, the hypoelliptic operators, the deformation property, and the operators $L^X$, $L^{X\prime}$, and $\overline L^X$. In Section \ref{pa}, we introduce the hypoelliptic orbital integrals and state Theorem \ref{xqd}. In Sections \ref{lmb} and \ref{q5}, we study the limits as $b\to0$ and $b\to+\infty$. We prove Theorem \ref{xqd} in Section \ref{qn}. In Section \ref{bgm}, we introduce $\mathfrak b(\gamma)$ and state the results for $\dim\mathfrak b(\gamma)>1$ and $\dim\mathfrak b(\gamma)=1$. Finally, we prove Theorems \ref{6l} and \ref{6h} in Sections \ref{sg}.

\subsection{The Witten twists and harmonic oscillators}\label{qp}
Let $c(\mathfrak g)$ and $\widehat c(\mathfrak g)$ be the Clifford algebras of $(\mathfrak g,B)$ and $(\mathfrak g,-B)$, respectively.

For $e\in \mathfrak{g}$, let $\nabla_{e}$ denote the differential operator on $\mathfrak{g}$ in the direction $e$. Let $Y\in C^{\infty}(\mathfrak{g}, \mathfrak{g})$ denote the tautological section on $\mathfrak{g}$. We have the splitting corresponding to \eqref{7},
\begin{align}\label{rv}
Y= Y^{\mathfrak{p}}+Y^{\mathfrak{k}}.
\end{align}

Let $e_1,\dots,e_m$ and $e_{m+1},\dots,e_{m+n}$ be orthonormal bases on the Euclidean spaces $(\mathfrak{p}, B|_\mathfrak{p})$ and $(\mathfrak{k}, -B|_\mathfrak{k})$. Let $e_1^*,\dots,e_{m+n}^*\in\mathfrak g$ be the dual basis with respect to $B$.

\begin{definition}
 Set 
\begin{align}\label{2z}
    \begin{split}
&\mathcal{D}^{\mathfrak{p}}=\sum_{i=1}^m c(e_{i}^*)\nabla_{e_{i}},\qquad \mathcal{E}^{\mathfrak{p}}=\widehat{c}(Y^{\mathfrak{p}}),\\ 
        & \mathcal{D}^{\mathfrak{k}}=\sum_{i=m+1}^{m+n} c(e_{i}^*)\nabla_{e_{i}},\quad \mathcal{E}^{\mathfrak{k}}=\widehat{c}(Y^{\mathfrak{k}}).
    \end{split}
\end{align}
\end{definition}
The operators $\mathcal D^\mathfrak p+\mathcal E^\mathfrak p$ and $-i\mathcal D^\mathfrak k+i\mathcal E^\mathfrak k$ are the Witten twists on $\mathfrak{p}$ and $\mathfrak{k}$ associated with the Morse functions $\frac{1}{2}|Y^\mathfrak{p}|^2$ and $\frac{1}{2}|Y^\mathfrak{k}|^2$ \cite{witten}, see also \cite[\S 2.8]{bismutred}. These are differential operators acting on $\Omega^\bullet(\mathfrak{g}, \mathbb{R})$ and are invariant under $\mathrm{Aut}_{\theta,B}(G)$.

Let $N^{\exterior(\mathfrak p^*)}$ (resp. $N^{\exterior(\mathfrak k^*)}$) be the number operator on $\exterior(\mathfrak p^*)$ (resp. $\exterior(\mathfrak k^*)$), acting by multiplication by $p$ on $\Lambda^p(\mathfrak p^*)$ (resp.   $\Lambda^p(\mathfrak k^*)$).
Let $\Delta^{\mathfrak{p}}$ and $\Delta^{\mathfrak{k}}$ be the  Laplacian operators on $\mathfrak{p}$ and $\mathfrak{k}$. By \cite[(2.8.8), (2.8.13)]{bismutred}, we have 
\begin{align}\label{31}
\begin{split}
    &\frac{1}{2}(\mathcal{D}^{\mathfrak{p}}+\mathcal{E}^\mathfrak{p})^{2}=\frac{1}{2}\left( -\Delta^{\mathfrak{p}}+|Y^{\mathfrak{p}}|^{2}-m \right)+N^{\exterior(\mathfrak{p}^{*})}, \\ 
    &\frac{1}{2}(-i\mathcal{D}^{\mathfrak{k}}+i\mathcal{E}^\mathfrak{k})^{2}=\frac{1}{2}\left( -\Delta^{\mathfrak{k}}+|Y^{\mathfrak{k}}|^{2}-n \right)+N^{\exterior(\mathfrak{k}^{*})}.
\end{split}
\end{align}

 Denote by $L^2(\mathfrak g,\exterior(\mathfrak g^*))$ the space of square-integrable sections on the Euclidean space $(\mathfrak{g}, |\cdot|^2)$. By \cite{witten}, and \cite[\S 1.6]{bismutred}, the operator $\mathcal D^\mathfrak p+\mathcal E^\mathfrak p-i\mathcal D^\mathfrak k+i\mathcal E^\mathfrak k$ is essentially self-adjoint on $L^2(\mathfrak g,\exterior(\mathfrak g^*))$, and its kernel is one-dimensional and spanned by $\exp(-|Y|^2/2)$.

\subsection{The Dirac operator $\widehat{\underline D}$}\label{dwl}
We use the notation of Sections \ref{ia} and \ref{p7}. Recall that $(G,K,B,\theta)$ is a reductive group and that $\Sigma$ is a compact subgroup of $\mathrm{Aut}_{\theta,B}(G)$. Moreover $\overline G=G\rtimes\Sigma$, $\overline K=K\rtimes\Sigma$, and $\overline{\rho}^{F}:\overline K\to\mathrm U(F)$ is a unitary representation. The space $\mathfrak p$ is odd dimensional, and the action of $\overline K$ on $\mathfrak p$ lifts to the spinor $S^\mathfrak{p}$.

To distinguish this action on $S^\mathfrak{p}$ with the Clifford actions $c(\mathfrak{g})$, $\widehat{c}(\mathfrak{g})$ on $\Lambda^\bullet(\mathfrak{g}^*)$ in Section \ref{qp}, we introduce a copy $\underline{\mathfrak p}$ of $\mathfrak p$, with the spinor $S^{\underline{\mathfrak{p}}}$, and Clifford algebra  $\widehat c(\underline{\mathfrak p})$ with respect to $(\underline{\mathfrak p},-B|_{\underline{\mathfrak p}})$. We use the notation
\begin{align}\label{utx}
\underline{TX}=\overline G\times_{\overline K}\underline{\mathfrak p},\qquad S^{\underline{TX}}=\overline G\times_{\overline K}S^{\underline{\mathfrak p}}.
\end{align}
 
Put
\begin{align}\label{dbd}
\widehat{\underline D}=\sum_{i=1}^m\widehat c(\underline e_i)e_i\in\widehat c(\underline{\mathfrak p})\otimes U(\mathfrak g).
\end{align}
We identify $U(\mathfrak g)$ with the subalgebra of left-invariant differential operators on $\overline G$ generated by $\mathfrak g$. Thus $\widehat{\underline D}$ acts on $C^\infty(\overline G,S^{\underline{\mathfrak p}}\otimes F)$.
The operator $\widehat{\underline D}$ descends to an operator $\widehat{\underline D}^X$ acting on $C^\infty(X,S^{\underline{TX}}\otimes E)$, which commutes with the action of $\overline G$. If $D^X$ is the Dirac operator in Section \ref{ik}, using the identification  \eqref{rw}, we have
\begin{align}\label{rt}
\widehat{\underline D}^X=iD^X.
\end{align}

Let $C^{\mathfrak g,X}$ be the action of $C^{\mathfrak g}$ in \eqref{pd} on $C^\infty(X,S^{\underline{TX}}\otimes E)$. Let $C^{\mathfrak k}\in U(\mathfrak k)$ be the Casimir operator of $(\mathfrak k,B|_{\mathfrak k})$. Let $C^{\mathfrak k,\mathfrak k}\in \ENDO(\mathfrak{k})$ and $C^{\mathfrak k,\mathfrak p}\in \ENDO(\mathfrak{p})$ be its actions on $\mathfrak k$ and $\mathfrak p$, respectively. Put $\rho^F=\overline\rho^F|_K$. Let $C^{\mathfrak k,F}\in\mathrm{End}(F)$ be the corresponding action on $F$, which descends to $C^{\mathfrak k,E}\in\mathrm{End}(E)$. By Parthasarathy formula (cf. \cite[(3.33)]{b19}), we have
\begin{align}\label{vxp}
\widehat{\underline D}^{X,2}=-C^{\mathfrak g,X}-\frac18\Tr^{\mathfrak p}\left[C^{\mathfrak k,\mathfrak p}\right]+C^{\mathfrak k,E}.
\end{align}

 For $\vartheta\in \mathbb{R}$, put
\begin{align}\label{cpr}
\widehat{\underline D}_{\vartheta}^{X}=\sin(\vartheta)\widehat{\underline D}^{X},\qquad A^X=d\vartheta\frac{\partial}{\partial\vartheta}+\frac{1}{\sqrt2}\widehat{\underline D}_{\vartheta}^{X}.
\end{align}
Then $A^X$ can be viewed as a superconnection\footnote{Here $\widehat{\underline D}_{\vartheta}^{X}$ is odd with respect to the $\mathbb{Z}_2$-grading of the Clifford algebra, even though $S^{\underline{TX}}$ is not $\mathbb{Z}_2$-graded.}  on $\mathbb{R}$ of the infinite-dimensional trivial vector bundle $C^\infty(X, S^{\underline{TX}}\otimes E)$.
The curvature of $A^X$ is given by
\begin{align}\label{flr}
A^{X,2}=\frac{1}{2}\sin^2(\vartheta)\widehat{\underline D}^{X,2}
+\frac{d\vartheta}{\sqrt{2}}\cos(\vartheta)\widehat{\underline D}^{X}.
\end{align}
In the next section, we follow Bismut \cite[\S 4]{b19} to deform the operator $\widehat{\underline D}_{\vartheta}^{X}$ as well as the associated superconnection $A^X$ on a larger space.

\subsection{A deformation of the Dirac operator and the associated superconnection}\label{nzd}
\subsubsection{The deformation space}\label{rjx}
Put 
\begin{align}\label{il}
N=G\times_K \mathfrak{k}=\overline{G}\times_{\overline{K}}\mathfrak{k}.
\end{align}
It is a $\overline{G}$-equivariant vector bundle on $X$.   

Let $\widehat{\mathcal{X}}$ be the total space of $TX\oplus N$.
We denote by $\widehat{\pi}: \widehat{\mathcal{X}}\to X$ the natural projection. 
Put
\begin{align}\label{pn}
\mathcal{H}^{\infty}=C^{\infty}\left(\widehat{\mathcal{X}},\widehat{\pi}^{*}(\exterior\left(T^{*}X\oplus N^{*}\right)\otimes  S^{\underline{TX}}\otimes E)\right).
\end{align}
We can also write
\begin{align}\label{mzk}
\mathcal H^{\infty}=C^{\infty}\left(X,\Omega^\bullet(TX\oplus N)\otimes S^{\underline{TX}}\otimes E\right).
\end{align}
Let $\mathcal H^{(2)}$ be the space of $L^2$ sections of $\widehat\pi^*(\exterior(T^*X\oplus N^*)\otimes S^{\underline{TX}}\otimes E)$ over $\widehat{\mathcal X}$.

The group $\overline K$ acts on $C^{\infty}\left(\overline G\times \mathfrak{g}, \exterior\left(\mathfrak{g}^*\right)\otimes  S^{\underline{\mathfrak{p}}}\otimes F\right)$ by
\begin{align}\label{im}
\left(k\cdot s\right)\left(g, Y\right) = \rho^{\exterior\left(\mathfrak{g}^*\right)\otimes  S^{\underline{\mathfrak{p}}}\otimes F}\left(k\right)s\left(g k, \mathrm{Ad}\left(k^{-1}\right)Y\right),\qquad k\in\overline K.
\end{align}
We have the identification of $\overline{G}$-spaces,
\begin{align}\label{4d}
\mathcal{H}^{\infty}=C^{\infty}\left(\overline G\times \mathfrak{g}, \exterior\left(\mathfrak{g}^*\right)\otimes  S^{\underline{\mathfrak{p}}}\otimes F\right)^{\overline K}.
\end{align}

We embed $C^\infty(X,S^{\underline{TX}}\otimes E)$ into $\mathcal H^{\infty}$ by
\begin{align}\label{gvt}
(\iota s)(x,Y)=\pi^{-(m+n)/4}s(x)\exp(-|Y|^2/2),\qquad (x,Y)\in\widehat{\mathcal X}.
\end{align}
The space $L^2(X,S^{\underline{TX}}\otimes E)$ embeds isometrically  into $\mathcal H^{(2)}$ in the same way, and is identified to its image. We have the orthogonal decomposition, 
\begin{align}\label{s0}
 \mathcal{H}^{(2)}=L^2(X,S^{\underline{TX}}\otimes E)\oplus \left( L^2(X,S^{\underline{TX}}\otimes E) \right)^\perp.
\end{align}

The operators $\mathcal D^{\mathfrak p}$, $\mathcal D^{\mathfrak k}$, $\mathcal E^{\mathfrak p}$, $\mathcal E^{\mathfrak k}$, $\Delta^{\mathfrak p}$, and $\Delta^{\mathfrak k}$ descend to the fiberwise operators $\mathcal D^{TX}$, $\mathcal D^N$, $\mathcal E^{TX}$, $\mathcal E^N$, $\Delta^{TX}$, and $\Delta^N$ on $\mathcal H^\infty$, respectively.
The operator $\mathcal D^{TX}+\mathcal E^{TX}-i\mathcal D^N+i\mathcal E^N$  is essentially self-adjoint on $\mathcal{H}^{(2)}$, and  its kernel is just   $L^2(X,S^{\underline{TX}}\otimes E)$.

\subsubsection{The Dirac operator of Kostant $\widehat{D}^\mathfrak{g}$}\label{kdo}
Let $\kappa^{\mathfrak{g}}\in \Lambda^{3}(\mathfrak{g}^{*})$ be such that if $a,b,c\in \mathfrak{g}$, 
\begin{align}\label{pc}
\kappa^\mathfrak{g}(a,b,c)=B([a,b],c).
\end{align}

Recall that $e_1,\dots,e_{m+n}$ is a basis of $\mathfrak g$, with dual basis $e_1^*,\dots,e_{m+n}^*\in \mathfrak{g}$ with respect to $B$.

\begin{definition}\label{33}
Let $\widehat{D}^{\mathfrak{g}}\in \widehat{c}(\mathfrak{g})\otimes  U(\mathfrak{g})$ be the Dirac operator of Kostant \cite{kostant97}, 
\begin{align}\label{34}
\widehat{D}^{\mathfrak{g}}=\sum_{1\leqslant i\leqslant m+n}\widehat{c}(e_{i}^{*})e_{i}-\frac{1}{12}\sum_{1\leqslant i,j,k\leqslant m+n}\kappa^{\mathfrak{g}}(e_i^*,e_j^*,e_k^*)\widehat{c}(e_i)\widehat{c}(e_j)\widehat{c}(e_k).
\end{align}
\end{definition}
By Kostant's formula (\cite{kostant97}, \cite[Theorem 2.7.2]{bismutred}), we have
\begin{align}\label{35}
\widehat{D}^{\mathfrak{g},2}=-C^{\mathfrak{g}}-\frac{1}{8}\Tr^{\mathfrak p}\left[C^{\mathfrak k,\mathfrak p}\right]-\frac{1}{24}\Tr^{\mathfrak k}\left[C^{\mathfrak k,\mathfrak k}\right].
\end{align}
By \eqref{bm}, $\widehat D^{\mathfrak g}$ acts on $C^\infty(\overline G,\exterior(\mathfrak g^*))$, extends to $C^\infty(\overline G\times\mathfrak g,\exterior(\mathfrak g^*)\otimes S^{\underline{\mathfrak p}}\otimes F)$, and descends to a $\overline{G}$-invariant operator $\widehat D^{\mathfrak g,X}$ on $\mathcal H^{\infty}$, so that
\begin{align}\label{s1}
\widehat{D}^{\mathfrak{g},X,2}=-C^{\mathfrak{g},X}-\frac{1}{8}\Tr^{\mathfrak p}\left[C^{\mathfrak k,\mathfrak p}\right]-\frac{1}{24}\Tr^{\mathfrak k}\left[C^{\mathfrak k,\mathfrak k}\right].
\end{align}

\subsubsection{A deformation of $\widehat{D}^\mathfrak{g}$}\label{mvt}
For $\vartheta\in \mathbb{R}$, let $R_{\vartheta}\in \mathrm{SO}(\mathfrak{p}\oplus \underline{\mathfrak{p}})$ be the rotation by angle $\vartheta$, 
\begin{align}\label{3i}
R_{\vartheta}=\begin{bmatrix}
    \cos(\vartheta) &-\sin(\vartheta)\\ 
    \sin(\vartheta) &\cos(\vartheta)
\end{bmatrix}.
\end{align}
Then $R_{\vartheta}$ extends naturally to be an isometry of $\mathfrak{g}\oplus \underline{\mathfrak{p}}=\mathfrak{k}\oplus \mathfrak{p}\oplus \underline{\mathfrak{p}}$, which acts as identity on $\mathfrak{k}$. Put
\begin{align}\label{3k}
\widehat{R}_\vartheta=\prod_{i=1}^m \big( \cos(\vartheta/2)-\sin(\vartheta/2)\widehat{c}(e_{i})\widehat{c}(\underline{e}_{i}) \big).
\end{align}

Let $\widehat c(\mathfrak g\oplus\underline{\mathfrak p})$ be the Clifford algebra associated with $-(B\oplus B|_{\mathfrak p})$ on $\mathfrak g\oplus\underline{\mathfrak p}$. Then $\widehat c(\mathfrak g\oplus\underline{\mathfrak p})=\widehat c(\mathfrak g)\widehat\otimes\widehat c(\underline{\mathfrak p})$.

\begin{definition}\label{3n}
Let $\widehat D_\vartheta^{\mathfrak g}\in\widehat c(\mathfrak g\oplus\underline{\mathfrak p})\otimes U(\mathfrak g)$ be Bismut's deformation of the Kostant Dirac operator \cite[Definition 4.6]{b19},
\begin{align}\label{3o}
\widehat{D}_\vartheta^{\mathfrak{g}}=\widehat{R}_{\vartheta}\widehat{D}^\mathfrak{g}\widehat{R}_\vartheta^{-1}.
\end{align}
\end{definition}

By \eqref{35}, \eqref{3i}, $\widehat D_\vartheta^{\mathfrak g,2}$ does not depend on $\vartheta$, and satisfies the same formula as \eqref{35}.

The operator $\widehat D_\vartheta^{\mathfrak g}$ acts on $C^\infty(\overline G,\exterior(\mathfrak g^*)\otimes S^{\underline{\mathfrak p}})$, extends to $C^\infty(\overline G\times\mathfrak g,\exterior(\mathfrak g^*)\otimes S^{\underline{\mathfrak p}}\otimes F)$, and descends to a $\overline{G}$-invariant operator $\widehat D_\vartheta^{\mathfrak g,X}$ on $\mathcal H^\infty$, which satisfies the same formula as \eqref{s1}.

\subsubsection{The operators $\mathfrak D_{b,\vartheta}^X$, $\mathfrak D_{b,\vartheta}^{X\prime}$, $\overline{\mathfrak D}_{b,\vartheta}^X$, and $\underline{\mathfrak D}_{b,\vartheta}^{X\prime}$}\label{5b}
We follow Bismut's construction in \cite[\S 4.3, 4.6]{b19}. Let $Y\in C^\infty(\widehat{\mathcal X},\widehat\pi^*(TX\oplus N))$ be the tautological section. We have the splitting which corresponds to \eqref{rv}, 
\begin{align}\label{s5}
Y=Y^{TX}+Y^N.
\end{align}

\begin{definition}\label{3r}
For $b>0$ and $\vartheta\in[0,\pi/2)$, let $\mathfrak D_{b,\vartheta}^X$ and $\mathfrak D_{b,\vartheta}^{X\prime}$ be the $\overline{G}$-invariant operators on $\mathcal H^\infty$ given by
\begin{align}\label{3s}
\begin{split}
\mathfrak D_{b,\vartheta}^X={}&\widehat D_{\vartheta}^{\mathfrak g,X}+\cos(\vartheta)\,ic([Y^N,Y^{TX}])
+\frac{1}{b}\left(\mathcal D^{TX}+\mathcal E^{TX}-i\mathcal D^N+\cos(\vartheta)i\mathcal E^N\right),\\
\mathfrak D_{b,\vartheta}^{X\prime}={}&\widehat D^{\mathfrak g,X}+\cos(\vartheta)\,ic([Y^N,Y^{TX}])
+\frac{1}{b}\left(\mathcal D^{TX}+\widehat R_\vartheta^{-1}\mathcal E^{TX}\widehat R_\vartheta-i\mathcal D^N+\cos(\vartheta)i\mathcal E^N\right).
\end{split}
\end{align}
\end{definition}

\begin{remark}
We refer to \cite[Remarks 4.9, 4.12]{b19} for the choice of the coefficients $\cos(\vartheta)$ in $\mathfrak D_{b,\vartheta}^X$. The operator $\mathfrak D_{b,\vartheta}^{X\prime}$ is another version of $\mathfrak D_{b,\vartheta}^X$, namely $\mathfrak D_{b,\vartheta}^{X\prime}=\widehat R_\vartheta^{-1}\mathfrak D_{b,\vartheta}^X\widehat R_\vartheta$. When $\vartheta=0$, the two operators $\mathfrak D_{b,0}^X$ and $\mathfrak D_{b,0}^{X\prime}$ coincide.
\end{remark}

If $a\in \mathbb R^*$, for $s\in\mathcal H^\infty$, set
\begin{align}\label{3q}
\begin{split}
K_{a}s(x,Y^{TX},Y^N)&=|a|^{(m+n)/2}s(x,aY^{TX},aY^N),\\
K_{a}^{N}s(x,Y^{TX},Y^N)&=|a|^{n/2}s(x,Y^{TX},aY^N).
\end{split}
\end{align}

\begin{definition}
We define $\overline{\mathfrak D}_{b,\vartheta}^X$ and $\underline{\mathfrak D}_{b,\vartheta}^{X\prime}$ by
\begin{align}\label{zpq}
\begin{split}
\overline{\mathfrak D}_{b,\vartheta}^X
&=K_{1/\cos^{1/2}(\vartheta)}^N\mathfrak D_{b,\vartheta}^X\bigl(K_{1/\cos^{1/2}(\vartheta)}^N\bigr)^{-1},\\
\underline{\mathfrak D}_{b,\vartheta}^{X\prime}
&=K_{-b/\cos(\vartheta)}\mathfrak D_{b,\vartheta}^{X\prime}K_{-b/\cos(\vartheta)}^{-1}.
\end{split}
\end{align}
\end{definition}
By \eqref{3s}-\eqref{zpq}, we have
\begin{align}\label{vqo}
\begin{split}
\overline{\mathfrak D}_{b,\vartheta}^X={}&\widehat D_\vartheta^{\mathfrak g,X}+\cos^{1/2}\vartheta\,ic([Y^N,Y^{TX}])
+\frac1b\bigl(\mathcal D^{TX}+\mathcal E^{TX}+i\cos^{1/2}\vartheta(\mathcal E^N-\mathcal D^N)\bigr),\\
\underline{\mathfrak D}_{b,\vartheta}^{X\prime}={}&\widehat D^{\mathfrak g,X}+\frac{b^2}{\cos\vartheta}ic([Y^N,Y^{TX}])
-\frac{\cos\vartheta}{b^2}(\mathcal D^{TX}-i\mathcal D^N)\\
&\hspace{10em}-\mathcal E^{TX}-i\mathcal E^N+\tan\vartheta\widehat c(\underline Y^{TX}).
\end{split}
\end{align}

\begin{remark}\label{rvt}
The operator $\overline{\mathfrak D}_{b,\vartheta}^X$ will be used to study the asymptotic behavior of $\mathfrak D_{b,\vartheta}^X$ for small $b$, and $\underline{\mathfrak D}_{b,\vartheta}^{X\prime}$ will be used for large $b$.
\end{remark}

\begin{definition}\label{3u}
Over $\mathbb R_+^*\times[0,\frac{\pi}{2})$, let $d$ denote the trivial connection on the trivial bundle with fiber $\mathcal H^\infty$. Let $\nabla^{b,\vartheta,X}$, $\nabla^{b,\vartheta,X\prime}$, $\overline\nabla^{b,\vartheta,X}$, and $\underline\nabla^{b,\vartheta,X\prime}$ be flat connections  defined by
\begin{align}\label{3v}
\begin{aligned}
\nabla^{b,\vartheta,X}&=K_b\widehat R_\vartheta d\widehat R_\vartheta^{-1}K_b^{-1},
&\qquad\nabla^{b,\vartheta,X\prime}&=K_{b\cos(\vartheta)}dK_{b\cos(\vartheta)}^{-1},\\
\overline\nabla^{b,\vartheta,X}&=K_{\frac{1}{\cos^{1/2}(\vartheta)}}^N\nabla^{b,\vartheta,X}K_{\cos^{1/2}(\vartheta)}^N,
&\qquad\underline\nabla^{b,\vartheta,X\prime}&=K_{b^2}dK_{b^2}^{-1}.
\end{aligned}
\end{align}
We define the superconnections\footnote{The same convention as in Footnote~2 applies here.} on $\mathcal{H}^\infty$ by
\begin{align}\label{3x}
\begin{aligned}
\mathfrak B^X&=\nabla^{b,\vartheta,X}+\frac{\mathfrak D_{b,\vartheta}^X}{\sqrt2},
&\qquad\mathfrak B^{X\prime}&=\nabla^{b,\vartheta,X\prime}+\frac{\mathfrak D_{b,\vartheta}^{X\prime}}{\sqrt2},\\
\overline{\mathfrak B}^X&=\overline\nabla^{b,\vartheta,X}+\frac{\overline{\mathfrak D}_{b,\vartheta}^X}{\sqrt2},
&\qquad\underline{\mathfrak B}^{X\prime}&=\underline\nabla^{b,\vartheta,X\prime}+\frac{\underline{\mathfrak D}_{b,\vartheta}^{X\prime}}{\sqrt2}.
\end{aligned}
\end{align}
\end{definition}
The connections and superconnections in Definition \ref{3u} are  $\overline G$-invaraint.
\subsubsection{A deformation property}\label{vhe} We use the operator $\overline{\mathfrak D}_{b,\vartheta}^X$ and the superconnection $\overline{\mathfrak{B}}^X$.
Let $P^X$ be the orthogonal projection from $\mathcal H^{(2)}$ onto $L^2(X,S^{\underline{TX}}\otimes E)$ via \eqref{s0}. The following result follows from \cite[Propositions 4.10 and 4.16]{b19}.
\begin{theorem}\label{rxp}
For $b>0$ and $\vartheta\in[0,\pi/2)$, we have
\begin{align}\label{bcp}
\begin{split}
&P^X\left(\widehat{D}_{\vartheta}^{\mathfrak{g},X}+\cos^{1/2}(\vartheta)\,ic([Y^N,Y^{TX}])\right)P^X
=\widehat{\underline D}_{\vartheta}^{X},\\
&P^X\left(\left.\overline{\nabla}^{b,\vartheta,X}\right|_{db=0}+\frac{1}{\sqrt{2}}\left(\widehat{D}_{\vartheta}^{\mathfrak{g},X}+\cos^{1/2}(\vartheta)\,ic([Y^N,Y^{TX}])\right)\right)P^X
=A^X.
\end{split}
\end{align}
\end{theorem}

\begin{remark}\label{jwm}
Theorem \ref{rxp} says that $\overline{\mathfrak D}_{b,\vartheta}^X$ is a deformation of $\widehat{\underline D}_{\vartheta}^{X}$, and $\overline{\mathfrak B}^X|_{db=0}$ is a deformation of $A^X$. We refer the reader to \cite[Propositions 2.40, 2.41 and \S 3.7, 3.8]{Bismut05Hypo} for the precise meaning.
\end{remark}

\subsubsection{The operators $L^X$, $L^{X\prime}$, $\overline L^X$, and $\underline L^{X\prime}$}\label{qq}
\begin{definition}\label{s6}
Set 
\begin{align}\label{qrx}
T^X=-\frac{1}{2}\widehat{\underline D}^{X,2}+A^{X,2}.
\end{align}
\end{definition}
Then $T^X$ is a differential forms on $[0,\pi/2)$ with values in differential operators which act on $L^2(X,S^{\underline{TX}}\otimes E)$. By \eqref{flr}, we have
\begin{align}\label{3g}
   T^{X}=-\cos^{2}(\vartheta)\widehat{\underline{D}}^{X,2}/2+{d\vartheta}\cos(\vartheta)\widehat{\underline{D}}^X/\sqrt{2}. 
\end{align}
\begin{definition}\label{42}
Set 
\begin{align}\label{44}
\begin{aligned}
L^X&=-\frac12\widehat{\underline D}^{X,2}+\mathfrak B^{X,2},
&\qquad L^{X\prime}&=-\frac12\widehat{\underline D}^{X,2}+\mathfrak B^{X\prime,2},\\
\overline L^X&=-\frac12\widehat{\underline D}^{X,2}+\overline{\mathfrak B}^{X,2},
&\qquad\underline L^{X\prime}&=-\frac12\widehat{\underline D}^{X,2}+\underline{\mathfrak B}^{X\prime,2}.
\end{aligned}
\end{align}
\end{definition}

The operators in \eqref{44} are differential forms on $\mathbb R_+^*\times[0,\pi/2)$ with values in differential operators acting on $\mathcal H^\infty$.

\begin{remark}\label{tdv}
Put 
\begin{align}\label{3b}
\mathcal{A}=-\frac{1}{48}\Tr^{\mathfrak{k}}[C^{\mathfrak{k},\mathfrak{k}}]-\frac{1}{2}C^{\mathfrak{k},E}\in \mathrm{End}(E).
\end{align}
By \eqref{vxp} and \eqref{s1}, our operators in Definition \ref{42} differs with the operator of \cite[(4.65)]{b19} by $\mathcal{A}$.
\end{remark}

\begin{remark}\label{s7}
By Remark \ref{jwm}, \eqref{qrx} and \eqref{44}, $\overline L^X$ is a deformation of $T^X$. 
\end{remark}

\begin{definition}\label{pp}
We denote by $\nabla^{\Omega^\bullet(TX\oplus N)\otimes S^{\underline{TX}}\otimes E}$ the connection on the bundle $\Omega^\bullet(TX\oplus N)\otimes S^{\underline{TX}}\otimes E$ over $X$, which is induced by the connection form $\omega^\mathfrak{k}$ in \eqref{9} on the $K$-principal bundle $p:G\to X$.
\end{definition}

If $A\in \mathrm{End}(\mathfrak{g}\oplus \underline{\mathfrak{p}})$ is skew-symmetric with respect to $B\oplus B|_{\mathfrak p}$, we define $\widehat{c}(A)$ as in \eqref{ru}. Put
\begin{align}\label{xvj}
\widehat{c}_\vartheta(A)=\widehat{c}(R_{\vartheta}AR_{\vartheta}^{-1})=\widehat{R}_\vartheta \widehat{c}(A)\widehat{R}_\vartheta^{-1},
\end{align}
And set
\begin{align}\label{5g}
N_{\vartheta}^{\exterior(T^{*}X)}=\widehat{R}_\vartheta N^{\exterior(T^{*}X)}\widehat{R}_\vartheta^{-1}.
\end{align}
Let $\Delta^{TX\oplus N}=\Delta^{TX}+\Delta^N$.
The following result follows from \cite[\S 4.7, 4.9, 7.4]{b19}.
\begin{theorem}\label{pl}
We have
\begin{align}\label{zvy}
\begin{split}
\overline L^X={}&\frac{\cos(\vartheta)}{2}|[Y^N,Y^{TX}]|^2
+\frac{1}{2b^2}\Big\{-\Delta^{TX}-\cos(\vartheta)\Delta^N+|Y^{TX}|^2\\
&\qquad+\cos(\vartheta)|Y^N|^2-m-\cos(\vartheta)n\Big\}
+\frac{N^{\exterior(T^*X)}+\cos(\vartheta)N^{\exterior(N^*)}}{b^2}\\
&+\frac{\cos(\vartheta)}{b}\Big\{\nabla^{\Omega^\bullet(TX\oplus N)\otimes S^{\underline{TX}}\otimes E}_{Y^{TX}}
+\widehat c_\vartheta\big(\mathrm{ad}(Y^{TX})|_{TX\oplus N}\big)
-c\big(\mathrm{ad}(Y^{TX})\big)\Big\}\\
&-\frac{i\cos^{1/2}(\vartheta)}{b}\Big\{c\big(\theta\mathrm{ad}(Y^N)\big)
+\widehat c_\vartheta\big(\mathrm{ad}(Y^N)|_{\underline{TX}}\big)+\rho^E(Y^N)\Big\}+\mathcal A\\
&-\frac{\sqrt{2}\,db}{b^2}\Big\{b\cos^{1/2}(\vartheta)ic\big([Y^N,Y^{TX}]\big)
+\mathcal E^{TX}+i\cos^{1/2}(\vartheta)\mathcal E^N\Big\}\\
&-\frac{d\vartheta}{\sqrt{2}b}\Big\{\frac{b\sin(\vartheta)}{\cos^{1/2}(\vartheta)}ic\big([Y^N,Y^{TX}]\big)
+\widehat c(\underline Y^{TX})+\frac{i\sin(\vartheta)}{\cos^{1/2}(\vartheta)}\mathcal E^N\Big\}.
\end{split}
\end{align}
Also,
\begin{align}\label{48}
\begin{split}
\underline L^{X\prime}&={}\frac{b^4}{2\cos^2(\vartheta)}|[Y^N,Y^{TX}]|^2
+\frac12\Big\{-\frac{\cos^2(\vartheta)}{b^4}\Delta^{TX\oplus N}
+\frac{|Y^{TX}|^2}{\cos^2(\vartheta)}\\
&+|Y^N|^2-\frac{m+\cos(\vartheta)n}{b^2}\Big\}
+\frac{N_{-\vartheta}^{\exterior(T^*X)}+\cos(\vartheta)N^{\exterior(N^*)}}{b^2}\\
&-\Big\{\nabla^{\Omega^\bullet(TX\oplus N)\otimes S^{\underline{TX}}\otimes E}_{Y^{TX}}
+\widehat c\big(\mathrm{ad}(Y^{TX})|_{TX\oplus N}\big)
+c\big(\mathrm{ad}(Y^{TX})\big)\\
&\quad-ic\big(\theta\mathrm{ad}(Y^N)\big)
-i\widehat c\big(\mathrm{ad}(Y^N)|_{\underline{TX}}\big)-i\rho^E(Y^N)\Big\}+\mathcal A\\
&-\frac{\sqrt2\,db}{b}\Big\{\frac{b^2}{\cos(\vartheta)}ic\big([Y^N,Y^{TX}]\big)
-\mathcal E^{TX}-i\mathcal E^N+\tan(\vartheta)\widehat c(\underline Y^{TX})\Big\}\\
&+\frac{d\vartheta}{\sqrt2 b}\Big\{\frac{b^3\sin(\vartheta)}{\cos^2(\vartheta)}ic\big([Y^N,Y^{TX}]\big)
+\frac{\sin(\vartheta)}{b}(\mathcal D^{TX}-i\mathcal D^N)
+\frac{b}{\cos^2(\vartheta)}\widehat c(\underline Y^{TX})\Big\}.
\end{split}
\end{align}The operators $L^X$ and $L^{X\prime}$ have similar formulas, see \cite[(4.37), (4.51)]{b19}.
\end{theorem}

By H\"ormander's theorem \cite{Hor}, for $\vartheta\in[0,\frac{\pi}{2})$, the operators $\frac{\partial}{\partial t}+L^X$, $\frac{\partial}{\partial t}+L^{X\prime}$, $\frac{\partial}{\partial t}+\overline L^X$, and $\frac{\partial}{\partial t}+\underline L^{X\prime}$ are hypoelliptic (cf.\ \cite[Theorem 2.13.2]{bismutred}).

\begin{remark}\label{gfo}
 The term $\nabla^{\Omega^\bullet(TX\oplus N)\otimes S^{\underline{TX}}\otimes E}_{Y^{TX}}$ in $\underline L^{X\prime}$ is the covariant derivative along the geodesic flow, which  reflects more or less the asymptotic behavior of $\underline{L}^X|_{db=0}$ when $b\to +\infty$.
\end{remark}

\subsection{Hypoelliptic orbital integrals}\label{pa}
Let $dY$ be the Euclidean volume form of $(\mathfrak g,|\cdot|^2)$. Then $dv_XdY$ is the volume form of $\widehat{\mathcal{X}}$.

In \cite[\S 3.3]{BismutLebeau08} and \cite[\S 11.8]{bismutred} (cf.\ \cite[\S 6.2]{b19}), the authors showed that $L^X$ admits a unique nature closed extension in $\mathcal H^{(2)}$ and established the resolvent estimates, which allow us to apply the Hille--Yosida theorem \cite[Chapter IX, \S 7, p.~246]{Yosida68}. Thus the heat operator $\exp(-L^X)$ is well defined as a differential form on $\mathbb R_+^*\times[0,\pi/2)$ with values in operators with smooth integral kernels on $\mathcal H^{(2)}$.
Let $q_{b,\vartheta}^X((x,Y),(x',Y'))$ denote the smooth integral kernel of $\exp(-L^X)$ with respect to $dv_XdY$.

Let $\Lambda(\mathbb R^2)$ denote the real exterior algebra generated by the Grassmann variables $db$ and $d\vartheta$.  Then
\begin{align}\label{pq}
\begin{split}
q_{b,\vartheta}^X((x,Y),(x',Y'))\in{}&\Lambda(\mathbb R^2)\otimes_\mathbb R\mathrm{Hom}\bigl(
(\exterior(T^*X\oplus N^*)\otimes_\mathbb{R} S^{\underline{TX}}\otimes E)_{x'},\\
&\hspace{6em}(\exterior(T^*X\oplus N^*)\otimes_\mathbb{R} S^{\underline{TX}}\otimes E)_x\bigr).
\end{split}
\end{align}
It is indicated in \cite[\S 5.3]{b19} that for $(b,\vartheta)\in \mathbb{R}_+^*\times [0, \frac{\pi}{2})$, there exist $C, C'>0$ such that for $(x, Y), (x', Y')\in \widehat{\mathcal{X}}$,
\begin{align}\label{py}
|q_{b,\vartheta}^X((x,Y), (x', Y'))|\leqslant C\exp\left(-C'\left( d^2(x,x')+|Y|^2 +|Y'|^2\right)\right).
\end{align}

 As in \cite[\S 5.1]{b19}, we denote by $\Tr^{\mathrm{odd}}$ the linear map that vanishes on $\widehat{c}^{\mathrm{even}}(\underline{TX})$ and coincides with $\Tr^{S^{\underline{TX}}}$ on $\widehat{c}^{\mathrm{odd}}(\underline{TX})$.
We combine $\Tr^{\mathrm{odd}}$ with the supertrace on $\exterior(T^*X\oplus N^*)\otimes  E$ to define the map
\begin{align}\label{qpl}
\begin{split}
\Tr_\mathrm{s}^{\mathrm{odd}}\colon\ &\Lambda(\mathbb R^2)\widehat\otimes\ENDO(\exterior(T^*X\oplus N^*))\widehat\otimes\widehat{c}(\underline{TX})\otimes_\mathbb R\ENDO(E)\longrightarrow\Lambda(\mathbb C^2),
\end{split}
\end{align}
such that for $\eta\in\Lambda(\mathbb R^2)$, $A\in\ENDO(\exterior(T^*X\oplus N^*))$, $B\in\widehat{c}(\underline{TX})$, and $C\in\ENDO(E)$,
\begin{align}\label{ps}
\Tr_\mathrm{s}^{\mathrm{odd}}[\eta A\otimes B\otimes C]=\eta\Tr_\mathrm{s}^{\exterior(T^*X\oplus N^*)}[A]\cdot\Tr^{\mathrm{odd}}[B]\cdot\Tr^E[C].
\end{align}
The map $\Tr_\mathrm{s}^{\mathrm{odd}}$ vanishes on supercommutators.
The following twisted hypoelliptic orbital supertrace is inspired from \cite[\S 5.3]{b19} and \cite[Definition 3.8]{liu23}.

\begin{definition}\label{pu}
If $\gamma=e^ak^{-1}\in\overline G$ is semisimple as in \eqref{10}, with $a\neq 0$, put
\begin{align}\label{pv}
\Tr_\mathrm{s}^{[\gamma],\mathrm{odd}}[\exp(-L^X)]=\int_{\mathfrak{p}^{\perp}(\gamma)}\int_{TX\oplus N}\Tr_\mathrm{s}^{\mathrm{odd}}[\gamma q_{b,\vartheta}^X((e^{f}p1, Y), \gamma(e^{f}p1, Y))] r(f) \, dY df.
\end{align}
The twisted orbital integrals $\Tr_\mathrm{s}^{[\gamma],\mathrm{odd}}[\exp(-L^{X\prime})]$, $\Tr_\mathrm{s}^{[\gamma],\mathrm{odd}}[\exp(-\overline L^X)]$ and $\Tr_\mathrm{s}^{[\gamma],\mathrm{odd}}[\exp(-\underline L^{X\prime})]$ are defined in the same way.
\end{definition}
\begin{remark}\label{ry}
The definition still makes sense if $a=0$, but we do not need it in our paper.
\end{remark}

By definition, the twisted orbital integrals $\Tr_\mathrm{s}^{[\gamma],\mathrm{odd}}[\exp(-L^X)]$, $\Tr_\mathrm{s}^{[\gamma],\mathrm{odd}}[\exp(-L^{X\prime})]$,  $\Tr_\mathrm{s}^{[\gamma],\mathrm{odd}}[\exp(-\overline L^X)]$ and $\Tr_\mathrm{s}^{[\gamma],\mathrm{odd}}[\exp(-\underline L^{X\prime})]$ are $1$-forms on $\mathbb R_+^*\times[0,\frac{\pi}{2})$.

\begin{proposition}\label{px}
The four $1$-forms in Definition \ref{pu} are closed and coincide,
\begin{align}\label{pxe}
\Tr_\mathrm{s}^{[\gamma],\mathrm{odd}}[\exp(-L^X)]
=\Tr_\mathrm{s}^{[\gamma],\mathrm{odd}}[\exp(-L^{X\prime})]
=\Tr_\mathrm{s}^{[\gamma],\mathrm{odd}}[\exp(-\overline L^X)]
=\Tr_\mathrm{s}^{[\gamma],\mathrm{odd}}[\exp(-\underline L^{X\prime})].
\end{align}
\end{proposition}
\begin{proof}
For $\gamma\in G$, this follows from \cite[Theorem 5.4]{b19}. For general $\gamma\in\overline G$, the rotations $\widehat R_\vartheta$ and the rescalings in \eqref{3q} commute with $\gamma$. By \cite[Proposition 3.9]{liu23}, twisted orbital supertraces vanish on supercommutators. Thus the proof of \cite[Theorem 5.4]{b19} also applies to our case and implies our proposition.
\end{proof}

\begin{definition}\label{zht}
The common closed $1$-form in \eqref{pxe} will be denoted by $\mathbf b$.
\end{definition}

Recall that $\mathfrak{z}_0$, $\mathfrak{p}_0$, $\mathfrak{k}_0$ are defined in \eqref{n0}. Let $\mathfrak{z}_{0}^{\perp}(\gamma), \mathfrak{p}_{0}^{\perp}(\gamma), \mathfrak{k}_{0}^{\perp}(\gamma)$ be the orthogonal complements to $\mathfrak{z}(\gamma),\mathfrak{p}(\gamma),\mathfrak{k}(\gamma)$ in $\mathfrak{z}_{0}$, $\mathfrak{p}_{0}$, $\mathfrak{k}_{0}$.

\begin{definition}\label{2e}
For $\yok\in\mathfrak{k}(\gamma)$, set
\begin{align}\label{2f}
\begin{split}
J_{\gamma}(\yok)={}&\frac{1}{\big|\det(1-\mathrm{Ad}(\gamma))|_{\mathfrak{z}_{0}^{\perp}}\big|^{1/2}}
\frac{\widehat{A}(i\mathrm{ad}(\yok)|_{\mathfrak{p}(\gamma)})}{\widehat{A}(i\mathrm{ad}(\yok)|_{\mathfrak{k}(\gamma)})}\\
&\cdot\left(\frac{1}{\det(1-\mathrm{Ad}(k^{-1}))|_{\mathfrak{z}_{0}^{\perp}(\gamma)}}
\frac{\det(1-\exp(-i\mathrm{ad}(\yok))\mathrm{Ad}(k^{-1}))|_{\mathfrak{k}_{0}^{\perp}(\gamma)}}{\det(1-\exp(-i\mathrm{ad}(\yok))\mathrm{Ad}(k^{-1}))|_{\mathfrak{p}_{0}^{\perp}(\gamma)}}\right)^{1/2}.
\end{split}
\end{align}
\end{definition}
By \cite[\S 5.5]{bismutred} and \cite[\S 4.1]{liu23}, the second line of \eqref{2f} admits a natural analytic branch, such that $J_\gamma$ is an analytic function on $\mathfrak{k}(\gamma)$, and \begin{align}\label{p9}
J_{\gamma}(0)=\frac{1}{\big|\det(1-\mathrm{Ad}(\gamma))|_{\mathfrak{z}_{0}^{\perp}}\big|^{1/2}}
\frac{1}{\det(1-\mathrm{Ad}(k^{-1}))|_{\mathfrak{p}_{0}^{\perp}(\gamma)}}.
\end{align} 
 Moreover, by \cite[(6.1.1)]{bismutred} and \cite[(4.7)]{liu23}, there exist $c_{\gamma}, C_{\gamma}>0$ such that for $\yok\in \mathfrak{k}(\gamma)$,
\begin{align}\label{2o}
|J_{\gamma}(Y_{0}^{\mathfrak{k}})|\leqslant c_{\gamma}\exp(C_{\gamma}|Y_{0}^{\mathfrak{k}}|).
\end{align}

Let $\Delta^{\mathfrak{z}(\gamma)}$ be the Laplacian on $(\mathfrak{z}(\gamma),-B(\cdot,\theta\cdot))$, and let $\delta_{Y_0^{\mathfrak p}=a}$ be the Dirac distribution on $\mathfrak p(\gamma)$ supported at $a$.

The following formula defines a smooth function of $(s, Y^{\mathfrak{z}(\gamma)})\in \mathbb{R}_+^*\times \mathfrak{z}(\gamma)$,
\begin{align}\label{2t}
    \begin{split}
\exp\left(s\Delta^{\mathfrak{z}(\gamma)}/2\right)\Bigg\{ J_{\gamma}(\yok)\Tr^{S^\mathfrak{p}}\Big[\frac{{c(a)}}{|a|}\mathrm{Ad}(k^{-1})\exp(-ic(\mathrm{ad}(\yok)|_{\mathfrak{p}})) \Big]\\ 
   \cdot \Tr^F[ \overline{\rho}^F(k^{-1})\exp(-i\rho^F(\yok)-s\mathcal{A})]\otimes \delta_{Y_0^\mathfrak{p}=a}\Bigg\}(Y^\mathfrak{z}(\gamma)).
    \end{split}
\end{align}

If $f,g$ are locally integrable functions on $\mathbb{R}_+$, let $f*g$ be the locally integrable function defined by
\begin{align}\label{54}
(f*g)(t)=\int_{0}^{t}f(s)g(t-s)ds.
\end{align}
The operator $*$ is associative.

Note that by \eqref{nh}, the function $s\to\Tr^{[\gamma]}\left[{D^X}\exp\left(-s{D^{X,2}}/{2}\right)\right]$ is locally integrable on $\mathbb{R}_+$.

\begin{theorem}\label{xqd}
The following statements hold.
\begin{enumerate}
\item[a)] For  $b_0>0$,  the integral $\int_{\substack{b=b_0\\0\leqslant\vartheta<\frac{\pi}{2}}}\mathbf{b}$ converges absolutely and its value does not depend on $b_0$.
\item[b)] As $b_0\to0$,
\begin{align}\label{mrv}
\int_{\substack{b=b_0\\0\leqslant\vartheta<\frac{\pi}{2}}}\mathbf{b}
\to-\frac{i}{2}\left(\Tr^{[\gamma]}\left[\frac{D^X}{\sqrt{2}}\exp\left(-s\frac{D^{X,2}}{2}\right)\right]*\frac{1}{\sqrt{s}}\right)(1).
\end{align}
\item[c)] As $b_0\to+\infty$,
\begin{align}\label{zcl}
\begin{split}
\int_{\substack{b=b_0\\0\leqslant\vartheta<\frac{\pi}{2}}}\mathbf{b}
\to{}&-i\frac{\sqrt{\pi}}{2}\exp\left(\Delta^{\mathfrak{z}(\gamma)}/2\right)\Bigg\{J_{\gamma}(\yok)
\Tr^{S^\mathfrak{p}}\left[\frac{c(a)}{|a|}\mathrm{Ad}(k^{-1})\exp\left(-ic(\mathrm{ad}(\yok)|_{\mathfrak p})\right)\right]\\
&\qquad\cdot\Tr^F\left[\overline{\rho}^F(k^{-1})\exp(-i\rho^F(\yok)-\mathcal A)\right]\otimes\delta_{Y_0^\mathfrak p=a}\Bigg\}(0).
\end{split}
\end{align}
\end{enumerate}
\end{theorem}
\begin{proof}
We will prove this in Section \ref{qn}.
\end{proof}

\begin{corollary}\label{52}
For $t>0$,
\begin{align}\label{53}
\begin{split}
   \Tr^{{[\gamma]}}[ D^{X}\exp(-tD^{X,2}/2) ]=\sqrt{\frac{2}{\pi}}\frac{d}{dt}\Bigg[\exp\left(s\Delta^{\mathfrak{z}(\gamma)}/2\right)\qquad\qquad\\
   \Big\{J_{\gamma}(\yok)\Tr^{S^\mathfrak{p}}\left[\frac{{{c}(a)}}{|a|}\mathrm{Ad}(k^{-1})\exp(-i{c}(\mathrm{ad}(\yok)|_{\mathfrak{p}})) \right]\qquad\\ 
    \cdot
    \Tr^F[ \overline{\rho}^F(k^{-1})\exp(-i\rho^F(\yok)-s\mathcal{A})]\otimes \delta_{Y_0^\mathfrak{p}=a}\Big\}(0)*\frac{1}{\sqrt{s}} \Bigg](t).
\end{split}
\end{align}
\end{corollary}
\begin{proof}
By Theorem \ref{xqd}, we get
\begin{align}\label{58}
\begin{split}
        &\left(  \Tr^{[\gamma]}\left[\frac{D^X}{\sqrt{2}}\exp\left(-sD^{X,2}/2\right)\right]*\frac{1}{\sqrt{s}}  \right)(1)\\ =&\sqrt{\pi}\exp\left(\Delta^{\mathfrak{z}(\gamma)}/2\right)\left\{J_{\gamma}(\yok)\Tr^{S^\mathfrak{p}}\left[\frac{{{c}(a)}}{|a|}\mathrm{Ad}(k^{-1})\exp(-i{c}(\mathrm{ad}(\yok)|_{\mathfrak{p}})) \right]\right.\\&\qquad\qquad\qquad\qquad\qquad\qquad  \cdot\left.
     \Tr^F[ \overline{\rho}^F(k^{-1})\exp(-i\rho^F(\yok)-\mathcal{A}) ] \otimes \delta_{Y_0^\mathfrak{p}=a} \right\}(0).
\end{split}
\end{align}
For general $t>0$, if we replace the bilinear form $B$ on $\mathfrak g$ by $B/t$, as in the proof of \cite[Theorem 8.1]{b19}, \eqref{58} becomes
\begin{align}\label{59}
\begin{split}
        &\left(  \Tr^{[\gamma]}\left[\frac{D^X}{\sqrt{2}}\exp\left(-sD^{X,2}/2\right)\right]*\frac{1}{\sqrt{s}}  \right)(t)\\ =&\sqrt{\pi}\exp\left(t\Delta^{\mathfrak{z}(\gamma)}/2\right)\left\{J_{\gamma}(\yok)\Tr^{S^\mathfrak{p}}\left[\frac{{{c}(a)}}{|a|}\mathrm{Ad}(k^{-1})\exp(-i{c}(\mathrm{ad}(\yok)|_{\mathfrak{p}})) \right]\right.\\&\qquad\qquad\qquad\qquad\qquad\qquad  \cdot\left.
     \Tr^F[ \overline{\rho}^F(k^{-1})\exp(-i\rho^F(\yok)-t\mathcal{A}) ] \otimes \delta_{Y_0^\mathfrak{p}=a} \right\}(0).
\end{split}
\end{align}

Since $\frac{1}{\sqrt{s}}*\frac{1}{\sqrt{s}}=\pi$, \eqref{59} implies \eqref{53}.
\end{proof}

\subsection{The asymptotic behavior for small $b$}\label{lmb}
As explained in Remark \ref{rvt}, we use the operator $\overline L^X$. Let $\overline q_{b,\vartheta}^X$ be the smooth kernel of $\exp(-\overline L^X)$ with respect to $dv_XdY$.

Recall that $T^X$ is defined in \eqref{qrx}.
For $\vartheta\in [0,\frac{\pi}{2})$, let $q_\vartheta^X(x,x')\in\Lambda(\mathbb R^2)\otimes_\mathbb R\mathrm{Hom}\bigl((S^{\underline{TX}}\otimes E)_{x'},(S^{\underline{TX}}\otimes E)_x\bigr)$ be the smooth kernel of $\exp(-T^X)$ with respect to $dv_X$.
Let $\mathbf{P}$ be the projection from $\Lambda^{\bullet}(TX\oplus N)$ to $\Lambda^{0}(TX\oplus N)=\mathbb{R}$.

The following key result is \cite[Theorem 6.3]{b19}, which is based on Theorem \ref{rxp},  Remarks \ref{jwm}, \ref{tdv} and \eqref{zvy}.
\begin{theorem}\label{pz}
For any $M>0$, there exist $C>0$, $C'>0$, and $k\in \mathbb{N}$ with the following property. If $0<b\leqslant M$, $\vartheta\in [0,\frac{\pi}{2})$, and $(x,Y),(x',Y')\in\widehat{\mathcal X}$, then
\begin{align}\label{q0}
    \begin{split}
       |\overline q_{b,\vartheta}^X( &(x,Y), (x', Y'))|_{db=0}|\leqslant C\cos^{-k}(\vartheta)\\ 
&\exp\left(-C'\left\{ \frac{d^2(x,x')}{\cos^2(\vartheta)}+|Y^{TX}|^2+|Y^{TX\prime}|^2+\cos(\vartheta)\left( |Y^N|^2+|Y^{N\prime}|^2 \right) \right\}\right).
    \end{split}
\end{align}
Moreover as $b\to 0$, we have the pointwise convergence,
\begin{align}\label{q1}
\overline q_{b,\vartheta}^X( &(x,Y), (x', Y'))|_{db=0}\to \pi^{-\frac{m+n}{2}}\mathbf{P}q_\vartheta^X(x,x')\exp\left(-\frac{1}{2}\left( |Y|^2+|Y'|^2 \right)\right)\mathbf{P}.
\end{align}
\end{theorem}

\subsection{The asymptotic behavior for large $b$}\label{q5}
As explained in Remark \ref{rvt}, we use the operator $\underline L^{X\prime}$.
Recall from \eqref{q9} that $p=\dim\mathfrak p(\gamma)$ and $q=\dim\mathfrak k(\gamma)$.
As $b\to +\infty$, we have the following extension of \cite[Theorem 7.3]{b19}.

\begin{theorem}\label{q2}
Let $\gamma=e^ak^{-1}\in\overline G$ be as in \eqref{10}, with $a\ne0$.
There exist $C>0$, $C'>0$ such that for $b\geqslant 1$, $\vartheta\in [0, \frac{\pi}{2})$,
\begin{align}\label{q3}
\left|\Tr_\mathrm{s}^{[\gamma],\mathrm{odd}}[\exp(-\underline L^{X\prime}|_{db=0})]\right|\leqslant C\exp\left(-C'\frac{1}{\cos^2(\vartheta)}\right).
\end{align}
Moreover as $b\to +\infty$, we have the pointwise convergence,
\begin{align}\label{q4}
\begin{split}
    \Tr_\mathrm{s}^{[\gamma],\mathrm{odd}}\left[ \exp\left(-\underline L^{X\prime}|_{db=0}\right) \right]\to -d\vartheta\frac{(2\pi)^{-p/2}}{\sqrt{2}\cos^2(\vartheta)}\exp\left(-\frac{|a|^2}{2\cos^2(\vartheta)}\right)\\ \int_{\mathfrak{k}(\gamma)}J_{\gamma}(\yok)\Tr^{S^\mathfrak{p}}\left[\widehat{c}(a)\mathrm{Ad}(k^{-1})\exp\left(-i\widehat{c}(\mathrm{ad}(\yok)|_{\mathfrak{p}})\right) \right]\\ 
    \Tr^F\left[ \overline{\rho}^F(k^{-1})\exp(-i\rho^F(\yok)-\mathcal A) \right]\exp(-|\yok|^2/2)\frac{d\yok}{(2\pi)^{q/2}}.
\end{split}
\end{align}
\end{theorem}
\begin{proof}
For $\gamma\in G$, Theorem \ref{q2} is obtained in \cite[Theorem 7.3]{b19}. We will sketch how to extend the proof to  $\gamma\in \overline{G}$ in Section \ref{vqr}.
\end{proof}

\subsection{Sketch of the proof of Theorem \ref{q2}}\label{vqr}
\subsubsection{A localization property}
We follow \cite[\S 7.3--7.8]{b19}.
Let $\mathbf{q}_{b,\vartheta}^{X\prime}((x,Y),(x',Y'))$ be the smooth kernel of $\exp(-\underline L^{X\prime}|_{db=0,\,d\vartheta=0})$ with respect to $dv_X dY$. Set
\begin{align}\label{5p}
\begin{split}
    \mathbf{r}_{b,\vartheta}^{X\prime}((x,Y),(x',Y'))=-\frac{d\vartheta}{\sqrt{2}b}\left\{ \frac{b^{3}\sin(\vartheta)}{\cos^{2}(\vartheta)}ic([Y^{N},Y^{TX}])\right.\qquad\qquad\qquad\\ 
   \left. +\frac{\sin(\vartheta)}{b}(\mathcal{D}^{TX}-i\mathcal{D}^N)+\frac{b}{\cos^{2}(\vartheta)}\widehat{c}(\underline{Y}^{TX}) \right\}\mathbf{q}_{b,\vartheta}^{X\prime}((x,Y),(x',Y')).
\end{split}
\end{align}

By \eqref{5p}, Duhamel's formula, and the vanishing of the twisted hypoelliptic orbital supertrace on supercommutators \cite[Proposition 3.9]{liu23}, we have
\begin{align}\label{5q}
\begin{split}
   \Tr_\mathrm{s}^{[\gamma],\mathrm{odd}}&\left[ \exp\left(-\underline L^{X\prime}|_{db=0}\right) \right]\\ 
    =&\int_{\mathfrak{p}^\perp(\gamma)}\int_{TX\oplus N}\Tr_\mathrm{s}^{\mathrm{odd}}[\gamma\mathbf{r}_{b,\vartheta}^{X\prime}((e^{f}p1,Y),\gamma(e^{f}p1,Y))]r(f)dYdf.
\end{split}
\end{align}

Recall that $(\varphi_{t})_{t\in \mathbb{R}}$ is the geodesic flow on $\mathcal{X}$. For $x\in \mathcal{X}$, let $\tau_{t,x}^{N}$ denote the parallel transport of $N$ along the geodesic $s\in [0,t]\mapsto \pi\varphi_{s}(x)$ with respect to $\nabla^{N}$. For $(x,Y^{TX}, Y^N)\in \widehat{\mathcal{X}}$, set 
\begin{align}\label{5l}
\widehat{\varphi}_t(x,Y^{TX}, Y^N)=(\varphi_{t}(x, Y^{TX}),\tau_{t,x}^N(Y^N))\in \widehat{\mathcal{X}}.
\end{align} 
By using the arguments in \cite[\S 3.4]{bismutred} (cf. Proposition \ref{h9}), we see that the fixed point set of $\gamma^{-1} \varphi_{1}$ is given by 
\begin{align}\label{5m}
    \widehat{\mathcal{F}}_{\gamma}=\left\{ (x,a_{x}^{TX},Y^{N})\in \widehat{\mathcal{X}} \mid x\in X(\gamma),\, Y^{N}\in N|_{X(\gamma)},\, \mathrm{Ad}(k^{-1})Y^{N}=Y^{N} \right\}.
\end{align}

    We have the extension of \cite[Theorem 7.7]{b19} for semisimple $\gamma=e^{a}k^{-1}\in \overline{G}$ with $a \neq  0$.
\begin{theorem}\label{ymd}
For $\beta>0$, there exist $\eta,C,C',C''>0$ such that for $b\geqslant1$, $0\leqslant\vartheta<\pi/2$, and $(x,Y)\in\widehat{\mathcal X}$ with $d(x,X(\gamma))\geqslant\beta$,
\begin{align}\label{xev}
\begin{split}
&\left|\mathbf q_{b,\vartheta}^{X\prime}((x,Y),\gamma(x,Y))\right|
\leqslant C\left(\frac{b}{\cos^{1/2}(\vartheta)}\right)^{4m+2n}\\
&\quad\quad\cdot\exp\Bigl[-C'\left(\frac{d_\gamma^2(x)}{\cos^2(\vartheta)}+|Y|^2\right)
-C''e^{-2\eta|Y^{TX}|}\frac{b^4}{\cos^2(\vartheta)}\Bigr].
\end{split}
\end{align}
There exists $\eta>0$ such that for $\beta,\mu>0$, there exist $C,C',C''>0$ such that for $b\geqslant1$, $0\leqslant\vartheta<\pi/2$, and $(x,Y)\in\widehat{\mathcal X}$ with $d(x,X(\gamma))\leqslant\beta$ and $|Y^{TX}-a^{TX}|\geqslant\mu$,
\begin{align}\label{rco}
\begin{split}
\left|\mathbf q_{b,\vartheta}^{X\prime}((x,Y),\gamma(x,Y))\right|
\leqslant{}&C\left(\frac{b}{\cos^{1/2}(\vartheta)}\right)^{4m+2n}\\
&\cdot\exp\left[-C'\left(\frac{1}{\cos^2(\vartheta)}+|Y|^2\right)
-C''e^{-2\eta|Y^{TX}|}\frac{b^4}{\cos^2(\vartheta)}\right].
\end{split}
\end{align}
There exist $c,C,C'_\gamma>0$ such that for $b\geqslant1$, $0\leqslant\vartheta<\pi/2$, $f\in\mathfrak p^\perp(\gamma)$ with $|f|\leqslant1$, and $Y\in(TX\oplus N)_{pe^{f}}$ with $|Y^{TX}-a^{TX}|\leqslant1$,
\begin{align}\label{qsn}
\begin{split}
&\left|\mathbf q_{b,\vartheta}^{X\prime}((pe^{f},Y),\gamma(pe^{f},Y))\right|
\leqslant c\left(\frac{b}{\cos^{1/2}(\vartheta)}\right)^{4m+2n}\\
&\quad\cdot\exp\Bigl[-C\left(\frac{1}{\cos^2(\vartheta)}+|Y^N|^2\right)
-C'_\gamma\left(|f|^2+|Y^{TX}-a^{TX}|^2\right)\frac{b^4}{\cos^2(\vartheta)}\\
&\qquad-C'_\gamma\frac{b^2}{\cos(\vartheta)}
\left(\left|(\operatorname{Ad}(k^{-1})-1)Y^N\right|+\left|[a^{TX},Y^N]\right|\right)\Bigr].
\end{split}
\end{align}
All these estimates remain valid when we replace $\mathbf q_{b,\vartheta}^{X\prime}$ by $\cos(\vartheta)b^{-2}\nabla^V\mathbf q_{b,\vartheta}^{X\prime}$, where $\nabla^V$ denotes differentiation in the fiber direction.
\end{theorem}
\begin{proof}
For $\gamma\in G$, these estimates are obtained in \cite[Theorem 7.7]{b19}. The key point in Bismut's proof is that the third and forth line in \eqref{48} does not depend on $(b,\vartheta)$,and that $\nabla^{\Omega^\bullet(TX\oplus N)\otimes S^{\underline{TX}}\otimes E}_{Y^{TX}}$ corresponds to the generator of the geodesic flow.

As observed in \cite[\S 6.3]{liu23} in a different but analytically related context, the techniques used in the proof of \cite[Theorem 7.7]{b19} depend essentially on the fact that $G$ acts isometrically on $X$. Therefore the proof of \cite[Theorem 7.7]{b19} applies in our setting and we obtain our theorem.
\end{proof}

We  fix $\beta\in \mathbb{R}$ such that $0<\beta<1$. By \eqref{5q},
\begin{align}\label{vuj}
\begin{split}
&\Tr_\mathrm{s}^{[\gamma],\mathrm{odd}}\left[\exp\left(-\underline L^{X\prime}|_{db=0}\right)\right]\\
&=\int_{\substack{f\in\mathfrak p^\perp(\gamma),\,Y\in(TX\oplus N)_{pe^f}\\ |f|\leqslant\beta,\,|Y^{TX}-a^{TX}|\leqslant\beta}}\Tr_\mathrm{s}^{\mathrm{odd}}\left[\gamma\mathbf r_{b,\vartheta}^{X\prime}((e^{f}p1,Y),\gamma(e^{f}p1,Y))\right]r(f)dYdf\\
&\quad+\int_{\substack{f\in\mathfrak p^\perp(\gamma),\,Y\in(TX\oplus N)_{pe^f}\\ |f|>\beta\text{ or }|Y^{TX}-a^{TX}|>\beta}}\Tr_\mathrm{s}^{\mathrm{odd}}\left[\gamma\mathbf r_{b,\vartheta}^{X\prime}((e^{f}p1,Y),\gamma(e^{f}p1,Y))\right]r(f)dYdf.
\end{split}
\end{align}
By the first two estimates in Theorem \ref{ymd} and the argument of \cite[(7.21)--(7.25)]{b19}, as $b\to+\infty$, the second integral in \eqref{vuj} converges to $0$,
\begin{align}\label{jxs}
\begin{split}
\int_{\substack{f\in\mathfrak p^\perp(\gamma),\,Y\in(TX\oplus N)_{pe^f}\\ |f|>\beta\text{ or }|Y^{TX}-a^{TX}|>\beta}}
\Tr_\mathrm{s}^{\mathrm{odd}}\left[\gamma\mathbf r_{b,\vartheta}^{X\prime}((e^{f}p1,Y),\gamma(e^{f}p1,Y))\right]r(f)dYdf
\longrightarrow0.
\end{split}
\end{align}
It remains to study the first integral in \eqref{vuj} as $b\to +\infty$.

\subsubsection{Bismut's rescaling}
The coefficient $\frac{b}{\cos^{1/2}(\vartheta)}$ on the right side of \eqref{qsn} produces a pointwise singularity of $\mathbf r_{b,\vartheta}^{X\prime}((e^fp1,Y),\gamma(e^fp1,Y))$ near $\widehat{\mathcal F}_\gamma$. This leads to a spurious divergence of the first integral in \eqref{vuj}. To deal with this divergence, Bismut introduced a rescaling in \cite[\S 9.5]{bismutred}, which is analogue to the Getzler rescaling in the proof of Lefschetz formula. Note also that Bismut's rescaling is globally defined, while the Gezler rescaling is local. We now describe this procedure.

Let $\widetilde{\mathfrak{z}}(\gamma)$ be another copy of $\mathfrak{z}(\gamma)$. Let $e_1,\dots,e_r$ be a basis of $\mathfrak{z}(\gamma)$, and let $e^1,\dots,e^r\in\mathfrak{z}(\gamma)^*$, and $\mathbf{e}^1,\dots,\mathbf{e}^r\in\widetilde{\mathfrak{z}}(\gamma)^*$ be the corresponding dual bases in $\mathfrak{z}(\gamma)^*$ and $\widetilde{\mathfrak{z}}(\gamma)^*$. Put
\begin{align}\label{qe}
&{\alpha}=\sum_{i=1}^r {c}(e_i)\mathbf{e}^i\,\in {c}(\mathfrak{g})\otimes  \widetilde{\mathfrak{z}}(\gamma)^{*}, &&\widehat{\alpha}=\sum_{i=1}^r \widehat{c}(e_i)\mathbf{e}^i\,\in \widehat{c}(\mathfrak{g})\otimes  \widetilde{\mathfrak{z}}(\gamma)^{*}.
\end{align}
For $a\in\mathbb R$, let $\widehat S_a$ denote conjugation by $\exp(-a\widehat\alpha)$.
For $e\in\mathfrak z(\gamma)$ and $f\in\mathfrak z^\perp(\gamma)$, by \cite[\S 9.3]{bismutred}, we have
\begin{align}\label{yuc}
\begin{aligned}
\widehat S_a(c(e))&=c(e), &&\widehat S_a(\widehat c(e))=\widehat c(e)+2a\sum_{i=1}^r B(e_i,e)\mathbf e^i,\\
\widehat S_a(c(f))&=c(f), &&\widehat S_a(\widehat c(f))=\widehat c(f).
\end{aligned}
\end{align}

Recall that $\mathrm{End}(\exterior(\mathfrak z(\gamma)^*))=c(\mathfrak z(\gamma))\widehat\otimes\widehat c(\mathfrak z(\gamma))$.
Thus the elements
\begin{align}\label{uyp}
\begin{split}
&c(e_{i_1})\cdots c(e_{i_u})\widehat c(e_{j_1})\cdots\widehat c(e_{j_v})\mathbf e^{k_1}\cdots\mathbf e^{k_w},\quad  0\leqslant u,v,w\leqslant r,\\
& 1\leqslant i_1<\cdots<i_u\leqslant r,\quad 1\leqslant j_1<\cdots<j_v\leqslant r,\quad 1\leqslant k_1<\cdots<k_w\leqslant r
\end{split}
\end{align}
form a basis of $\mathrm{End}(\exterior(\mathfrak z(\gamma)^*))\widehat\otimes\exterior(\widetilde{\mathfrak z}(\gamma)^*)$.
Let $\widehat{\Tr_\mathrm{s}}$ be the linear map from this space to $\mathbb R$ that vanishes on this basis except when $u=w=r$ and $v=0$, and satisfies
\begin{align}\label{5u}
\widehat{\Tr_\mathrm{s}}[c(e_1)\mathbf e^1\cdots c(e_r)\mathbf e^r]=(-1)^r.
\end{align}
We then tensor $\widehat{\Tr_\mathrm{s}}$ with $\Tr^{\mathrm{odd}}$ and $\Tr_\mathrm{s}^{\exterior(\mathfrak z^\perp(\gamma)^*)\otimes F}$ as in \eqref{ps}. This defines
\begin{align}\label{s3}
\widehat{\Tr_{\mathrm{s}}}^{\mathrm{odd}}: \mathrm{End}(\exterior(\mathfrak{g}^{*}))\widehat\otimes \exterior(\widetilde{\mathfrak{z}}(\gamma)^*)\widehat\otimes \mathrm{End}(S^{\underline{\mathfrak{p}}}\otimes F)\to \mathbb{C}.
\end{align}
For $(b,\vartheta)\in\mathbb R_+^*\times[0,\pi/2)$ and $U\in\mathrm{End}(\exterior(\mathfrak g^*))\otimes\mathrm{End}(S^{\underline{\mathfrak p}}\otimes F)$, by \cite[(9.3.27)]{bismutred}, we have
\begin{align}\label{jxy}
\Tr_\mathrm{s}^{\mathrm{odd}}[U]=(b^2/\cos(\vartheta))^{-r}\widehat{\Tr_\mathrm{s}}^{\mathrm{odd}}[\widehat S_{b^2/\cos(\vartheta)}(U)].
\end{align}

As in \cite[(2.2.1)]{bismutred}, we have the following identification of vector bundles
\begin{align}\label{qdz}
TX\oplus N=\overline G\times_{\overline K}\mathfrak g
&\simeq X\times\mathfrak g,
&(g,Y)&\longmapsto( pg,\mathrm{Ad}( g)Y).
\end{align}
Through the identification \eqref{qdz}, we may view $\alpha, \widehat{\alpha}$ as sections of $c(TX\oplus N)\otimes\exterior(\widetilde{\mathfrak{z}}(\gamma)^*)$, $\widehat c(TX\oplus N)\otimes\exterior(\widetilde{\mathfrak{z}}(\gamma)^*)$ over $X$, respectively. Moreover they are $\gamma$-invariant.


\begin{definition}\label{66}
For $b>0$, set 
\begin{align}\label{5w}
\mathfrak{L}_b^{X\prime}=\widehat S_{b^2/\cos(\vartheta)}\left(\underline L^{X\prime}|_{db=0}  \right).
\end{align}
\end{definition}
Then $\mathfrak L_b^{X\prime}$ is a differential form on $[0,\frac{\pi}{2})$ which takes values in  operators acting on $\mathcal H^{\infty}\widehat\otimes\exterior(\widetilde{\mathfrak z}(\gamma)^*)$. As observed in \cite[\S 7.6]{b19},
the term $N_{-\vartheta}^{\exterior(T^*X)}+\cos(\vartheta)N^{\exterior(N^*)}$ in $\underline{L}^{X\prime}|_{db=0}$ is the only term changed by the conjugation in \eqref{5w}. Thus we have
\begin{align}\label{vde}
\mathfrak L_b^{X\prime}=\underline L^{X\prime}|_{db=0}+\alpha.
\end{align}

\subsubsection{Geodesic coordinates and trivializations}

We use the geodesic coordinate based at $x_0=p1$. That means, we identify $\mathfrak{p}$ with $X$ via $f\mapsto pe^f$. We trivialize $TX\oplus N$ by parallel transport along the geodesic $(pe^{tf})_{t\in[0,1]}$. In this way, we identify $\widehat{\mathcal X}$ with $\mathfrak p\times\mathfrak g$.
We also trivialize $\exterior((TX\oplus N)^*)$, $S^{\underline{TX}}$, and $E$ in the same way. Put
\begin{align}\label{hql}
\mathrm H^{\infty}=C^{\infty}(\mathfrak p\times\mathfrak g,\exterior(\mathfrak g^*)\otimes S^{\underline{\mathfrak p}}\otimes F).
\end{align}
Now $\mathfrak L_b^{X\prime}$  is a differential form on $[0,\frac{\pi}{2})$ which takes values in  operators acting on $\mathrm H^{\infty}\widehat\otimes\exterior(\widetilde{\mathfrak z}(\gamma)^*)$. 

For $Y_0^\mathfrak{k}\in \mathfrak{k}(\gamma)$, $(b,\vartheta)\in \mathbb{R}_+\times [0,\frac{\pi}{2})$, set 
\begin{align}\label{63}
T_{a,b,\vartheta}^{\yok}s(f,Y)=s(\cos(\vartheta)f/b^2,a_{\cos(\vartheta)f/b^2}^{TX}+\yok+\cos(\vartheta)Y/b^2).
\end{align}

Let $L_a$ be the Lie derivative acting on $\mathrm H^{\infty}\widehat\otimes\exterior(\widetilde{\mathfrak z}(\gamma)^*)$ defined via the $G$-action on $\mathcal{H}^\infty$. 

\begin{definition}\label{64}
    For $b>0$,
let $\mathfrak{P}_{a,b,\yok}^{X\prime}$ be the differential form on $[0,\frac{\pi}{2})$ with values in operators acting on $\mathrm H^{\infty}\widehat\otimes\exterior(\widetilde{\mathfrak z}(\gamma)^*)$ defined by
\begin{align}\label{65}
    \mathfrak{P}_{a,b,\yok}^{X\prime} =T_{a,b,\vartheta,\yok}(\mathfrak{L}_b^{X\prime}+L_a)T_{a,b,\vartheta,\yok}^{-1}.
\end{align}
\end{definition}

We denote by $\nabla^{H}, \nabla^V$ the differentials in the direction $\mathfrak{p}$, and let $\Delta^V$ be the Laplacian operator on $(\mathfrak{g}, |\cdot|^2)$.

\begin{definition}\label{6a}
For $\yok\in\mathfrak{k}(\gamma)$, let $\mathfrak{P}_{a,\infty,\yok}^{X\prime}$ be the differential form on $[0,\frac{\pi}{2})$ with values in operators acting on $\mathrm H^{\infty}\widehat\otimes\exterior(\widetilde{\mathfrak z}(\gamma)^*)$ defined by
\begin{align}\label{6d}
\begin{split}
&\mathfrak{P}_{a,\infty,\yok}^{X\prime}={}\frac12\big|[Y^{\mathfrak k},a]+[\yok,Y^{\mathfrak p}]\big|^2-\frac12\Delta^V+\alpha\\
&\quad-\nabla^H_{Y^{\mathfrak p}}-\nabla^V_{[a+\yok,[a,Y]]}-\widehat c(\mathrm{ad}(a))+c(\mathrm{ad}(a)+i\theta\mathrm{ad}(\yok))
\\
&\quad+\frac12\bigl(\frac{|a|^2}{\cos^2(\vartheta)}+|\yok|^2\bigr)
+i\widehat c(\mathrm{ad}(\yok)|_{\underline{\mathfrak p}})+i\rho^F(\yok)+\mathcal A\\ 
&\quad+\frac{d\vartheta}{\sqrt2}\Bigl\{\tan(\vartheta)ic\left([Y^{\mathfrak k},a]+[\yok,Y^{\mathfrak p}]\right)+\tan(\vartheta)(\mathcal D^{\mathfrak p}-i\mathcal D^{\mathfrak k})
+\frac{\widehat c(\underline a)}{\cos^2(\vartheta)}\Bigr\}.
\end{split}
\end{align}
\end{definition}
\begin{theorem}\label{fjt}
For $\yok\in\mathfrak{k}(\gamma)$, as $b\to+\infty$,
\begin{align}\label{qtr}
\mathfrak{P}_{a,b,\yok}^{X\prime}\to\mathfrak{P}_{a,\infty,\yok}^{X\prime},
\end{align}
where the convergence means the convergence of coefficients in the sense of \cite[Theorem 9.10.2]{bismutred} and \cite[\S 7.11]{b19}.
\end{theorem}
\begin{proof}
The proof follows the argument of \cite[(7.61)]{b19}, using \eqref{48} and \eqref{vde}.
\end{proof}

\subsubsection{The heat kernel limit }

We denote by $\mathfrak{p}_{a,b,\vartheta,\yok}^{X\prime}((f,Y),(f',Y'))$ the smooth kernel of $\exp(-\mathfrak{P}_{a,b,\yok}^{X\prime}|_{d\vartheta=0})$ with respect to the volume element $dfdY$. Set 
\begin{align}\label{68}
 \begin{split}
    \mathfrak{r}_{a,b,\vartheta,\yok}^{X\prime}((f,Y),(f',Y'))=-\frac{d\vartheta}{\sqrt{2}b}T_{a,b,\vartheta,\yok}\left( \frac{b^{3}\sin(\vartheta)}{\cos^{2}(\vartheta)}ic([Y^{N},Y^{TX}])\right.\qquad\qquad\qquad\\ 
    \left. +\frac{\sin(\vartheta)}{b}(\mathcal{D}^{TX}-i\mathcal{D}^N)+\frac{b}{\cos^{2}(\vartheta)}\widehat{c}(\underline{Y}^{TX}) \right)T_{a,b,\vartheta,\yok}^{-1}\mathfrak{p}_{a,b,\vartheta,\yok}^{X\prime}((f,Y),(f',Y')).
 \end{split}
\end{align}

Let $\delta(f)$ be the smooth positive function on $\mathfrak p$ such that $dv_X=\delta(f)df$. By \eqref{vuj}, \eqref{jxy}, \eqref{5w}, \eqref{63}, and \eqref{65}, we have
\begin{align}\label{5z}
\begin{split}
&\int_{\substack{f\in\mathfrak p^\perp(\gamma),\,Y\in(TX\oplus N)_{pe^f}\\ |f|\leqslant\beta,\,|Y^{TX}-a^{TX}|\leqslant\beta}}
\Tr_\mathrm{s}^{\mathrm{odd}}\left[\gamma\mathbf r_{b,\vartheta}^{X\prime}
((e^f p1,Y),\gamma(e^f p1,Y))\right]r(f)\,dY\,df\\
&=\int_{\yok\in\mathfrak k(\gamma)}\int_{\substack{f\in\mathfrak p^\perp(\gamma),\,Y\in\mathfrak p\oplus\mathfrak k^\perp(\gamma)\\ |f|\leqslant\beta b^2/\cos(\vartheta),\,|Y^\mathfrak p|\leqslant\beta b^2/\cos(\vartheta)}}
\widehat{\Tr_\mathrm{s}}^{\mathrm{odd}}\left[
k^{-1}\mathfrak r_{a,b,\vartheta,\yok}^{X\prime}
\bigl((f,Y),\operatorname{Ad}(k^{-1})(f,Y)\bigr)\right]\\
&\qquad\qquad\qquad\qquad\qquad\qquad\qquad\cdot\left(\frac{r}{\delta}\right)\left(\frac{\cos(\vartheta)}{b^2}f\right)\,df\,dY\,d\yok.
\end{split}
\end{align}

Let $\mathfrak{p}_{a,\infty,\vartheta,\yok}^{X\prime}((f,Y),(f',Y'))$ be the smooth kernel of $\exp(-\mathfrak{P}_{a,\infty,\yok}^{X\prime}|_{d\vartheta=0})$ with respect to the volume element $dfdY$. Set  
\begin{align}\label{6e}
\begin{split}
    \mathfrak{r}_{a,\infty,\vartheta,\yok}^{X\prime}((f,Y),(f',Y'))=-\frac{d\vartheta}{\sqrt{2}}\Big(\tan(\vartheta)ic\left( [Y^{\mathfrak{k}},a]+[\yok,Y^{\mathfrak{p}}] \right)\\ +\tan(\vartheta)(\mathcal{D}^{\mathfrak{p}}-i\mathcal{D}^\mathfrak{k}) +\frac{\widehat c(\underline{a})}{\cos^{2}(\vartheta)}\Big) 
   \mathfrak{p}_{a,\infty,\vartheta,\yok}^{X\prime}((f,Y),(f',Y')).
\end{split}
\end{align}

\begin{theorem}\label{6f}
As $b\to +\infty$, we have the pointwise convergence, 
\begin{align}\label{6g}
    \mathfrak{r}_{a,b,\vartheta,\yok}^{X\prime}((f,Y),(f',Y'))\to \mathfrak{r}_{a,\infty,\vartheta,\yok}^{X\prime}((f,Y),(f',Y')).
\end{align}
\end{theorem}

\begin{proof}
The proof is the same as \cite[Theorem 7.22]{b19}.
\end{proof}

\subsubsection{End of the proof of Theorem \ref{q2}}
The kernel $\mathfrak r_{a,b,\vartheta,\yok}^{X\prime}$ has the required Gaussian decay (cf. \cite[Theorem 7.11]{b19}). By Theorem \ref{6f} and \eqref{5z}, we can apply the dominated convergence theorem and obtain,  as $b\to+\infty$,
\begin{align}\label{nvr}
\begin{split}
&\int_{\substack{f\in\mathfrak p^\perp(\gamma),\,Y\in(TX\oplus N)_{pe^f}\\ |f|\leqslant\beta,\,|Y^{TX}-a^{TX}|\leqslant\beta}}
\Tr_\mathrm{s}^{\mathrm{odd}}\left[\gamma\mathbf r_{b,\vartheta}^{X\prime}
((e^f p1,Y),\gamma(e^f p1,Y))\right]r(f)\,dY\,df\\
\to&\int_{\mathfrak k(\gamma)}
\int_{\mathfrak p^\perp(\gamma)\times(\mathfrak p\oplus\mathfrak k^\perp(\gamma))}\widehat{\Tr_\mathrm{s}}^{\mathrm{odd}}\left[
k^{-1}\mathfrak r_{a,\infty,\vartheta,\yok}^{X\prime}
\bigl((f,Y),\operatorname{Ad}(k^{-1})(f,Y)\bigr)\right]\,df\,dY\,d\yok.
\end{split}
\end{align}

The explicit computations of the heat kernel $\mathfrak{p}_{a,\infty,\vartheta,\yok}^{X\prime}((f,Y),(f',Y'))$ are carried out in \cite[\S 5]{bismutred}. Here, as in \cite[Theorem 7.14]{b19} and \cite[Proposition 6.3]{liu23}, the right-hand side of \eqref{nvr} is exactly the right-hand side of \eqref{q4}.
By  \eqref{vuj}, \eqref{jxs} and \eqref{nvr}, we obtain Theorem \ref{q2}.
\subsection{Proof of Theorem \ref{xqd}}\label{qn}
Since $a\neq  0$,
by \cite[Theorem 3.4.1]{bismutred} and \cite[Theorem 2.13]{liu23}, there exists $c>0$ such that for $f\in\mathfrak p^\perp(\gamma)$,
\begin{align}\label{q6}
d(pe^{f},\gamma pe^{f})\geqslant c(1+|f|).
\end{align}
 By \eqref{ph}, \eqref{zvy}, \eqref{pv}, \eqref{q0}, and \eqref{q6}, we know that for $b_0>0$, there exist $C,c'>0$ and $N\in\mathbb N$ such that on $\left\{ b_0 \right\}\times [0, \frac{\pi}{2})$,
\begin{align}\label{jrf}
\left|\mathbf b\right|\leqslant C\cos^{-N}(\vartheta)\exp\left(-{c'}/{\cos^2(\vartheta)}\right).
\end{align}
Hence the integral $\int_{\substack{b=b_0\\0\leqslant\vartheta<\frac{\pi}{2}}}\mathbf b$ converges absolutely.

Since $\mathbf b$ is a closed form, by using Stokes formula, for any $b_1>b_0>0$ and $\varepsilon>0$, we get  
\begin{align}\label{s8}
\int_{\substack{b=b_0\\0\leqslant\vartheta<\frac{\pi}{2}-\varepsilon}}\mathbf b+\int_{\substack{\vartheta=\frac{\pi}{2}-\varepsilon\\ b_0\leqslant b\leqslant b_1}}\mathbf{b}-\int_{\substack{b=b_1\\0\leqslant\vartheta<\frac{\pi}{2}-\varepsilon}}\mathbf b- \int_{\substack{\vartheta=0\\ b_0\leqslant b\leqslant b_1}}\mathbf{b}=0.
\end{align}

The estimate in \eqref{jrf} is uniform for any $b_0\leqslant b\leqslant b_1$, hence as $\varepsilon\to 0$, we get 
\begin{align}\label{s9}
\int_{\substack{\vartheta=\frac{\pi}{2}-\varepsilon\\ b_0\leqslant b\leqslant b_1}}\mathbf{b}\to 0.
\end{align}
By \eqref{2z} and \eqref{zvy}, we have
\begin{align}\label{hfv}
\overline L^X|_{\vartheta=0}
=\overline L^X|_{\vartheta=0,\,db=0}
-\frac{\sqrt{2}\,db}{b^2}\Big\{bi c([Y^N,Y^{TX}])+\widehat c(Y^{TX})+i\widehat c(Y^N)\Big\}.
\end{align}
The operator $\overline L^X|_{\vartheta=0,\,db=0}$ in \eqref{hfv} preserves the parity of $\exterior(T^*X\oplus N^*)$, while the $db$-term reverses it. By \eqref{pv} and \eqref{hfv}, $\mathbf b$ has no $db$-component at $\vartheta=0$, and the last integral in \eqref{s8} vanishes. Therefore by \eqref{s8} and \eqref{s9},  we see that the integral $\int_{\substack{b=b_0\\0\leqslant\vartheta<\frac{\pi}{2}}}\mathbf b$ does not depend on $b_0$.

As in Section \ref{ik}, we define the twisted orbital integral $\Tr_\mathrm{s}^{[\gamma],\mathrm{odd}}[\exp(-T^X)]$ using $\Tr^{\mathrm{odd}}$. It is a $1$-form on $[0,\pi/2)$. By Theorem \ref{pz}, \eqref{ph},  and \eqref{q6}, we use dominated convergence theorem and obtain that as $b_0\to 0$,
\begin{align}\label{vsk}
\int_{\substack{b=b_0\\0\leqslant\vartheta<\frac{\pi}{2}}}\mathbf b
\to\int_0^{\pi/2}\Tr_\mathrm{s}^{[\gamma],\mathrm{odd}}[\exp(-T^X)].
\end{align}
As in \eqref{5q}, we use the Duhamel's formula and get
\begin{align}\label{4v}
\Tr_\mathrm{s}^{[\gamma],\mathrm{odd}}[\exp(-T^X)]
=-d\vartheta\,\Tr^{[\gamma]}\left[\frac{\cos(\vartheta)}{\sqrt2}\widehat{\underline D}^X
\exp\left(\cos^2(\vartheta)\widehat{\underline D}^{X,2}/2\right)\right].
\end{align}
By \eqref{rt}, \eqref{4v}, we get
\begin{align}\label{4u}
\int_0^{\pi/2}\Tr_\mathrm{s}^{[\gamma],\mathrm{odd}}[\exp(-T^X)]
=-\frac{i}{2}\int_0^1\Tr^{[\gamma]}\left[\frac{D^X}{\sqrt2}\exp\left(-s\frac{D^{X,2}}2\right)\right]\frac{ds}{\sqrt{1-s}}.
\end{align}
By \eqref{vsk}, \eqref{4u}, we get \eqref{mrv}.

Finally,  by Theorem \eqref{q2},  we can apply the dominated convergence and obtain \eqref{zcl}. This completes the proof of Theorem \ref{xqd}.

\subsection{The subspace $\mathfrak b(\gamma)$}\label{bgm}
Let $\mathfrak t(\gamma)$ be a maximal torus of $\mathfrak k(\gamma)$. Put
\begin{align}\label{6k}
\mathfrak b(\gamma)=\{f\in\mathfrak p(k^{-1}):[f,\mathfrak t(\gamma)]=0\}.
\end{align}
Let $\{a\}^{\perp}$ be the orthogonal complement of $a$ in $\mathfrak p$. 
Since $a\in \mathfrak{b}(\gamma)$, we have the decomposition 
\begin{align}\label{sk}
\mathfrak{b}(\gamma)=\mathbb{R} a\oplus  \left( \left\{ a \right\}^\perp \cap \mathfrak{b}(\gamma) \right).
\end{align}

The following result extends \cite[Lemma 4.4]{Moscovici-Stanton1989} and \cite[Theorem 8.3]{b19}.
\begin{theorem}\label{bgt}
If $\dim\mathfrak b(\gamma)>1$, then for all $t>0$,
\begin{align}\label{sa}
\Tr^{[\gamma]}\left[D^X\exp\left(-tD^{X,2}/2\right)\right]=0.
\end{align}
\end{theorem}
\begin{proof}
 Under the identification $S^{\mathfrak p}\cong S^{\{a\}^{\perp}}$, the $\mathbb Z_2$-grading of $S^{\{a\}^{\perp}}$ is given by $ic(a)/|a|$. Thus, for $\yok\in\mathfrak k(\gamma)$,
\begin{align}\label{7a}
\begin{split}
&i\Tr^{S^{\mathfrak p}}\left[\frac{c(a)}{|a|}\operatorname{Ad}(k^{-1})\exp\left(-ic(\operatorname{ad}(\yok)|_{\mathfrak p})\right)\right]\\
&\qquad=\Tr_{\mathrm{s}}^{S^{\{a\}^{\perp}}}\left[\operatorname{Ad}(k^{-1})\exp\left(-ic(\operatorname{ad}(\yok)|_{\{a\}^{\perp}})\right)\right].
\end{split}
\end{align}
It is well known (see  \cite[Proposition 3.23]{BGV}) that the square of the right hand side of \eqref{7a} is given by
\begin{align}\label{sb}
\mathrm{det}^{\left\{a  \right\}^\perp}\left[ 1-  \operatorname{Ad}(k^{-1})\exp\left(-ic(\operatorname{ad}(\yok)|_{\{a\}^{\perp}})\right)\right].
\end{align} 

If  $\yok\in \mathfrak{t}(\gamma)$, then $\mathrm{Ad}(k^{-1})\exp\left(-ic(\operatorname{ad}(\yok))\right)$ act as identity on $\mathfrak{b}(\gamma)$. By \eqref{sk}, if $\dim \mathfrak{b}(\gamma)>1$, the subspace  $\left\{ a \right\}^\perp \cap \mathfrak{b}(\gamma)$ is non-empty, so \eqref{sb} vanishes.
For general $\yok\in\mathfrak k(\gamma)$, it can be conjugated into $\mathfrak{t}(\gamma)$ by an element of $K(\gamma)$, thus  \eqref{sb} also vanishes.

By Corollary \ref{52} and \eqref{7a}, \eqref{sb}, we obtain \eqref{sa}.
\end{proof}

Assume now $\dim \mathfrak b(\gamma)=1$. Then $\mathfrak b(\gamma)=\mathbb R a$.
 Let $N_{X(\gamma)/X(k^{-1})}$ be the normal bundle to $X(\gamma)$ in $X(k^{-1})$ and let  $TX(e^a)|_{X(\gamma)}$  be the restriction of $TX(e^{a})$ on $X(\gamma)$. We have the identification of equivariant vector bundles over $X(\gamma)$, 
 \begin{align}\label{sc}
\begin{split}
&N_{X(\gamma)/X(k^{-1})}
=\overline{Z}(\gamma)\times_{\overline{K}(\gamma)}
\left(\mathfrak p^\perp(\gamma)\cap\mathfrak p(k^{-1})\right)=Z(\gamma)\times_{K(\gamma)}
\left(\mathfrak p^\perp(\gamma)\cap\mathfrak p(k^{-1})\right),\\
&TX(e^a)|_{X(\gamma)}
=\overline{Z}(\gamma)\times_{\overline{K}(\gamma)}\mathfrak p_0
=Z(\gamma)\times_{K(\gamma)}\mathfrak p_0,\\
&E|_{X(\gamma)}
=\overline{Z}(\gamma)\times_{\overline{K}(\gamma)}F
=Z(\gamma)\times_{K(\gamma)}F.
\end{split}
\end{align} 
 The connection one form $\omega^{\mathfrak{k}(\gamma)}$ on the principal bundle $Z^0(\gamma)\to X$ extends uniquely to a connection one form on the principal bundle $\overline{Z}(\gamma)\to X(\gamma)$, and induce $\overline{Z}(\gamma)$-invariant connections on these vector bundles.
Let $\widehat A_{k^{-1}}(TX(e^a)|_{X(\gamma)})$ be the equivariant $\widehat A$-form of $TX(e^a)|_{X(\gamma)}$, let $e(N_{X(\gamma)/X(k^{-1})})$ be the Euler form of the normal bundle, and let $\operatorname{ch}_{k^{-1}}(E|_{X(\gamma)})$ be the equivariant Chern character of $E|_{X(\gamma)}$. Let $\Omega^\mathfrak{\mathfrak{z}(\gamma)}$ be the curvature of  $\omega^{\mathfrak{k}(\gamma)}$, then
\begin{align}\label{uzf}
\begin{split}
    &e(N_{X(\gamma)/X(k^{-1})})
=\mathrm{Pf}\left[\frac{1}{2\pi}\operatorname{ad}(\Omega^{\mathfrak z(\gamma)})|_{\mathfrak p^\perp(\gamma)\cap\mathfrak p(k^{-1})}\right]\in \Omega^{\bullet}(X(\gamma), \mathrm{o}(N_{X(\gamma)/X(k^{-1})})),\\
&\widehat A_{k^{-1}}(TX(e^a)|_{X(\gamma)})
=\widehat A_{k^{-1}}
\left(\frac{1}{2i\pi}\operatorname{ad}(\Omega^{\mathfrak z(\gamma)})|_{\mathfrak p_0}\right)\in \Omega^{\bullet}(X(\gamma), \mathbb{C}),\\
&\operatorname{ch}_{k^{-1}}(E|_{X(\gamma)})
=\Tr^F\left[\overline{\rho}^F(k^{-1})\exp\left(-\frac{\rho^F(\Omega^{\mathfrak z(\gamma)})}{2i\pi}\right)\right]\in \Omega^{\bullet}(X(\gamma), \mathbb{C}).
\end{split}
\end{align}

We have the orthogonal decomposition
\begin{align}\label{sd}
\mathfrak{p}=\mathfrak{p}(\gamma)\oplus (\mathfrak p^\perp(\gamma)\cap\mathfrak p(k^{-1}))\oplus \mathfrak{p}^\perp(k^{-1}).
\end{align}
By \cite[Proposition 6.14]{BGV}, the lift of $\operatorname{Ad}(k^{-1})|_{\mathfrak p}$ in $\mathrm{Spin}(\mathfrak p)$ naturally determines an orientation of $\mathfrak p^\perp(k^{-1})$. Since $\mathfrak p$ is oriented, by \eqref{sd}, we have the identification of orientation lines,
\begin{align}
\mathrm o(\mathfrak p^\perp(\gamma)\cap\mathfrak p(k^{-1}))\simeq\mathrm o(\mathfrak p(\gamma)).
\end{align}
Thus we have 
\begin{align}\label{se}
\mathrm{o}(N_{X(\gamma)/X(k^{-1})})\simeq \mathrm{o}(TX(\gamma)).
\end{align}

Using the identification \eqref{se}, $\widehat A_{k^{-1}}\left(TX(e^a)|_{X(\gamma)}\right)
 e\left(N_{X(\gamma)/X(k^{-1})}\right)
 \operatorname{ch}_{k^{-1}}\left(E|_{X(\gamma)}\right)
 {a^*}$ takes value in $\Omega^{\bullet}(X(\gamma), \mathrm{o}(TX(\gamma))\otimes_{\mathbb{R}} \mathbb{C})$, its maximal degree component is defined as in \eqref{vxm}, which is a constant function on $X(\gamma)$.

The following result is an extension of \cite[Theorem 8.6]{b19}.
\begin{proposition}\label{whr}
If $\dim\mathfrak b(\gamma)=1$, then for $t>0$,
\begin{align}\label{hvs}
\begin{split}
&\Tr^{[\gamma]}\left[D^X\exp\left(-tD^{X,2}/2\right)\right]=-i\,(-1)^{\dim\mathfrak p_0^\perp/2}
\frac{\left(\widehat A_{k^{-1}|_{\mathfrak p_0^\perp}}(0)\right)^{-1}}
{\left|\det(1-\operatorname{Ad}(\gamma))|_{\mathfrak z_0^\perp}\right|^{1/2}}\\
&\cdot\left[\widehat A_{k^{-1}}\left(TX(e^a)|_{X(\gamma)}\right)
 e\left(N_{X(\gamma)/X(k^{-1})}\right)
 \operatorname{ch}_{k^{-1}}\left(E|_{X(\gamma)}\right)
 \frac{a^*}{\sqrt{2\pi}}\right]^{\mathrm{max}}
 t^{-3/2}\exp\left(-\frac{|a|^2}{2t}\right).
\end{split}
\end{align}
\end{proposition}
\begin{proof}
    We may and we will assume that $\overline{G}$ (resp. $\overline{K}$) is generated by $k^{-1}$ and $G$ (resp. $K$). 
And we also assume that $\overline{\rho}^F$ is an irreducible representation of $\overline{K}$. Since $C^{\mathfrak{k}}$ is $\overline{K}$-invariant, it acts as scalar on $F$.

If $\overline{\rho}^F|_K$ is irreducible, the proof of \cite[Theorem 8.6]{b19} applies to our case. The only modification is that we use the Weyl character formula for the possibly disconnected compact group $\overline K$ in \cite[Proposition 4.13.1]{JJDuistermaatkolk}. And we get \eqref{hvs} in this case.

If $\overline{\rho}^F|_K$ is not irreducible,
by \cite[Proposition 4.9]{liu23},  for any $\yok\in\mathfrak k(\gamma)$,
\begin{align}\label{mzh}
\Tr^F\left[\overline{\rho}^F(k^{-1})\exp\left(-i\rho^F(\yok)\right)\right]=0.
\end{align}
By Corollary \ref{52}, \eqref{mzh} and the fact that $C^{\mathfrak{k}, F}$ is scalar, the left-hand side of \eqref{hvs} vanishes. The same argument shows that $\operatorname{ch}_{k^{-1}}(E|_{X(\gamma)})=0$, so the right-hand side also vanishes. Therefore we obtain \eqref{hvs}.


\end{proof}

\subsection{Proof of Theorems \ref{6l}, \ref{6h}}\label{sg}\subsubsection{The case $\dim \mathfrak{b}(\gamma)>1$}
If $X(\gamma)$ is even-dimensional, by Theorem \ref{bgt}, we obtain \eqref{6m}. If $X(\gamma)$ is odd-dimensional,
by Theorem \ref{bgt}, the left hand side of \eqref{6i} vanishes. Now it remains to prove the following proposition.

\begin{proposition}\label{bvp}
If $\dim\mathfrak b(\gamma)>1$ and $X(\gamma)$ is odd-dimensional, then
\begin{align}\label{zvb}
\left[\widehat A_{\varphi_1^{-1}\gamma}
\bigl(TX(\gamma)\oplus\mathcal N_\gamma\bigr)
\operatorname{ch}_{\varphi_1^{-1}\gamma}
\left((S^{TX}\otimes E)|_{X(\gamma)}/S^{TX(\gamma)}\right)a^*\right]^{\mathrm{max}}=0.
\end{align}
\end{proposition}
\begin{proof}
We have the orthogonal decomposition
\begin{align}\label{bdf}
\mathfrak b(\gamma)=\bigl(\mathfrak b(\gamma)\cap\mathfrak p(\gamma)\bigr)
\oplus\bigl(\mathfrak b(\gamma)\cap\mathfrak p^\perp(\gamma)\bigr).
\end{align}

\textit{Case 1: $\mathfrak b(\gamma)\cap\mathfrak p^\perp(\gamma)\neq0$.} We claim that for any $Y\in \mathfrak{k}(\gamma)$,
\begin{align}\label{hpk}
\Tr_{\mathrm{s}}^{S^{\mathfrak p(k^{-1})\cap\mathfrak p^\perp(\gamma)}}
\left[k^{-1}\exp(Y)\right]=0.
\end{align}
If $Y\in \mathfrak{t}(\gamma)$, then $k^{-1}\exp\left(Y\right)$ fixes $\mathfrak b(\gamma)\cap\mathfrak p^\perp(\gamma)\subset \mathfrak p(k^{-1})\cap\mathfrak p^\perp(\gamma)$, therefore \eqref{hpk} holds. By conjugation, we obtain \eqref{hpk} for all $Y\in \mathfrak{k}(\gamma)$. Let $\Omega^{\mathfrak z(\gamma)}\in\Lambda^2(\mathfrak p(\gamma)^*)\otimes\mathfrak k(\gamma)$ be the curvature of the canonical connection on $Z(\gamma)\to X(\gamma)$. Since \eqref{hpk} is an analytic function in $Y$, we may replace $Y$ by $\Omega^\mathfrak{z}(\gamma)$ in \eqref{hpk}, and we get
\begin{align}\label{fdx}
\Tr_{\mathrm{s}}^{S^{\mathfrak p(k^{-1})\cap\mathfrak p^\perp(\gamma)}}
\left[k^{-1}\exp\left(\Omega^{\mathfrak z(\gamma)}\right)\right]=0.
\end{align}
By Theorem \ref{t}, the action of $\varphi_{1}^{-1}\gamma$ on $(S^{TX}\otimes E)|_{X(\gamma)}$ is given by $k^{-1}$. Hence the left-hand side of \eqref{fdx} is a factor of the relative Chern character, so we have
\begin{align}\label{rh}
\operatorname{ch}_{\varphi_{1}^{-1}\gamma}
\left((S^{TX}\otimes E)|_{X(\gamma)}/S^{TX(\gamma)}\right)=0.
\end{align}
Thus the characteristic form in the proposition vanishes.

\textit{Case 2: $\mathfrak b(\gamma)\cap\mathfrak p^\perp(\gamma)=0$.} Then $\dim(\mathfrak b(\gamma)\cap\mathfrak p(\gamma))>1$. If $Y\in\mathfrak t(\gamma)$, then
\begin{align}\label{hty}
\operatorname{Ker}(\operatorname{ad}(Y))\cap\mathfrak p(\gamma)\cap\{a\}^{\perp}
\supset\mathfrak b(\gamma)\cap\mathfrak p(\gamma)\cap\{a\}^{\perp}\neq0.
\end{align}
By conjugation, $\operatorname{Ker}(\operatorname{ad}(Y))\cap\mathfrak p(\gamma)\cap\{a\}^{\perp}\neq0$ for every $Y\in\mathfrak k(\gamma)$. Thus, by \cite[(7.5.17)]{bismutred}, we obtain
\begin{align}\label{yfa}
\left[\exp\left(\left\langle Y,\Omega^{\mathfrak z(\gamma)}\right\rangle\right)a^*\right]^{\mathrm{max}}=0.
\end{align}
By differentiating \eqref{yfa} at $Y=0$, we see that, for any power series $f$ on $\mathfrak k(\gamma)$, $\left[f\left(\Omega^{\mathfrak z(\gamma)}\right)a^*\right]^{\mathrm{max}}=0$.
The characteristic form in \eqref{zvb} has this form for a power series $f$,  hence it vanishes.
\end{proof}

\subsubsection{The case $\dim \mathfrak{b}(\gamma)=1$} In this case, as in \cite[\S 8.4]{b19}, $X(\gamma)$ is odd-dimensional.  It remains to compare the characteristic forms in \eqref{6i} and \eqref{hvs}.

By Proposition \ref{hd} and \eqref{nrx}, we get
\begin{align}\label{sh}
\widehat A_{\varphi_{|a|}^{-1}\gamma}\bigl(TX(\gamma)\oplus\mathcal N_\gamma\bigr)
=\frac{{\widehat A_{k^{-1}}(TX(e^a)|_{X(\gamma)})^2}
\widehat A_{\rho \mathrm{Ad}(\gamma)\rho^{-1}}\left(\frac{1}{2i\pi}\operatorname{ad}(\Omega^{\mathfrak z(\gamma)})|_{\mathfrak p_0^\perp\oplus\mathfrak p_0^\perp}\right)}{\widehat A(TX(\gamma))}.
\end{align}

Now we deal with the term on the right hand side of \eqref{sh}. First we note that 
\begin{align}\label{si}
\widehat A_{\rho \mathrm{Ad}(\gamma)\rho^{-1}}\left(\frac{1}{2i\pi}\operatorname{ad}(\Omega^{\mathfrak z(\gamma)})|_{\mathfrak p_0^\perp\oplus\mathfrak p_0^\perp}\right)=\widehat A_{\mathrm{Ad}(\gamma)}\left(\frac{1}{2i\pi}\operatorname{ad}(\Omega^{\mathfrak z(\gamma)})|_{\mathfrak{z}_0^\perp}\right).
\end{align}

By \eqref{a},  the curvature of the canonical connection on $Z(\gamma)\times_{K(\gamma)}\mathfrak z_0^\perp$ is a square $\bigl(i\operatorname{ad}(\omega^{\mathfrak p(\gamma)})|_{\mathfrak z_0^\perp}\bigr)^2$. By using the argument of \cite[Proposition 7.1.1]{bismutred}, the $\widehat{A}$-form on the right hand side of \eqref{si} concentrates to its zero degree part, and is given by 
\begin{align}\label{qdu}
\widehat A_{\mathrm{Ad}(\gamma)}\left(\frac{1}{2i\pi}\operatorname{ad}(\Omega^{\mathfrak z(\gamma)})|_{\mathfrak{z}_0^\perp}\right)
=\frac{i^{-\dim\mathfrak p_0^\perp}}{\left|\det(1-\operatorname{Ad}(\gamma))|_{\mathfrak z_0^\perp}\right|^{1/2}}.
\end{align}

By \eqref{sh}, \eqref{si} and \eqref{qdu}, we have
\begin{align}\label{pum}
\widehat A_{\varphi_{|a|}^{-1}\gamma}\bigl(TX(\gamma)\oplus\mathcal N_\gamma\bigr)
=i^{-\dim\mathfrak p_0^\perp}\frac{\widehat A_{k^{-1}}(TX(e^a)|_{X(\gamma)})^2}
{\widehat A(TX(\gamma))\left|\det(1-\operatorname{Ad}(\gamma))|_{\mathfrak z_0^\perp}\right|^{1/2}}.
\end{align}

By using \cite[(7.5.11), (7.7.7)]{bismutred}, \cite[(8.31)--(8.33)]{b19}, \eqref{hw}, and \eqref{gi}, we get
\begin{align}\label{czu}
\begin{split}
&\operatorname{ch}_{\varphi_{|a|}^{-1}\gamma}\left((S^{TX}\otimes E)|_{X(\gamma)}/S^{TX(\gamma)}\right)\\
&\quad=-(-1)^{\dim\mathfrak p_0^\perp/2}i^{-\dim\mathfrak p_0^\perp(\gamma)}
\frac{\widehat A(TX(\gamma))e(N_{X(\gamma)/X(k^{-1})})\operatorname{ch}_{k^{-1}}(E|_{X(\gamma)})}
{\widehat A_{k^{-1}}(TX(e^a)|_{X(\gamma)})\widehat A_{k^{-1}|_{\mathfrak p_0^\perp}}(0)}.
\end{split}
\end{align}

By  \eqref{hvs}, \eqref{pum} and \eqref{czu}, we get \eqref{6i} when $\dim \mathfrak{b}(\gamma)=1$.

\bibliographystyle{etaamsalpha}
\bibliography{main.bib}
\end{document}